\documentclass[11pt,reqno]{amsart}
\usepackage{amsthm,amssymb,amsmath}
\usepackage{textcomp}
\usepackage{xcolor}
\usepackage{enumitem}
\usepackage[colorlinks=true, pdfstartview=FitV, linkcolor=blue, citecolor=red, urlcolor=blue,pagebackref=false]{hyperref}
\usepackage{ulem}
\usepackage{esint}

\usepackage[T1]{fontenc}
\usepackage{mlmodern}

\newcounter{ascan}

\usepackage{fix-cm}

\newtheorem{theorem}{Theorem}
\newtheorem*{theorem*}{Theorem}
\newtheorem{lemma}{Lemma}[section]

\newtheorem*{definition*}{\bf Definition}

\theoremstyle{definition}

\newtheorem{remark}{Remark}

\newtheorem*{remark*}{Remark}

\newtheorem*{example*}{\bf Example}

\newcommand{\eps}{\varepsilon}
\newcommand{\av}[2]{\left\langle #1\right\rangle_{#2}}
\DeclareMathOperator{\Var}{Var}

\newcommand{\R}{\mathbb R}
\newcommand{\dd}{d}

\numberwithin{equation}{section}

\makeatletter
\renewcommand{\@biblabel}[1]{\hfill[#1]\hspace{1.2em}}
\makeatother

\begin{document}
	
	\setcounter{tocdepth}{1}
	
	\title[Heat kernels for interacting stable particles]{A uniform weighted spectral gap and heat kernel bounds for interacting stable particles}
	
	\author{Sallah Eddine Boutiah}
	
	\address{Universit\'{e} Laval, D\'{e}partement de math\'{e}matiques et de statistique, Qu\'{e}bec, Canada and Laboratoire de Math\'{e}matiques Appliqu\'{e}es, Universit\'{e} Ferhat Abbas, S\'{e}tif 1, Campus El Bez,  S\'{e}tif, Algeria}
	
	\email{sallah-eddine.boutiah.1@ulaval.ca}
	\email{boutiah@univ-setif.dz}

	\begin{abstract}
		We study $N$ particles in $\R^d$ driven by independent
		isotropic $\alpha$-stable processes and subject to singular
		pairwise attraction.
		We prove a weighted spectral gap inequality with a constant
		independent of $N$, the centre and the regularization.
		We also establish two-sided heat kernel bounds that retain
		the product decay of the free system and describe the
		collision singularities through explicit weights depending
		only on the final pairwise distances.
		The proof combines a logarithmic estimate based on the
		spectral gap with a weighted Nash argument. 
		Finally, we determine the optimal exponent in lower bounds
		near an isolated pair collision, uniformly in the positions
		of the remaining particles.
	\end{abstract}


	
	\maketitle
	
	\tableofcontents
	
	\fontsize{10.4pt}{4.5mm}\selectfont

	\section{Introduction and main results}\label{intro}

	\noindent
	1. The present paper continues the study of particle systems
	with singular attractive interactions in \cite{BK,BKM}.
	More precisely, we consider the system
	\begin{equation}\label{ks_stable}
		\dd X_t^i=-\frac{\nu}{N}\sum_{j\ne i}
		\frac{X_t^i-X_t^j}{|X_t^i-X_t^j|^\alpha}\dd t
		+\dd Z_t^i,
		\qquad 1\le i\le N,
	\end{equation}
	where $d\ge2$, $N\ge2$, $0<\alpha<2$ and the $Z^i$
	are independent isotropic $\alpha$-stable processes in
	$\R^d$ with generator $-(-\Delta)^{\alpha/2}$.
	Here $X_t^i$ is the position of the $i$th particle at time $t$,
	and the nonnegative constant $\nu$ measures the strength
	of attraction between the particles.
	
	The system \eqref{ks_stable} is the stable counterpart of the
	attractive logarithmic gas studied in \cite{BKM}.
	Formally, setting $\alpha=2$ gives the Brownian particle
	system which, in dimension two, is a finite particle
	approximation of the Keller--Segel model of chemotaxis. 
	Another motivation for studying \eqref{ks_stable} comes
	from its formal mean-field limit as $N\to\infty$, namely
	the fractional aggregation--diffusion equation of
	Keller--Segel type
	\[
	\partial_t\rho_t+(-\Delta)^{\alpha/2}\rho_t
	=\nu\,\operatorname{div}\bigl(\rho_t(K_\alpha*\rho_t)\bigr),
	\qquad
	K_\alpha(x)=\frac{x}{|x|^\alpha},
	\]
	where $\rho_t$ denotes the particle density at time $t$. In this equation, diffusion and aggregation have the same
	scaling,  a regime known as ''fair competition''~\cite{LS,Salem}.
	
	In the present paper, we study the effect of the attraction
	at the particle level by establishing two-sided bounds
	on the joint transition density (heat kernel)
	of \eqref{ks_stable}.
	
	For $N=2$ and $d\ge3$, Kinzebulatov, Semenov and
	Szczypkowski~\cite[Theorem~3]{KSS} obtained sharp
	two-sided heat kernel bounds for the relative motion
	of the two particles, that $\nu$ there goes up to the critical value than in \cite[Theorem~8]{BK}.
	
	To treat arbitrarily large $N$ while keeping the
	smallness condition on $\nu$ independent of $N$,
	we use substantially different arguments, and so the proofs in the present paper are quite different from the ones in \cite{KSS}.
	In particular, the lower bound in \cite{KSS} is proved
	by direct estimates, without any spectral gap inequality, which seems to be problematic for $N>2$ large.

	For Brownian particles, we established in \cite{BKM}
	a weighted spectral gap inequality uniform in $N$
	and used a cutoff version of this inequality to derive
	a lower heat kernel bound.
	
	Here we prove the corresponding spectral gap inequality
	for stable particles with $0<\alpha<2$.
	For $1<\alpha<2$, we apply it to obtain a lower bound
	for the heat kernel of \eqref{ks_stable}.
	We also sharpen the weighted upper bound of \cite{BK}.
	Both estimates retain the spatial decay of the free
	system and describe the singularities at collisions.

	\medskip
	\noindent
	2. Let $x=(x^1,\ldots,x^N)$ and $y=(y^1,\ldots,y^N)$
	denote the initial and final positions of the particles
	in $\R^{dN}$, respectively.
	
	The formal generator of \eqref{ks_stable} is
	$-\Lambda_\alpha$, where, away from collisions,
	\[
	\Lambda_\alpha f(x)=A_\alpha f(x)
	+\frac{\nu}{N}\sum_{i=1}^N\sum_{j\ne i}
	\frac{x^i-x^j}{|x^i-x^j|^\alpha}\cdot\nabla_{x^i}f(x),
	\]
	with
	\[
	A_\alpha=\sum_{i=1}^N(-\Delta_{x^i})^{\alpha/2}.
	\]
	We write $\Lambda_\alpha=A_\alpha+b_{\alpha,0}\cdot\nabla$.
	Thus the drift in \eqref{ks_stable} is $-b_{\alpha,0}$. A jump of particle $i$ by $h\in\R^d$ sends $x$ to
\[
x+h_i=(x^1,\ldots,x^{i-1},x^i+h,x^{i+1},\ldots,x^N).
\]
Each $Z^i$ has L\'evy measure
$c_{d,\alpha}|h|^{-d-\alpha}\dd h$, where $c_{d,\alpha}$
is chosen so that
\[
c_{d,\alpha}\int_{\R^d}
\frac{1-\cos(\zeta\cdot h)}{|h|^{d+\alpha}}\dd h
=|\zeta|^\alpha,\qquad \zeta\in\R^d.
\]
To account for the singularities at collisions, we use the weight introduced in \cite[Section 3]{BK}. For $\eps\ge0$, set
	\[
	|z|_\eps=(|z|^2+\eps)^{1/2},\qquad
	\kappa_{d,\alpha}=2^\alpha
	\left(\frac{\Gamma((d+\alpha)/4)}
	{\Gamma((d-\alpha)/4)}\right)^2.
	\]
	For $s>0$, define
	\begin{equation}\label{weight}
		\varphi_{\alpha,s,\eps}(x)=
		\prod_{1\le i<j\le N}
		\left(1+\left(\frac{s^{1/\alpha}}
		{|x^i-x^j|_\eps}\right)^{(d-\alpha)/2}
		\right)^{\frac{3\nu(d-\alpha)}{2N\kappa_{d,\alpha}}}.
	\end{equation}
	We write $\varphi_{\alpha,s}=\varphi_{\alpha,s,0}$,
	which is defined almost everywhere. 
	
	We denote by $e^{-t(-\Delta)^{\alpha/2}}(x^i-y^i)$
	the transition density of a free particle from $x^i$
	to $y^i$ in time $t$. By independence, the heat kernel
	of the free system is
	\begin{equation}\label{free_kernel}
		p_\alpha^0(t,x,y)
		=\prod_{i=1}^N e^{-t(-\Delta)^{\alpha/2}}(x^i-y^i).
	\end{equation}
	For the interacting system, we use the convention
	\begin{equation}\label{heat_kernel}
		(e^{-t\Lambda_\alpha}f)(x)
		=\int_{\R^{dN}}p_\alpha(t,x,y)f(y)\dd y.
	\end{equation}
	The semigroup is constructed in the proof of
	Lemma~\ref{lem:hk-limit} in Appendix~\ref{app:semigroups}.
	
	Under condition \eqref{bkcond} below, \cite[Theorem~2$(iii)$]{BK} proved that
	\[
	p_\alpha(t,x,y)\le C t^{-dN/\alpha}\varphi_{\alpha,t}(y).
	\]
	Since
	$
	p_\alpha^0(t,x,x)=p_\alpha^0(1,0,0)t^{-dN/\alpha},
	$
	this estimate gives no information on the spatial decay
	of the heat kernel.
	
	We seek upper and lower bounds for
	$p_\alpha(t,x,y)/p_\alpha^0(t,x,y)$ that depend on $t,x,y$
	only through the scaled pairwise distances
	$ t^{-1/\alpha}|y^i-y^j|$, $1\le i<j\le N$.
	
	There are three main difficulties.
	
	First, the drift couples the particles, while the free
	heat kernel has the product structure \eqref{free_kernel}.
	At time one, a displacement of size $R\ge1$ by one free
	particle contributes a factor of order $R^{-d-\alpha}$.
	Two such displacements by distinct particles contribute
	a factor of order $R^{-2(d+\alpha)}$.
	We must recover this product decay in the presence of
	the interaction.
	
	Second, a jump of particle $i$ changes only $x^i$ but
	affects all $N-1$ factors in \eqref{weight} involving $x^i$.
	For $N\ge3$, this gives rise to mixed terms when
	$A_\alpha$ acts on $\varphi_{\alpha,s,\eps}$.
	
	Finally, the drift is critical with respect to $A_\alpha$.
	Indeed, for $\rho>0$ and $f_\rho(x)=f(\rho x)$,
	we have, away from collisions,
	\[
	A_\alpha f_\rho(x)=\rho^\alpha(A_\alpha f)(\rho x)
	\]
	and
	\[
	b_{\alpha,0}(x)\cdot\nabla f_\rho(x)
	=\rho^\alpha(b_{\alpha,0}\cdot\nabla f)(\rho x).
	\]
	Thus rescaling does not reduce the strength of
	the attraction.

\medskip
\noindent
3. Our first result is a weighted spectral gap inequality
with a constant independent of $N$.
Since both \eqref{weight} and \eqref{free_kernel} are
defined for all $0<\alpha<2$, we work in this full range.

For $s>0$, $\eps\ge0$ and
$\xi=(\xi^1,\ldots,\xi^N)\in\R^{dN}$, set
\[
m(x)=\varphi_{\alpha,s,\eps}(x)\,p_\alpha^0(s,\xi,x).
\]
Whenever $0<\av{1}{m}<\infty$, define\footnote{Here $\av{g}{m}=\int_{\R^{dN}}g(x)m(x)\dd x$, see Section \ref{related}.}  the weighted mean by
\[
\bar g_m=\frac{\av{g}{m}}{\av{1}{m}},
\qquad g\in L_m^1(\R^{dN}).
\]

	\begin{theorem}\label{thm:gap}
		Let $d\ge2$, $N\ge2$ and $0<\alpha<2$. Assume that
		\begin{equation}\label{smallness}
			0\le\nu\le\nu_\star
			:=\frac{\kappa_{d,\alpha}}{24(d-\alpha)}
			\left(1+\frac{|\mathbb S^{d-1}|}{\alpha}
			e^{-(-\Delta)^{\alpha/2}}(0)\right)^{-1}.
		\end{equation}
		Then, for every $s>0$, $\eps\ge0$ and $\xi\in\R^{dN}$,
		we have $0<\av{1}{m}<\infty$, and every real-valued
		$f\in L_m^2(\R^{dN})$ satisfies
		\begin{equation}\label{gap}
			\av{|f-\bar f_m|^2}{m}
			\le C(d,\alpha)\,s\,c_{d,\alpha}
			\sum_{i=1}^N\int_{\R^d}
			\av{|f(\cdot+h_i)-f|^2}{m}
			\frac{\dd h}{|h|^{d+\alpha}}.
		\end{equation}
		The constant $C(d,\alpha)>0$ depends only on $d$ and $\alpha$.
	\end{theorem}
	Theorem~\ref{thm:gap} remains valid under the weaker
	condition \eqref{eq:nu-gap-range}.
	In Section~\ref{lower}, we use \eqref{gap} to derive
	a lower heat kernel bound near the diagonal.

Our second result gives two-sided bounds for the heat kernel
of \eqref{ks_stable} when $1<\alpha<2$.
Since $p_\alpha=p_\alpha^0$ for $\nu=0$, we assume $\nu>0$
and write $\kappa=\kappa_{d,\alpha}$.

We assume that the strength of attraction $\nu$ satisfies
\begin{equation}\label{bkcond}
	\frac{\nu(N-1)}{N\kappa}
	\left(D_{d,\alpha}+\frac{d-\alpha}{2}\right)<1,
	\qquad
	D_{d,\alpha}:=\sup_{\lambda\ge0}
	\frac{d-\alpha+d\lambda}
	{(1+\lambda)^{1+\alpha/2}}.
\end{equation}
This is the same condition as in \cite[Theorem~2]{BK}.
For two particles, we allow the larger range
\begin{equation}\label{twocond}
	N=2,\qquad 0<\nu<\frac{8\kappa}{d-\alpha}.
\end{equation}
We regularize \eqref{ks_stable} by replacing $|x^i-x^j|$
with $|x^i-x^j|_\eps$. The corresponding semigroups converge strongly to
$e^{-t\Lambda_\alpha}$ as $\eps\downarrow0$,
in $L^2(\R^{dN})$ under \eqref{bkcond} and in
$L^p(\R^{2d})$ for some $p>2$ in the additional
two-particle range
(see Sections~\ref{prelim}--\ref{fullseq}).

Recall that $x$ and $y$ denote the initial and final positions
of the particles, respectively.
With the convention \eqref{heat_kernel}, the heat kernel
$p_\alpha(t,x,y)$ formally satisfies the backward equation
in $x$,
\begin{equation}\label{backward}
	\partial_t p_\alpha
	=-A_{\alpha,x}p_\alpha
	-b_{\alpha,0}(x)\cdot\nabla_x p_\alpha,
\end{equation}
and the forward equation in $y$,
\begin{equation}\label{forward}
	\partial_t p_\alpha
	=-A_{\alpha,y}p_\alpha
	+\operatorname{div}_y\bigl(b_{\alpha,0}(y)p_\alpha\bigr).
\end{equation}

To describe the singularities at collisions, we introduce
the weight
\begin{equation}\label{collision_weight}
	W_{\gamma,t}(y):=\prod_{1\le i<j\le N}
	\left(1\vee\frac{t^{1/\alpha}}{|y^i-y^j|}\right)^\gamma,
	\qquad \gamma\ge0,\quad t>0,
\end{equation}
defined away from the collision sets.

To determine the collision exponents, we first consider
a single pair $i<j$.
For $0<\gamma<d-\alpha$, the Riesz kernel formula gives
\[
A_{\alpha,y}|y^i-y^j|^{-\gamma}
=2\mathcal C(\gamma)|y^i-y^j|^{-\gamma-\alpha},
\]
where
\begin{equation}\label{riesz_constant}
	\mathcal C(\gamma):=2^\alpha
	\frac{\Gamma((d-\gamma)/2)\Gamma((\alpha+\gamma)/2)}
	{\Gamma(\gamma/2)\Gamma((d-\alpha-\gamma)/2)}.
\end{equation}
The factor $2$ comes from the equal contributions of
the jump operators acting on $y^i$ and $y^j$. When the operator in \eqref{forward} acts on
$|y^i-y^j|^{-\gamma}$, the jump terms and the attraction
between particles $i$ and $j$ contribute
\[
2\left[\frac{\nu}{N}(d-\alpha-\gamma)
-\mathcal C(\gamma)\right]
|y^i-y^j|^{-\gamma-\alpha}.
\]
This expression vanishes at the unique solution
$\sigma_N\in(0,d-\alpha)$ of
\begin{equation}\label{pairroot}
	\mathcal C(\sigma_N)
	=\frac{\nu}{N}(d-\alpha-\sigma_N).
\end{equation}

For $N=2$, this cancellation determines both collision
exponents, and we set
\[
\sigma_-=\sigma_+=\sigma_2.
\]

For $N\ge3$, a jump of particle $i$ affects all $N-1$
pair factors involving $i$.
For the lower bound, we control the resulting mixed
jump terms using
\[
\mathcal R(\gamma):=2\mathcal C(\gamma)-\mathcal C(2\gamma),
\qquad 0<2\gamma<d-\alpha.
\]
For the upper bound, the arithmetic--geometric mean
inequality reduces the estimate to a single pair factor
with exponent $(N-1)\gamma$
(see Section~\ref{adj}).

Accordingly, we define $\sigma_-$ and $\sigma_+$ be the unique solutions in
$\bigl(0,\frac{d-\alpha}{2(N-1)}\bigr)$
of the respective equations
\begin{equation}\label{minusroot}
	\mathcal C(\sigma_-)+(N-2)\mathcal R(\sigma_-)
	+\frac{\nu}{2}\sigma_-
	=\frac{\nu}{N}(d-\alpha)
\end{equation}
and
\begin{equation}\label{plusroot}
	\frac{\mathcal C((N-1)\sigma_+)}{N-1}
	=\frac{\nu}{N}\bigl(d-\alpha+(N-3)\sigma_+\bigr).
\end{equation}
By Lemma~\ref{lem:hk-powers}, these exponents are
well defined and satisfy
\[
0<\sigma_-<\sigma_N<\sigma_+
<\frac{d-\alpha}{2(N-1)}.
\]

\begin{theorem}\label{hk}
	Let $d\ge2$, $N\ge2$, $1<\alpha<2$ and $\nu>0$.
	Assume \eqref{bkcond} or \eqref{twocond}.
	Then, for every $t>0$ and almost every $x,y\in\R^{dN}$,
	\begin{equation}\label{twoest}
		c\,W_{\sigma_-,t}(y)
		\;\le
		\frac{p_\alpha(t,x,y)}{p_\alpha^0(t,x,y)}
		\;\le
		C\,W_{\sigma_+,t}(y),
	\end{equation}
	where $0<c\le C<\infty$ depend only on $d,\alpha,N,\nu$.
	
	For $N\ge3$, the lower bound remains valid if
	$W_{\sigma_-,t}(y)$ is replaced by
	\begin{equation}\label{match}
		\max_M\prod_{\{i,j\}\in M}
		\left(1\vee\frac{t^{1/\alpha}}{|y^i-y^j|}\right)^{\sigma_N},
	\end{equation}
	where the maximum is taken over all collections $M$
	of pairwise disjoint pairs of indices in $\{1,\ldots,N\}$.
\end{theorem}

\begin{remark}\leavevmode
\begin{enumerate}
	\item 
	If $|y^i-y^j|\ge t^{1/\alpha}$ for all $i<j$, both weights
	in \eqref{twoest} equal one, so
	\[
	c\,p_\alpha^0(t,x,y)\le p_\alpha(t,x,y)
	\le C\,p_\alpha^0(t,x,y).
	\]
	Thus the interacting and free heat kernels have the same
	spatial decay, with no restriction on the displacements
	$|x^i-y^i|$.
	
	\item
	Under \eqref{bkcond}, Lemma~\ref{lem:hk-powers} gives
	\[
	\sigma_+<\frac{3\nu(d-\alpha)^2}{4N\kappa}.
	\]
	The right-hand side is the exponent of each pair singularity
	in $\varphi_{\alpha,t}$. Thus the upper bound in \eqref{twoest}
	improves both the spatial decay and the collision exponent
	in \cite[Theorem~2$(iii)$]{BK}.
	
	In particular, under \eqref{bkcond} a uniform lower bound
	with $\varphi_{\alpha,t}$ in place of $W_{\sigma_-,t}$
	is impossible. Indeed, for $0<|y^1-y^2|<t^{1/\alpha}$
	and all other pair distances at least $t^{1/\alpha}$,
	\[
	\frac{p_\alpha(t,x,y)}
	{\varphi_{\alpha,t}(y)p_\alpha^0(t,x,y)}
	\le C\left(\frac{|y^1-y^2|}{t^{1/\alpha}}\right)^{
		\frac{3\nu(d-\alpha)^2}{4N\kappa}-\sigma_+}.
	\]
	The exponent is positive.
	
	\item
	For $N=2$, the collision exponents coincide. Integrating the
	joint density over the final centre of mass gives the estimate
	of Kinzebulatov, Semenov and Szczypkowski~\cite[Theorem~3]{KSS}
	for the relative motion in $d\ge3$ (Section~\ref{twopart}).
	
	\item
	Since the pairs in $M$ are disjoint, each jump affects at most
	one factor in \eqref{match}. In particular, taking $M=\{\{1,2\}\}$
	gives, for $0<|y^1-y^2|<t^{1/\alpha}$,
	\[
	\frac{p_\alpha(t,x,y)}{p_\alpha^0(t,x,y)}
	\ge c\left(\frac{t^{1/\alpha}}{|y^1-y^2|}\right)^{\sigma_N}.
	\]
	No larger exponent is possible uniformly in the remaining
	positions, even if all other final pair distances are at least
	$t^{1/\alpha}$ (Section~\ref{sharp}).
	
	\item
	Our bounds leave open the exact order of the singularity
	when three or more particles collide.

\end{enumerate}
	
\end{remark}	

\begin{remark}[The supercritical and critical cases]\label{remark_zero_one}
	Theorem~\ref{thm:gap} also covers the supercritical
	regime $0<\alpha<1$ and the critical case $\alpha=1$.
	Heat kernel estimates in these regimes require
	a separate analysis.
	
	For $N=2$, the relative motion has an attractive
	Hardy-type drift. For $d\ge3$ and $0<\alpha\le1$,
	Kinzebulatov, Madou and Semenov~\cite[Theorem~1]{KMS}
	proved a weighted upper heat kernel bound for a repulsive
	Hardy-type drift. They also discuss the attractive case
	in \cite[Section~1]{KMS}.
	
	For $0<\alpha<1$, Menozzi and Zhang~\cite[Theorem~1.1$(i)$]{MZ}
	established two-sided heat kernel bounds along the flow
	of a regularized drift with H\"older exponent
	$\beta>1-\alpha$.
	For every $N\ge2$ and $\nu>0$, the drift in
	\eqref{ks_stable} has the critical H\"older exponent
	$\beta=1-\alpha$.
	
	We plan to study heat kernel estimates for
	\eqref{ks_stable} in the range $0<\alpha\le1$
	in a subsequent paper.
\end{remark}

\medskip

\noindent
\textbf{Acknowledgements.}
\noindent
I am grateful to Damir Kinzebulatov for his valuable
comments and for asking, in connection with the
many-particle case, how the spectral gap inequality
can be used to obtain lower heat kernel bounds
in the nonlocal setting.

\medskip

\section{Proof strategy}

By scaling, it suffices to prove both theorems at time one.

\medskip

\noindent
\textbf{Theorem~\ref{thm:gap}.}
The estimates in Lemma~\ref{lem:gap-weight} allow us to
normalize $m(x)\dd x$ to a probability measure $\mu$.
We first establish a Poincar\'e inequality for the conditional
law of each particle, uniformly in the positions of the others
(Lemma~\ref{lem:gap-conditional}).

The main difficulty is that the conditional density may be
unbounded near collisions. We overcome this by estimating
its average over unit balls in terms of the free stable
density and then applying the Poincar\'e inequality for
the free law.

To pass from the conditional inequalities to \eqref{gap},
we estimate the influence of one particle on another.
Moving particle $j\ne i$ changes only one factor in the
unnormalized conditional density of $x^i$.
Under \eqref{smallness}, Lemma~\ref{lem:gap-influence}
shows that the corresponding conditional densities
$q$ and $\widetilde q$ satisfy
\[
\sup_{B\in\mathcal B(\R^d)}
\left|\int_B(q(z)-\widetilde q(z))\dd z\right|
\le\frac{1}{2N}.
\]
Thus the total influence of the remaining particles
on $x^i$ is at most $(N-1)/(2N)<1/2$.
By Wu's inequality~\cite[Theorem~2.1]{Wu},
the variance of $f$ under $\mu$ is bounded by twice
the sum of the expected conditional variances obtained
by varying one particle at a time and keeping the
others fixed.

Applying Lemma~\ref{lem:gap-conditional} to each
conditional variance yields \eqref{gap} with a
constant independent of $N$.

\medskip

\noindent
\textbf{Theorem~\ref{hk}.}
We first determine the collision exponents and construct
the limiting semigroup by regularizing the drift
(Lemmas~\ref{lem:hk-powers} and~\ref{lem:hk-limit}).

\medskip

\noindent
\textit{1. Lower bound.}
Let $u_s$ solve the regularized forward equation
\[
\partial_s u_s=-A_\alpha u_s
\pm\operatorname{div}(b_{\alpha,\eps}u_s),
\]
with a smooth initial probability density supported
in $B(\xi,R+1)$. The signs $+$ and $-$ correspond
to attraction and repulsion, respectively.

In the averaging measure $w$ of
Lemma~\ref{lem:hk-average}, we take
$\nu_0=\min\{\nu,\nu_\star\}$ while keeping $\nu$
in the drift. This allows us to apply
Theorem~\ref{thm:gap} without imposing any additional
restriction on $\nu$.

The key step is to derive a differential inequality
for the weighted average of $\log(u_s+\eta)$, $\eta>0$,
using \eqref{jump-log} and the weighted spectral gap.
Together with the displacement and smoothing estimates
\eqref{disp} and \eqref{smooth}, this yields
\[
\av{\log u_{1/2}}{w}\ge-C_R
\]
uniformly in $\eps>0$ for both signs of the drift
(Lemma~\ref{lem:hk-log}).

Since $\operatorname{div}b_{\alpha,\eps}\ge0$, the
adjoint of the attractive semigroup dominates the
repulsive semigroup. Splitting the semigroup at time
$1/2$ and applying Jensen's inequality, we obtain
a lower bound near the diagonal
(Lemma~\ref{lem:hk-diag}).

Allowing one particle at a time to make a large jump
recovers the product decay of the free heat kernel.
Passing to the limit as $\eps\downarrow0$ then gives
\eqref{baseline} (Lemma~\ref{lem:hk-baseline}).

Finally, comparison with time-dependent subsolutions
of the adjoint equation yields the collision weights
(Lemmas~\ref{lem:hk-sub} and~\ref{lem:hk-comparison}).
For disjoint pairs, each jump affects at most one
factor in the weight, allowing us to retain the
exponent $\sigma_N$ in \eqref{match}.

\medskip

\noindent
\textit{2. Upper bound.}
We first consider the process killed at its first
jump of length greater than one.
Comparison with a supersolution of the adjoint equation
gives a weighted $L^1$ estimate for the killed semigroup
(Lemmas~\ref{lem:hk-super} and~\ref{lem:hk-comparison}).
A weighted Nash argument and exponential moment estimates
then yield exponential decay of its heat kernel
(Lemma~\ref{lem:hk-small}).

Finally, we restore the large jumps using the
Dyson--Phillips expansion.
Lemma~\ref{lem:hk-compose} allows us to sum over the
number of large jumps and recover the product decay
of the free heat kernel in \eqref{free_kernel}.

\bigskip

\noindent
\textbf{The paper is organized as follows.}
Section~\ref{related} discusses related results and
introduces the notation.
We prove Theorems~\ref{thm:gap} and~\ref{hk} in
Sections~\ref{spectral} and~\ref{heat}, respectively.
In Section~\ref{pairs}, we identify the relative motion
of two particles and prove the optimality of the lower
exponent at an isolated pair collision.

Appendix~\ref{app:semigroups} contains the proofs of
the smoothing estimates and semigroup convergence.
The comparison argument for the adjoint semigroups
is given in Appendix~\ref{app:comparison}.

\section{Related results and notation}\label{related}

\noindent
\textit{1. Particle systems:}
Fournier and Jourdain~\cite[Theorems~5 and~6$(iii)$]{FJ} constructed
weak solutions to the planar Brownian Keller--Segel particle system
for sufficiently small attraction. They also proved that, along
a subsequence, the empirical measures converge in law to a weak
solution of the Keller--Segel equation.
Fournier and Tardy~\cite[Theorem~5]{FT} described the multiple
collisions preceding explosion in the supercritical regime.

Kinzebulatov and Yue~\cite[Theorem~3$(i)$]{KY} considered stable
particles with weakly form-bounded interactions. They constructed
weak solutions and a Feller semigroup under a smallness condition
that depends on $N$.

Salem~\cite[Theorem~2.1, fair competition case]{Salem} studied
the mean-field limit of \eqref{ks_stable}. He assumed that the
particle systems admit solutions with chaotic initial laws and
a uniform moment bound of some order in $(1,\alpha)$.
For $\alpha$ sufficiently close to $2$
and weak attraction, he proved that a subsequence of the empirical
measures converges in law to a solution of the fractional
Keller--Segel equation.

\medskip
\noindent
\textit{2. Weighted spectral gaps:}
For Brownian particles with weak logarithmic attraction
in $d\ge3$, Kinzebulatov, Madou and the author  
\cite[Theorem~1]{BKM} proved a weighted spectral gap
inequality uniform in $N$, $\xi$ and $\eps$.
Under a stronger smallness condition, they used a
cutoff version of this inequality to obtain a Gaussian
lower bound with a collision weight
\cite[Theorems~4 and~2$(ii)$]{BKM}.
For $d=2$ and $\xi=0$, they obtained the sharp
spectral gap $1/(2s)$ for $0\le\nu<4$
\cite[Theorem~3]{BKM}.

When the Brownian interaction weight belongs to $A_2$, the
associated measure is doubling and satisfies the Poincar\'e
inequality of Fabes, Kenig and Serapioni~\cite[Theorem~1.5]{FKS}.
Sturm's results~\cite{St} then yield two-sided Gaussian bounds
for the weighted Dirichlet form~\cite{BKM}.
This argument relies on strong locality and does not give a
spectral gap uniform in $N$. It does not apply directly to
$\Lambda_\alpha$.

For smooth mean-field interactions, Guillin, Liu, Wu and
Zhang~\cite[Theorem~1]{GLWZ} bounded the spectral gap from below
using the conditional one-particle gaps and the mixed second
derivatives of the interaction potential.
Becker and Menegaki~\cite[Theorem~1.1 and Proposition~3.3]{BM}
proved a spectral gap bound for weakly coupled repulsive Coulomb
gases in $d\ge3$. The bound is uniform in $N$ when the dynamics
run at speed $N$. They combined conditional
Poincar\'e inequalities with Wu's inequality~\cite[Theorem~2.1]{Wu}.
We use the same argument in Theorem~\ref{thm:gap}. Here the energy
is nonlocal and the conditional densities may be unbounded at
collisions.

\medskip
\noindent
\textit{3. Heat kernel bounds for jump processes:}
Barlow, Bass, Chen and Kassmann~\cite[Propositions~4.8 and~4.9]{BBCK}
and Chen, Kim and Kumagai~\cite[Proposition~3.2 and (3.12)]{CKK}
used weighted Poincar\'e inequalities on balls to control
logarithmic averages of the heat kernel and derive lower bounds
for symmetric jump processes. We prove an analogous estimate
on $\R^{dN}$ for both signs of the drift (see \eqref{dlog}).
A comparison argument for the adjoint equation then gives the
collision weight.

For symmetric processes with jumps along the coordinate
axes, Xu~\cite{Xu} obtained a lower bound in terms of
a product of one-dimensional stable densities
(see also \cite[Theorem~1.2]{KKK}).
Kassmann, Kim and Kumagai~\cite[Theorem~1.1]{KKK}
proved the matching upper bound. In \eqref{ks_stable}, each jump moves one particle in $\R^d$,
while the drift couples all particles.

\medskip
\noindent
\textit{4. Singular weights:}
Milman and Semenov~\cite{MS1,MS2} developed the method of
desingularizing weights for heat kernel estimates.

For a class of second-order elliptic operators with
singular coefficients, Metafune, Sobajima and
Spina~\cite{MSS} and Metafune, Negro and Spina~\cite{MNS}
obtained two-sided heat kernel bounds.
Their results cover, in particular, the relative motion
of two Brownian particles with logarithmic attraction
in $d\ge3$ (see also \cite[Remark~E.1]{BK}).

For $0<\alpha<\min\{2,d\}$, Bogdan, Grzywny, Jakubowski
and Pilarczyk~\cite[Theorem~1.1]{BGJP} obtained sharp
two-sided heat kernel bounds for the fractional
Schr\"odinger operator.
Their estimates involve the same singular weight at
the initial point $x$ and the final point $y$.

For $d\ge3$ and $1<\alpha<2$, the sharp bounds for a Hardy-type
drift involve a weight only in $y$. It is singular at the origin
for the attractive drift~\cite[Theorem~3]{KSS} and vanishes there
for the repulsive drift~\cite[Theorems~3.3 and~3.4]{KSrep}.
For $0<\alpha\le1$, see Remark~\ref{remark_zero_one}.

Under \eqref{bkcond}, in 
\cite[Theorem~2$(ii)$--$(iii)$]{BK} we constructed the limiting semigroup
for \eqref{ks_stable} and proved a weighted upper bound for its
heat kernel. We also obtained an upper bound for the relative
motion of two particles~\cite[Appendix~E.2, Theorem~8]{BK}.

Theorem~\ref{hk} gives two-sided bounds for the joint density
with the spatial decay of $p_\alpha^0$ and collision weights
depending only on $y$. For $N\ge3$, the lower bound with
the weight \eqref{match} gives the exponent $\sigma_N$ for
each pair in any collection of disjoint pairs. For $N=2$ and $d\ge3$,
integrating over the final centre of mass and setting $s=2t$
recovers the estimate of Kinzebulatov, Semenov and Szczypkowski
for the relative motion (Section~\ref{twopart}).

\subsection*{Notation and preliminaries}

We write $|x|$ for the Euclidean norm and $B(x,r)$ for the
open ball of radius $r$ centred at $x$.
For a measurable set $E$, $|E|$ denotes its Lebesgue measure
and $\mathbf 1_E$ its indicator.
We denote the surface area of the unit sphere in $\R^d$
by $|\mathbb S^{d-1}|$. We set
$a\wedge b=\min\{a,b\}$, $a\vee b=\max\{a,b\}$ and
$a_+=a\vee0$.

We write $\nabla_i$ for the gradient with respect to the
position of particle $i$.
The sum $\sum_{i<j}$ runs over all pairs $1\le i<j\le N$.
Integrals without a specified domain are taken over the
whole space of the integration variable.

\medskip

We denote by $\|\cdot\|_p$ the $L^p$ norm with respect to
Lebesgue measure and by $\|T\|_{p\to r}$ the operator norm
from $L^p$ to $L^r$. We write $T^*$ for the adjoint of $T$
with respect to Lebesgue measure.

For any positive weight $w$ on $\R^{dN}$, we write
\[
L_w^p(\R^{dN})=L^p(\R^{dN},w(x)\dd x),
\qquad
\av{f}{w}=\int_{\R^{dN}}f(x)w(x)\dd x.
\]

For a probability measure $\mu$ and a real-valued
$f\in L^2(\mu)$, we write
\[
\Var_\mu(f)
=\inf_{c\in\R}\int |f-c|^2\dd\mu
=\int |f|^2\dd\mu-\left(\int f\dd\mu\right)^2.
\]
If $\mu$ has density $q$, we also write $\Var_q(f)$.

For probability densities $q$ and $\widetilde q$ on $\R^d$,
the total variation distance is
\[
\sup_{B\in\mathcal B(\R^d)}
\left|\int_B(q(z)-\widetilde q(z))\dd z\right|
=\frac12\int_{\R^d}|q(z)-\widetilde q(z)|\dd z,
\]
where $\mathcal B(\R^d)$ is the Borel $\sigma$-algebra.

\medskip

For a positive weight $w$ on $\R^{dN}$ and a measurable
$f$, set
\[
\mathcal D_w(f)=c_{d,\alpha}\sum_{i=1}^N
\int_{\R^d}
\av{|f(\cdot+h_i)-f|^2}{w}
\frac{\dd h}{|h|^{d+\alpha}}.
\]
Thus \eqref{gap} reads
\[
\av{|f-\bar f_m|^2}{m}
\le C(d,\alpha)\,s\,\mathcal D_m(f).
\]

For $f\in H^{\alpha/2}(\R^{dN})$, the quadratic form
of $A_\alpha$ is given by
\[
\mathcal E(f):=\|A_\alpha^{1/2}f\|_2^2
=\sum_{i=1}^N
\|(-\Delta_{x^i})^{\alpha/4}f\|_2^2
=\frac12\mathcal D_1(f).
\]
The last equality follows from
\cite[Lemma~3.1]{FLS}, applied in each variable
with $s=\alpha/2$, and the definition of $\mathcal D_1$.
We also use the fractional Hardy inequality
\cite[(2.1)--(2.2)]{FLS}.
For every $g\in H^{\alpha/2}(\R^d)$ and $z_0\in\R^d$,
\[
\kappa_{d,\alpha}\int_{\R^d}
\frac{|g(z)|^2}{|z-z_0|^\alpha}\dd z
\le \|(-\Delta)^{\alpha/4}g\|_2^2.
\]

We write $\mathbb P_x$ and $\mathbb E_x$ for probability
and expectation when the process starts at $x$.

The constants $c,C>0$ may change from line to line.
Unless otherwise stated, heat kernel estimates hold for
each fixed $t>0$ in the indicated range and almost every
$x,y\in\R^{dN}$.

\section{The weighted spectral gap for stable particles}\label{spectral}

Throughout this section, $C$ depends only on $d$ and $\alpha$.

	\medskip

	We first reduce \eqref{gap} to the case $s=1$.
	The change of variables $x=s^{1/\alpha}y$ and
	$h=s^{1/\alpha}k$ gives
	\[
	|x^i-x^j|_\eps
	=s^{1/\alpha}|y^i-y^j|_{\eps s^{-2/\alpha}},
	\qquad
	s\,\frac{\dd h}{|h|^{d+\alpha}}
	=\frac{\dd k}{|k|^{d+\alpha}}.
	\]
	By \eqref{weight}, \eqref{free_kernel} and stable
	scaling~\cite[Section~2, (9)]{BGR},
	\[
	m(x)\dd x
	=\varphi_{\alpha,1,\eps s^{-2/\alpha}}(y)\,
	p_\alpha^0(1,s^{-1/\alpha}\xi,y)\dd y.
	\]
	The general case therefore follows by applying \eqref{gap}
	at time one to $y\mapsto f(s^{1/\alpha}y)$.
	Set $s=1$ and write
	\begin{equation}\label{eq:theta-K}
		\theta:=\frac{3\nu(d-\alpha)(N-1)}{2N\kappa_{d,\alpha}},
		\qquad
		K:=4\left(1+\frac{|\mathbb S^{d-1}|}{\alpha}
		e^{-(-\Delta)^{\alpha/2}}(0)\right).
	\end{equation}
	The next three lemmas hold for $0\le\theta\le1$.
	Condition \eqref{smallness} is needed only when summing
	the influences in the proof of Theorem~\ref{thm:gap}.
	
	Fix $i\in\{1,\ldots,N\}$ and the positions $x^j$, $j\ne i$.
	Denote by $z\in\R^d$ the position of particle $i$ and by
	\[
	p_i(z):=e^{-(-\Delta)^{\alpha/2}}(z-\xi^i)
	\]
	its free density at time one.
	The factors in \eqref{weight} involving particle $i$
	form the product $W(z)$, where
	\begin{equation}\label{eq:F-W}
		F(z):=1+|z|_\eps^{-(d-\alpha)/2},
		\qquad
		W(z):=\prod_{j\ne i}F(z-x^j)^{\theta/(N-1)}.
	\end{equation}
	To obtain the conditional density of particle $i$,
	we first establish uniform bounds on the moments of $W$
	with respect to $p_i(z)\dd z$.

	\begin{lemma}\label{lem:gap-weight}
		Uniformly in the positions of the other particles, we have
		\begin{equation}\label{moment}
			\sup_{y\in\R^d}\int_{\R^d}F(z-y)^2p_i(z)\dd z\le K,
		\end{equation}
		\begin{equation}\label{eq:W-first-moment}
			1\le\int_{\R^d}W(z)p_i(z)\dd z
			\le\left(\int_{\R^d}W(z)^2p_i(z)\dd z\right)^{1/2}
			\le\sqrt K,
		\end{equation}
		and
		\begin{equation}\label{ball}
			\sup_{y\in\R^d}\int_{B(y,1)}W(z)\dd z\le C. 
		\end{equation}
	\end{lemma}
	\begin{proof}
		Since $|z|_\eps\ge |z|$, we have
		\[
		F(z)^2\le 4\left(1+
		\frac{\mathbf 1_{\{|z|<1\}}}{|z|^{d-\alpha}}\right),
		\qquad z\ne0.
		\]
		As $p_i$ is a probability density and, by Fourier inversion,
		$\|p_i\|_\infty=e^{-(-\Delta)^{\alpha/2}}(0)$, we obtain
		\[
		\int_{\R^d}F(z-y)^2p_i(z)\dd z
		\le 4\left(1+\|p_i\|_\infty
		\int_{B(0,1)}\frac{\dd z}{|z|^{d-\alpha}}\right)=K.
		\]
		This proves \eqref{moment}. Since $0\le\theta\le1$, the weighted arithmetic--geometric
		mean inequality gives
		\begin{equation}\label{agm}
			1\le W(z)\le W(z)^2
			\le 1-\theta+\frac{\theta}{N-1}
			\sum_{j\ne i}F(z-x^j)^2.
		\end{equation}
		Integrating against $p_i(z)\dd z$ and using \eqref{moment},
		we obtain
		\[
		\int_{\R^d}W(z)^2p_i(z)\dd z
		\le 1-\theta+\theta K\le K.
		\]
		Thus \eqref{eq:W-first-moment} follows by Cauchy--Schwarz. Finally, the same bound on $F^2$ gives, for every
		$y\in\R^d$ and $j\ne i$,
		\[
		\int_{B(y,1)}F(z-x^j)^2\dd z
		\le 4\left(|B(0,1)|+\frac{|\mathbb S^{d-1}|}{\alpha}\right).
		\]
		Integrating \eqref{agm} over $B(y,1)$ yields \eqref{ball}.
	\end{proof}
	
	We first show that $m(x)\dd x$ has finite mass.
	Since $F\ge1$, omitting factors from $W$ can only
	decrease its value. Thus, by \eqref{eq:W-first-moment},
	\[
	\int_{\R^d}p_i(z)\prod_{j<i}F(z-x^j)^{\theta/(N-1)}\dd z
	\le\sqrt K,\qquad i=2,\ldots,N.
	\]
	Applying this estimate successively in $x^N,\ldots,x^2$
	and using $\int_{\R^d}p_1(z)\dd z=1$, we obtain
	\begin{equation}\label{eq:weighted-mass}
		1\le\av{1}{m}\le K^{(N-1)/2},
	\end{equation}
	where the lower bound follows from
	$\varphi_{\alpha,1,\eps}\ge1$.
	Define the probability measure
	\[
	\dd\mu(x):=\frac{m(x)\dd x}{\av{1}{m}}.
	\]
	Under $\mu$, the conditional density of $x^i$ given
	$(x^j)_{j\ne i}$ is
	\begin{equation}\label{eq:conditional-density}
		q(z):=\frac{p_i(z)W(z)}
		{\displaystyle\int_{\R^d}p_i(y)W(y)\dd y}.
	\end{equation}
	Indeed, the factors independent of $x^i$ cancel
	upon normalization almost everywhere.
	By \eqref{eq:W-first-moment}, the denominator lies
	in $[1,\sqrt K]$. Hence \eqref{eq:conditional-density}
	defines a version of the conditional density for every
	choice of the remaining positions, even when $\eps=0$
	and some of them coincide.
	
	To compare $q$ with $p_i$ in the next lemma, we use
	the stable density estimate~\cite[(4)]{BGR} at time one,
	\begin{equation}\label{eq:stable-density}
		\frac{1}{C(1+|z|)^{d+\alpha}}
		\le e^{-(-\Delta)^{\alpha/2}}(z)
		\le\frac{C}{(1+|z|)^{d+\alpha}},
		\qquad z\in\R^d.
	\end{equation}

\begin{lemma}[Conditional Poincar\'e inequality]\label{lem:gap-conditional}
	Every real-valued $g\in L^2(\R^d,q(z)\dd z)$ satisfies
	\begin{equation}\label{conditional}
		\Var_q(g)\le C\,c_{d,\alpha}
		\int_{\R^d}\int_{\R^d}
		\frac{|g(z+h)-g(z)|^2}{|h|^{d+\alpha}}
		q(z)\dd z\dd h.
	\end{equation}
\end{lemma}
	\begin{proof}
		Since $W\ge1$, \eqref{eq:W-first-moment} and
		\eqref{eq:conditional-density} give
		\[
		\frac{1}{\sqrt K}p_i(z)\le q(z)\le p_i(z)W(z).
		\]
		In particular, $g\in L^2(\R^d,p_i(z)\dd z)$.
		
		We first establish the Poincar\'e inequality for the
		free stable law. By the L\'evy--It\^o decomposition
		\cite[Theorem~2.4.16]{Applebaum}, the jumps of $Z^i$
		on $(0,1]$ form a Poisson random measure with intensity
		$
		c_{d,\alpha}\frac{\dd s\dd h}{|h|^{d+\alpha}}.
		$
		Adding a jump of size $h$ at any time $s\in(0,1]$
		changes $Z_1^i$ into $Z_1^i+h$.
		Thus, applying the Poisson Poincar\'e inequality
		\cite[(18.1) and Theorem~18.7]{LP} to
		$g(\xi^i+Z_1^i)$, we obtain
		\begin{equation}\label{free}
			\begin{aligned}
				\Var_{p_i}(g)
				&\le c_{d,\alpha}\int_{\R^d}
				\mathbb E\left[
				|g(\xi^i+Z_1^i+h)-g(\xi^i+Z_1^i)|^2
				\right]\frac{\dd h}{|h|^{d+\alpha}}\\
				&=c_{d,\alpha}\int_{\R^d}\int_{\R^d}
				\frac{|g(z+h)-g(z)|^2}{|h|^{d+\alpha}}
				p_i(z)\dd z\dd h,
			\end{aligned}
		\end{equation}
		since $\xi^i+Z_1^i$ has density $p_i$.

		The density $q$ may be unbounded near the points $x^j$,
		$j\ne i$. We therefore compare its average over a unit
		ball with the free density $p_i$.
		
		By \eqref{eq:stable-density}, $p_i(z)\le C p_i(y)$ whenever
		$z\in B(y,1)$. Thus \eqref{ball} yields
		\begin{equation}\label{eq:q-average}
			\int_{B(y,1)}q(z)\dd z
			\le C p_i(y)\int_{B(y,1)}W(z)\dd z
			\le C p_i(y).
		\end{equation}
		
		Set $c=\int_{\R^d}g(z)p_i(z)\dd z$. Averaging the inequality
		\[
		|g(z)-c|^2
		\le 2|g(z+h)-g(z)|^2+2|g(z+h)-c|^2
		\]
		over $h\in B(0,1)$ and integrating against $q(z)\dd z$,
		we obtain, after setting $y=z+h$ in the second term,
		\[
		\begin{aligned}
			\Var_q(g)
			&\le \frac{2}{|B(0,1)|}
			\int_{B(0,1)}\int_{\R^d}
			|g(z+h)-g(z)|^2q(z)\dd z\dd h\\
			&\quad+\frac{2}{|B(0,1)|}
			\int_{\R^d}|g(y)-c|^2
			\left(\int_{B(y,1)}q(z)\dd z\right)\dd y.
		\end{aligned}
		\]
		Since $|h|^{-d-\alpha}\ge1$ for $0<|h|<1$,
		\eqref{eq:q-average} gives
		\[
		\Var_q(g)\le C\int_{\R^d}\int_{\R^d}
		\frac{|g(z+h)-g(z)|^2}{|h|^{d+\alpha}}
		q(z)\dd z\dd h+C\Var_{p_i}(g).
		\]
		The assertion follows from \eqref{free} and $p_i\le\sqrt K\,q$.
	\end{proof}

	To apply Wu's inequality, we next estimate the effect of moving one particle on the conditional law of another.
	
	\begin{lemma}[Influence of one particle]\label{lem:gap-influence}
		Let $q$ and $\widetilde q$ be the conditional densities
		of $x^i$ before and after moving a single particle $j\ne i$.
		Then
		\begin{equation}\label{eq:influence}
			\sup_{B\in\mathcal B(\R^d)}
			\left|\int_B(q(z)-\widetilde q(z))\dd z\right|
			\le\frac{2K\theta}{N-1}.
		\end{equation}
	\end{lemma}
	
	\begin{proof}
		Let $q_0$ be the probability density obtained from
		\eqref{eq:conditional-density} by removing the factor involving
		$x^j$ and renormalizing. For $x^j=y$, write
		\begin{equation}\label{eq:q-one-factor}
			q(z)=\frac{F(z-y)^{\theta/(N-1)}}{D_y}\,q_0(z),
			\qquad
			D_y:=\int_{\R^d}F(z-y)^{\theta/(N-1)}q_0(z)\dd z.
		\end{equation}
		Since $F\ge1$, we have $D_y\ge1$, $q\ge q_0/D_y$
		and $q_0\le p_iW$. Moreover, by concavity,
		\begin{equation}\label{eq:one-factor-concavity}
			0\le F(z-y)^{\theta/(N-1)}-1
			\le\frac{\theta}{N-1}\bigl(F(z-y)-1\bigr).
		\end{equation}
		Hence, by Cauchy--Schwarz, \eqref{moment} and
		\eqref{eq:W-first-moment},
		\[
		\begin{aligned}
			\sup_B\left|\int_B(q-q_0)\dd z\right|
			&=\int_{\R^d}(q_0-q)_+\dd z\\
			&\le 1-D_y^{-1}\le D_y-1\\
			&\le\frac{\theta}{N-1}
			\int_{\R^d}F(z-y)W(z)p_i(z)\dd z\\
			&\le\frac{K\theta}{N-1}.
		\end{aligned}
		\]
		The same bound holds for $\widetilde q$, since $q_0$ is
		independent of $x^j$. The triangle inequality yields
		\eqref{eq:influence}.
	\end{proof}
	
\medskip
	
	\begin{proof}[Proof of Theorem~\ref{thm:gap}]
		Under \eqref{smallness}, we have $0\le\theta<1$, so
		\eqref{eq:weighted-mass} gives $0<\av{1}{m}<\infty$.
		Let $f\in L_m^2(\R^{dN})$ be real-valued.
		
		We apply Wu's inequality with the discrete metric
		$\mathbf 1_{\{z\ne z'\}}$ on $\R^d$. This metric is
		Borel measurable and bounded by one, so the second
		moment condition in \cite[Theorem~2.1]{Wu} is automatic.
		
		For the discrete metric, the Dobrushin matrix
		$(c_{ij})_{1\le i,j\le N}$ is given by
		\cite[Section~2.1]{Wu}
		\[
		c_{ii}=0,\qquad
		c_{ij}:=\sup_{q,\widetilde q}
		\sup_{B\in\mathcal B(\R^d)}
		\left|\int_B(q(z)-\widetilde q(z))\dd z\right|,
		\qquad i\ne j,
		\]
		where the first supremum is taken over all pairs of
		conditional densities $q,\widetilde q$ as in
		Lemma~\ref{lem:gap-influence}.
		Thus $c_{ij}$ measures the influence of particle $j$
		on the conditional law of particle $i$.
		
		By Lemma~\ref{lem:gap-influence} and \eqref{smallness},
		\[
		c_{ij}\le\frac{2K\theta}{N-1}
		=\frac{3K\nu(d-\alpha)}{N\kappa_{d,\alpha}}
		\le\frac{1}{2N},\qquad j\ne i.
		\]
		Hence
		\[
		\max_{1\le i\le N}\sum_{j\ne i}c_{ij}
		\le\frac{N-1}{2N}<\frac12.
		\]
		The spectral radius of the Dobrushin matrix is
		therefore less than $1/2$. Wu's inequality
		\cite[Theorem~2.1, (2.4)]{Wu} yields
		\begin{equation}\label{eq:Wu}
			\Var_\mu(f)\le
			2\sum_{i=1}^N\int_{\R^{dN}}
			\Var_\mu\!\left(f\,\middle|\,(x^j)_{j\ne i}\right)
			\dd\mu(x).
		\end{equation}
		
		Fix $i$. By Fubini's theorem and
		\eqref{eq:conditional-density}, the function
		\[
		g(z):=f(x^1,\ldots,x^{i-1},z,x^{i+1},\ldots,x^N)
		\]
		belongs to $L^2(\R^d,q(z)\dd z)$ for almost every
		choice of the remaining positions. Moreover,
		\[
		\Var_\mu\!\left(f\,\middle|\,(x^j)_{j\ne i}\right)
		=\Var_q(g),
		\qquad
		g(x^i+h)-g(x^i)=f(x+h_i)-f(x).
		\]
		Applying Lemma~\ref{lem:gap-conditional} to $g$,
		integrating over the remaining positions and using
		\eqref{eq:Wu}, we obtain
		\[
		\Var_\mu(f)\le C\,c_{d,\alpha}\sum_{i=1}^N
		\int_{\R^d}\int_{\R^{dN}}
		|f(x+h_i)-f(x)|^2\dd\mu(x)
		\frac{\dd h}{|h|^{d+\alpha}}.
		\]
		Since $\int_{\R^{dN}}f\dd\mu=\bar f_m$, multiplying
		by $\av{1}{m}$ gives \eqref{gap} for $s=1$.
		The initial change of variables yields the result
		for every $s>0$.
	\end{proof}
	
\begin{remark}[A larger range of $\nu$]
	Theorem~\ref{thm:gap} remains valid under the weaker
	condition
	\begin{equation}\label{eq:nu-gap-range}
		0\le\nu\le
		\frac{4\kappa_{d,\alpha}}{3(d-\alpha)(1+2\log K)}.
	\end{equation}
	Indeed, since $K\ge4$, we have
	\[
	\theta\le\frac{2(N-1)}{N(1+2\log K)}<1.
	\]
	Thus Lemmas~\ref{lem:gap-weight} and~\ref{lem:gap-conditional}
	still apply. It remains to show that
	$c_{ij}\le1/(2N)$ for every $j\ne i$.
	We use the notation of \eqref{eq:q-one-factor}.
	Recall that $q_0$ is independent of $x^j=y$ and
	\[
	q(z)=\frac{F(z-y)^{\theta/(N-1)}}{D_y}q_0(z)
	\ge\frac{q_0(z)}{D_y}.
	\]
	We therefore seek an upper bound on $D_y$ uniform in $y$. By the weighted arithmetic--geometric mean inequality,
	\[
	F(z-y)^{2-\theta}W(z)
	\le\left(1-\frac{\theta}{2}\right)F(z-y)^2
	+\frac{\theta}{2(N-1)}\sum_{k\ne i}F(z-x^k)^2.
	\]
	Since $q_0\le p_iW$, integrating against $p_i(z)\dd z$
	and using \eqref{moment} gives
	\[
	\int_{\R^d}F(z-y)^{2-\theta}q_0(z)\dd z
	\le\left(1-\frac{\theta}{2}\right)K
	+\frac{\theta}{2}K=K.
	\]
	As $q_0$ is a probability density and
	$\theta/(N-1)\le 2-\theta$, H\"older's inequality yields
	\[
	\begin{aligned}
		D_y
		&=\int_{\R^d}F(z-y)^{\theta/(N-1)}q_0(z)\dd z\\
		&\le\left(\int_{\R^d}F(z-y)^{2-\theta}q_0(z)\dd z
		\right)^{\frac{\theta}{(N-1)(2-\theta)}}\\
		&\le K^{\frac{\theta}{(N-1)(2-\theta)}}.
	\end{aligned}
	\]
	By \eqref{eq:nu-gap-range},
	\[
	\frac{\theta\log K}{(N-1)(2-\theta)}
	\le\frac{\log K}{1+2N\log K}
	\le\frac{1}{2N}.
	\]
	Hence $D_y\le e^{1/(2N)}$ uniformly in $y$. Since both $q$ and $\widetilde q$ are bounded below
	by $e^{-1/(2N)}q_0$, we obtain
	\[
	\begin{aligned}
		\sup_B\left|\int_B(q-\widetilde q)\dd z\right|
		&=1-\int_{\R^d}\min\{q(z),\widetilde q(z)\}\dd z\\
		&\le 1-e^{-1/(2N)}
		\le\frac{1}{2N}.
	\end{aligned}
	\]
	Thus $c_{ij}\le1/(2N)$, and the proof of
	Theorem~\ref{thm:gap} applies without further changes.
\end{remark}	
	
\begin{remark}[Finiteness of the weighted mass]
	The measure $m(x)\dd x$ has finite mass for every
	$N\ge2$, $s>0$, $\eps\ge0$ and $\xi\in\R^{dN}$
	if and only if
	\begin{equation}\label{eq:nu-mass-range}
		0\le\nu<\frac{8d\,\kappa_{d,\alpha}}{3(d-\alpha)^2}.
	\end{equation}
	
	By scaling and monotonicity of the weight in $\eps$,
	it suffices to consider $s=1$ and $\eps=0$. Set
	\[
	\gamma:=\frac{3\nu(d-\alpha)}{4\kappa_{d,\alpha}}.
	\]
	Then
	\[
	\varphi_{\alpha,1,0}(x)
	=\prod_{i<j}F(x^i-x^j)^{2\gamma/N}.
	\]
	
	To prove necessity, take $N=2$. In this case the weight
	reduces to $F(x^1-x^2)^\gamma$. Since the free densities
	are continuous and strictly positive, finiteness of
	$\av{1}{m}$ requires
	\[
	\int_{B(0,1)}F(z)^\gamma\dd z<\infty.
	\]
	In polar coordinates, this condition becomes
	\[
	\int_0^1 r^{d-1-\gamma(d-\alpha)/2}\dd r<\infty.
	\]
	The integral is finite precisely when
	$\gamma(d-\alpha)<2d$, which is equivalent to
	\eqref{eq:nu-mass-range}. At the critical value,
	it diverges logarithmically.
	
	Conversely, assume \eqref{eq:nu-mass-range}.
	Since each pair occurs twice in the product below,
	the arithmetic--geometric mean inequality gives
	\[
	\begin{aligned}
		\varphi_{\alpha,1,0}(x)
		&=\left(\prod_{i=1}^N\prod_{j\ne i}
		F(x^i-x^j)^\gamma\right)^{1/N}\\
		&\le\frac1N\sum_{i=1}^N
		\prod_{j\ne i}F(x^i-x^j)^\gamma.
	\end{aligned}
	\]
	Moreover, since $F(z)\le2$ for $|z|\ge1$,
	\[
	\begin{aligned}
		\sup_{y\in\R^d}\int_{\R^d}F(z-y)^\gamma p_j(z)\dd z
		&\le\|p_j\|_\infty
		\int_{B(0,1)}F(z)^\gamma\dd z+2^\gamma\\
		&\le C(d,\alpha,\nu).
	\end{aligned}
	\]
	For each $i$, fixing $x^i$ and integrating successively
	in $x^j$, $j\ne i$, we obtain
	\[
	\av{1}{m}\le C(d,\alpha,\nu)^{N-1}<\infty.
	\]
	
	A natural question is whether \eqref{gap} holds
	throughout the range \eqref{eq:nu-mass-range} with
	a constant $C(d,\alpha,\nu)$ independent of
	$N$, $s$, $\eps$ and $\xi$.
\end{remark}

	\bigskip

\section{Two-sided heat kernel bounds}\label{heat}

Throughout this section, we assume that $1<\alpha<2$,
$\nu>0$ and that either \eqref{bkcond} or \eqref{twocond}
holds. Unless otherwise stated, the constants $c,C>0$
depend only on $d,\alpha,N,\nu$.

\subsection{The collision exponents}\label{powers}
Set $\mathcal C(0)=0$. For $0<\gamma<d-\alpha$, the Riesz
kernel identity~\cite[(3.3)--(3.5)]{FLS} gives
\begin{equation}\label{riesz}
	(-\Delta)^{\alpha/2}|z|^{-\gamma}
	=\mathcal C(\gamma)|z|^{-\gamma-\alpha}
	\qquad\text{in }\mathcal D'(\R^d).
\end{equation}
For $0<2\gamma<d-\alpha$ and $z\ne0$, expanding the
square and applying \eqref{riesz} with exponents $\gamma$
and $2\gamma$ gives
\begin{equation}\label{squarejump}
	c_{d,\alpha}\int_{\R^d}
	\left(\frac{|z|^\gamma}{|z+h|^\gamma}-1\right)^2
	\frac{\dd h}{|h|^{d+\alpha}}
	=\mathcal R(\gamma)|z|^{-\alpha}.
\end{equation}
Here we first integrate over $|h|>\delta$ and then let
$\delta\downarrow0$. Taking $|z|=1$, we see that the integrand is positive and
strictly increasing in $\gamma$ for almost every $h$.
Hence $\mathcal R$ is positive and strictly increasing.

\begin{lemma}\label{lem:hk-powers}
	Let $d\ge2$, $N\ge2$, $1<\alpha<2$ and $\nu>0$.
	Assume \eqref{bkcond} or \eqref{twocond}.
	Then \eqref{pairroot} has a unique solution
	$\sigma_N\in(0,d-\alpha)$.
	
	For $N\ge3$, equations \eqref{minusroot} and \eqref{plusroot}
	have unique solutions $\sigma_-$ and $\sigma_+$, respectively,
	in $\bigl(0,\frac{d-\alpha}{2(N-1)}\bigr)$. Moreover,
	\begin{equation}\label{order}
		0<\sigma_-<\sigma_N<\sigma_+
		<\frac{3\nu(d-\alpha)^2}{4N\kappa}
		<\frac{d-\alpha}{2(N-1)}.
	\end{equation}
	The last two inequalities also hold for $N=2$ under
	\eqref{bkcond}.
\end{lemma}

\begin{proof}
	\text{1. Properties of $\mathcal C$.}
	Extend $\mathcal C$ by continuity to $[0,d-\alpha]$.
	It vanishes at both endpoints and is symmetric about
	$(d-\alpha)/2$, where it equals $\kappa$.
	
	We first prove that $\mathcal C$ is strictly concave.
	Fix $|z|=1$ and let $0<\gamma_1<\gamma_2<d-\alpha$.
	Using \eqref{riesz} with the same symmetric truncation as
	in \eqref{squarejump}, we obtain
	\[
	\begin{aligned}
		&2\mathcal C\left(\frac{\gamma_1+\gamma_2}{2}\right)
		-\mathcal C(\gamma_1)-\mathcal C(\gamma_2)
		=c_{d,\alpha}\int_{\R^d}
		\frac{\bigl(|z+h|^{-\gamma_1/2}
			-|z+h|^{-\gamma_2/2}\bigr)^2}
		{|h|^{d+\alpha}}\dd h>0.
	\end{aligned}
	\]
	The numerator is $O(|h|^2)$ at $h=0$, locally integrable
	at $h=-z$ and bounded at infinity.
	This proves strict concavity by continuity.
	By symmetry, $\mathcal C$ is strictly increasing on
	$\bigl(0,\frac{d-\alpha}{2}\bigr)$.
	
	By the recurrence formula for the Gamma function,
	\[
	\frac{\mathcal C(\gamma)}{\gamma(d-\alpha-\gamma)}
	=2^{\alpha-2}
	\frac{\Gamma((\gamma+\alpha)/2)}{\Gamma(1+\gamma/2)}
	\frac{\Gamma((d-\gamma)/2)}
	{\Gamma(1+(d-\alpha-\gamma)/2)}.
	\]
	Since $(\log\Gamma)''$ is decreasing on $(0,\infty)$ and
	$\alpha/2<1$, both Gamma ratios are log-convex in $\gamma$.
	Their product is symmetric about $(d-\alpha)/2$ and hence
	attains its minimum there. Thus
	\begin{equation}\label{eq:hk-parabola}
		\mathcal C(\gamma)\ge
		\frac{4\kappa}{(d-\alpha)^2}\gamma(d-\alpha-\gamma),
		\qquad 0<\gamma<d-\alpha.
	\end{equation}
	
	\text{2. The pair exponent $\sigma_N$.}
	Since $\mathcal C$ is strictly concave and
	$\mathcal C(d-\alpha)=0$, the quotient
	$\mathcal C(\gamma)/(d-\alpha-\gamma)$ is strictly
	increasing on $(0,d-\alpha)$.
	It tends to zero at the left endpoint and, by
	\eqref{eq:hk-parabola}, to a limit at least
	$4\kappa/(d-\alpha)$ at the right endpoint.
	
	Under either assumption, $\nu/N<4\kappa/(d-\alpha)$.
	Hence \eqref{pairroot} has a unique solution, and
	\eqref{eq:hk-parabola} gives
	\begin{equation}\label{eq:hk-pair-bound}
		0<\sigma_N\le\frac{\nu(d-\alpha)^2}{4N\kappa}.
	\end{equation}
	Under \eqref{bkcond}, we also have
	\begin{equation}\label{eq:hk-power-smallness}
		\frac{3\nu(d-\alpha)}{2N}<\frac{\kappa}{N-1},
	\end{equation}
	since $D_{d,\alpha}\ge d-\alpha$.
	This proves the claim for $N=2$, since $\sigma_+=\sigma_2$.
	
	\text{3. The exponents $\sigma_-$ and $\sigma_+$.}
	Let $N\ge3$. Then \eqref{bkcond} holds.
	Combining \eqref{eq:hk-pair-bound} and
	\eqref{eq:hk-power-smallness}, we obtain
	\[
	\sigma_N\le\frac{\nu(d-\alpha)^2}{4N\kappa}
	<\frac{d-\alpha}{6(N-1)}
	<\frac{d-\alpha}{2(N-1)}.
	\]
By \eqref{squarejump}, $\mathcal R$ is positive and increasing.
	Thus the left-hand side of \eqref{minusroot} is strictly
	increasing on $\bigl(0,\frac{d-\alpha}{2(N-1)}\bigr)$.
	It vanishes at zero and, by \eqref{pairroot}, exceeds the
	right-hand side at $\sigma_N$ by
	\[
	(N-2)\left(\mathcal R(\sigma_N)
	+\frac{\nu}{2N}\sigma_N\right)>0.
	\]
	Hence \eqref{minusroot} has a unique solution in this interval,
	with $0<\sigma_-<\sigma_N$.
	
	For \eqref{plusroot}, subtract the right-hand side from the left.
	The resulting function is strictly concave and negative at zero.
	It is also negative at $\sigma_N$, since concavity of
	$\mathcal C$, $\mathcal C(0)=0$ and \eqref{pairroot} give
	\[
	\frac{\mathcal C((N-1)\sigma_N)}{N-1}
	\le\mathcal C(\sigma_N)
	=\frac{\nu}{N}(d-\alpha-\sigma_N)
	<\frac{\nu}{N}\bigl(d-\alpha+(N-3)\sigma_N\bigr).
	\]
	At the right endpoint, the left-hand side of \eqref{plusroot}
	equals $\kappa/(N-1)$, while the right-hand side is less than
	$3\nu(d-\alpha)/(2N)$.
	By \eqref{eq:hk-power-smallness}, the difference is positive
	there. Thus \eqref{plusroot} has exactly one solution in the
	interval, and $\sigma_N<\sigma_+$.
	
	Finally, concavity on $\bigl[0,\frac{d-\alpha}{2}\bigr]$
	and \eqref{plusroot} give
	\[
	\frac{2\kappa}{d-\alpha}\sigma_+
	\le\frac{\mathcal C((N-1)\sigma_+)}{N-1}
	=\frac{\nu}{N}\bigl(d-\alpha+(N-3)\sigma_+\bigr)
	<\frac{3\nu(d-\alpha)}{2N}.
	\]
	Together with \eqref{eq:hk-power-smallness}, this proves
	\eqref{order}.
\end{proof}

\subsection{The regularized semigroups}\label{prelim}

For $\eps>0$, write $b_\eps=b_{\alpha,\eps}$, where
\[
b_{\eps,i}(y):=\frac{\nu}{N}\sum_{j\ne i}
\frac{y^i-y^j}{|y^i-y^j|_\eps^\alpha},
\qquad 1\le i\le N.
\]
Set $\Lambda_{\alpha,\eps}=A_\alpha+b_\eps\cdot\nabla$
and $Z_s=(Z_s^1,\ldots,Z_s^N)$.

The regularized particle system \eqref{ks_stable} is
given by
\[
X_s^\eps=x+Z_s-\int_0^s b_\eps(X_v^\eps)\dd v.
\]
We denote its transition semigroup by
$P_s^\eps=e^{-s\Lambda_{\alpha,\eps}}$.

To prove the lower heat kernel bound, we also consider
the system obtained by reversing the sign of the drift,
\[
Y_s^\eps=x+Z_s+\int_0^s b_\eps(Y_v^\eps)\dd v,
\]
with transition semigroup
$Q_s^\eps=e^{-s(A_\alpha-b_\eps\cdot\nabla)}$.

The reason for introducing this repulsive system is
that the adjoint of the generator of $X^\eps$ is
\[
-\Lambda_{\alpha,\eps}^*
=-A_\alpha+b_\eps\cdot\nabla+\operatorname{div}b_\eps.
\]
Thus it differs from the generator of $Y^\eps$ only
by the potential
\begin{equation}\label{eq:hk-div}
	\operatorname{div}b_\eps(y)
	=\frac{2\nu}{N}\sum_{i<j}
	\frac{(d-\alpha)|y^i-y^j|^2+d\eps}
	{|y^i-y^j|_\eps^{\alpha+2}}\ge0.
\end{equation}
Consequently,
\[
(P_s^\eps)^*f\ge Q_s^\eps f,\qquad f\ge0.
\]
We use this comparison in Lemma~\ref{lem:hk-diag}
to obtain a lower bound near the diagonal.

\medskip

We first justify the use of the backward and forward
equations for fixed $\eps>0$.
Let $T_s^\eps$ denote either $P_s^\eps$ or $Q_s^\eps$,
and let $\Phi_s(x)$ be the corresponding solution
starting from $x$.

Since $b_\eps$ is smooth and bounded together with all
its derivatives, subtracting $Z_s$ reduces each system
to an ordinary integral equation for each noise path.
Solving this equation forwards and backwards shows that
$x\mapsto\Phi_s(x)$ is a smooth diffeomorphism.
Differentiation with respect to the initial position
and Gronwall's inequality give bounds on the spatial
derivatives of $\Phi_s$ and $\Phi_s^{-1}$, uniformly
in the noise path on bounded time intervals.

For $f\in C_c^\infty(\R^{dN})$, we have
\[
T_s^\eps f(x)=\mathbb E[f(\Phi_s(x))].
\]
The change of variables $y=\Phi_s(x)$ gives
\[
(T_s^\eps)^*f(y)
=\mathbb E\left[
f(\Phi_s^{-1}(y))
\left|\det\nabla\Phi_s^{-1}(y)\right|
\right].
\]
Differentiating both representations up to order two
and using the derivative bounds on the flow and its
inverse, we obtain, for every $T>0$ and
$1\le r\le\infty$,
\begin{equation}\label{eq:hk-regularity}
	\sup_{0\le s\le T}
	\left(
	\|T_s^\eps f\|_{W^{2,r}}
	+\|(T_s^\eps)^*f\|_{W^{2,r}}
	\right)
	\le C_{\eps,T,r}\|f\|_{W^{2,r}}.
\end{equation}

Moreover, using second differences for $|h|\le1$
and translation invariance of the $L^r$ norm for
$|h|>1$, we obtain
\begin{equation}\label{eq:hk-generator-bound}
	\|A_\alpha f\|_r
	\le C\bigl(\|\nabla^2 f\|_r+\|f\|_r\bigr).
\end{equation}

It\^o's formula and the semigroup property yield
the regularized backward equation
\begin{equation}\label{eq:hk-backward}
	\partial_s T_s^\eps f
	=-A_\alpha T_s^\eps f
	\mp b_\eps\cdot\nabla T_s^\eps f.
\end{equation}
By duality, the corresponding forward equation is
\begin{equation}\label{eq:hk-forward}
	\partial_s(T_s^\eps)^*f
	=-A_\alpha(T_s^\eps)^*f
	\pm\operatorname{div}\bigl(
	b_\eps(T_s^\eps)^*f\bigr).
\end{equation}
The upper and lower signs correspond to $P_s^\eps$
and $Q_s^\eps$, respectively.

By \eqref{eq:hk-regularity} and
\eqref{eq:hk-generator-bound}, the right-hand sides
of \eqref{eq:hk-backward} and \eqref{eq:hk-forward}
are locally bounded in time with values in $L^r$.
Thus both equations hold in integrated form in
$L^r(\R^{dN})$ for $1\le r<\infty$.

The constant in \eqref{eq:hk-regularity} may depend
on $\eps$. We now establish estimates uniform in
$\eps>0$, beginning with the mean displacement
of the particles.

\begin{lemma}[Uniform displacement bound]\label{lem:hk-disp}
	For every $s>0$,
	\begin{equation}\label{disp}
		\sup_{\eps>0}\sup_{x\in\R^{dN}}
		\mathbb E_x|X_s^\eps-x|
		\le C s^{1/\alpha}.
	\end{equation}
	The same estimate holds for $Y_s^\eps$.
\end{lemma}
\begin{proof}
	By stable scaling and the identity
	\[
	s^{1-1/\alpha}b_\eps(s^{1/\alpha}y)
	=b_{\eps s^{-2/\alpha}}(y),
	\]
	it suffices to prove \eqref{disp} for $s=1$.
	
	\medskip
	\noindent
	\text{Step 1. (Construction of a smooth map).}
	Since each pair in the drift acts through
	$\nabla_i-\nabla_j$, we construct a smooth map
	$\pi:\R^{dN}\to\R^{dN}$ satisfying
	\begin{subequations}\label{eq:hk-pi}
		\begin{equation}\label{eq:hk-pi-bounds}
			|\pi(y)-y|+|\nabla\pi(y)|+|\nabla^2\pi(y)|
			\le C
		\end{equation}
		and
		\begin{equation}\label{eq:hk-pi-diff}
			|(\nabla_i-\nabla_j)\pi(y)|
			\le C(1\wedge|y^i-y^j|),
			\qquad i\ne j.
		\end{equation}
	\end{subequations}
	We shall also use this map in the estimates for the
	adjoint equation.
	
	Join particles $i$ and $j$ whenever $|y^i-y^j|\le3$.
	Let $\widetilde\pi^i(y)$ be the mean position of the
	particles in the connected component containing $i$.
	Since each component has diameter at most $3(N-1)$,
	\[
	|\widetilde\pi^i(y)-y^i|\le3(N-1).
	\]
	
	Let $\rho\in C_c^\infty(\R^{dN})$ be a nonnegative radial
	function supported in $B(0,1/2)$ with integral one.
	Set
	\[
	\pi:=\rho*\widetilde\pi.
	\]
	By symmetry,
	\[
	\pi(y)-y
	=\int_{\R^{dN}}\rho(z)
	\bigl(\widetilde\pi(y-z)-(y-z)\bigr)\dd z.
	\]
	Since $\widetilde\pi-\mathrm{id}$ is bounded,
	\eqref{eq:hk-pi-bounds} follows by differentiation
	of the convolution.
	
	If $|y^i-y^j|\le2$, then
	\[
	|(y^i-z^i)-(y^j-z^j)|\le3,
	\qquad z\in\operatorname{supp}\rho.
	\]
	Thus $\widetilde\pi^i(y-z)=\widetilde\pi^j(y-z)$
	and hence $\pi^i(y)=\pi^j(y)$.
	By symmetry under permutations of the particles,
	interchanging $y^i$ and $y^j$ leaves $\pi(y)$ unchanged
	in this region. Consequently,
	\[
	(\nabla_i-\nabla_j)\pi(y)=0
	\qquad\text{when }y^i=y^j.
	\]
	The mean value theorem and \eqref{eq:hk-pi-bounds}
	give \eqref{eq:hk-pi-diff}.
	In particular, for $N=2$ and $|y^1-y^2|\le2$,
	\[
	\pi^1(y)=\pi^2(y)=\frac{y^1+y^2}{2}.
	\]
	
	\medskip
	\noindent
	\text{Step 2. (The displacement estimate).}
	For fixed $x\in\R^{dN}$, set
	\[
	f_x(y):=\bigl(1+|\pi(y)-x|^2\bigr)^{1/2}.
	\]
	By \eqref{eq:hk-pi-bounds},
	\[
	|y-x|\le f_x(y)+C,\qquad f_x(x)\le C.
	\]
	Grouping the drift terms by pairs and using
	\eqref{eq:hk-pi-diff}, we obtain
	\[
	\begin{aligned}
		|b_\eps(y)\cdot\nabla f_x(y)|
		&\le\frac{\nu}{N}\sum_{i<j}
		\frac{|y^i-y^j|}{|y^i-y^j|_\eps^\alpha}
		|(\nabla_i-\nabla_j)f_x(y)|\\
		&\le C\frac{\nu}{N}\sum_{i<j}
		\frac{|y^i-y^j|(1\wedge|y^i-y^j|)}
		{|y^i-y^j|_\eps^\alpha}
		\le C,
	\end{aligned}
	\]
	since $r(1\wedge r)\le r^\alpha$ for $r\ge0$.
	
	Moreover, $\nabla f_x$ and $\nabla^2f_x$ are uniformly
	bounded. Taylor's formula for small jumps and the mean
	value theorem for large jumps give
	\[
	|A_\alpha f_x(y)|
	\le C\left(
	\int_0^1 r^{1-\alpha}\dd r
	+\int_1^\infty r^{-\alpha}\dd r
	\right)\le C,
	\]
	where we use $1<\alpha<2$.
	
	Let $\tau_R$ be the first exit time of $X^\eps$
	from $B(x,R)$. By It\^o's formula,
	\[
	\mathbb E_x f_x(X_{1\wedge\tau_R}^\eps)
	\le f_x(x)+C\le C.
	\]
	Letting $R\to\infty$ and applying Fatou's lemma yields
	\[
	\mathbb E_x|X_1^\eps-x|
	\le\mathbb E_x f_x(X_1^\eps)+C\le C.
	\]
	This proves \eqref{disp}. Since the estimates are
	independent of the sign of the drift, the same argument
	applies to $Y^\eps$.
\end{proof}

\subsection{Uniform smoothing estimates}\label{smoothest}

We take $p=2$ under \eqref{bkcond}. If \eqref{twocond}
holds but \eqref{bkcond} fails, we set
\[
p=2\max\left\{2d,
\frac{8\kappa}{8\kappa-\nu(d-\alpha)}\right\}.
\]
In both cases, let $q=p/(p-1)$.

This choice of $p$ allows us to absorb the drift term
in the energy estimate \eqref{eq:hk-energy}.
In the additional two-particle range, we also require
$p>2d$ for the passage to the limit in
Lemma~\ref{lem:hk-limit}.

\begin{lemma}\label{lem:hk-smooth}
	For $T_s^\eps=P_s^\eps$ or $Q_s^\eps$ and every $s>0$,
	\begin{equation}\label{smooth}
		\|T_s^\eps\|_{p\to p}\le1,
		\qquad
		\|T_s^\eps\|_{p\to\infty}
		\le C s^{-dN/(\alpha p)},
	\end{equation}
	uniformly in $\eps>0$.
\end{lemma}

The proof is given in Appendix~\ref{app:semigroups}.

\subsection{Passage to the limit}\label{fullseq}

Under \eqref{bkcond}, the convergence of the regularized
semigroups was established in \cite[Theorem~2$(ii)$]{BK}.
For two particles, we extend this convergence to the
range \eqref{twocond} by controlling the probability
that the particles approach each other.
\begin{lemma}\label{lem:hk-limit}
	The strong limit
	\[
	P_t=\text{\rm s-}L^p\text{\rm -}\lim_{\eps\downarrow0}
	e^{-t\Lambda_{\alpha,\eps}}
	\]
	exists locally uniformly in $t\ge0$ and defines a
	positivity preserving strongly continuous contraction
	semigroup on $L^p(\R^{dN})$. Write
	$P_t=:e^{-t\Lambda_\alpha}$.
	
	For every $t>0$, $P_t$ admits a nonnegative integral
	kernel $p_\alpha(t,x,y)$ satisfying
	\[
	\langle p_\alpha(t,x,\cdot)\rangle=1,
	\qquad \text{for a.e. }x\in\R^{dN}
	\]
	and the scaling identity
	\begin{equation}\label{scaling}
		p_\alpha(t,x,y)=t^{-dN/\alpha}
		p_\alpha(1,t^{-1/\alpha}x,t^{-1/\alpha}y)
	\end{equation}
	for a.e. $x,y\in\R^{dN}$.
\end{lemma}

The proof is given in Appendix~\ref{app:semigroups}.
The estimate \eqref{eq:hk-avoid} on the distance between
two particles is also used in Section~\ref{pairs}.

\subsection{The lower bound from the spectral gap}\label{lower}
Let $p_{\alpha,\eps}(t,x,y)$ denote the kernel of $P_t^\eps$.
We first establish a lower bound near the diagonal,
uniformly in $\eps>0$. By stable scaling, it suffices
to consider $t=1$.

For $\xi\in\R^{dN}$, set
\begin{equation}\label{eq:hk-g}
	g(z):=(1+|z|^2)^{-(d+\alpha)/2},
	\qquad
	g_\xi(y):=\prod_{i=1}^N g(y^i-\xi^i).
\end{equation}
By \eqref{free_kernel} and \eqref{eq:stable-density},
\begin{equation}\label{eq:hk-free}
	c\,g_\xi(y)\le p_\alpha^0(1,\xi,y)\le C\,g_\xi(y).
\end{equation}
The advantage of $g_\xi$ is that its logarithmic
derivatives are uniformly bounded.

To apply Theorem~\ref{thm:gap}, we replace $\nu$ by
$\nu_0:=\min\{\nu,\nu_\star\}$ in the weight
$\varphi_{\alpha,1,\eps}$ defined by \eqref{weight},
keeping $\nu$ in the drift.

Define the probability density
\[
w(y):=
\frac{g_\xi(y)\varphi_{\alpha,1,\eps}(y)}
{\langle g_\xi\varphi_{\alpha,1,\eps}\rangle}
\]
and set
\[
V(y):=1+\sum_{i<j}|y^i-y^j|^{-\alpha}.
\]

We use the following estimates in the proof of
Lemma~\ref{lem:hk-log}. The spectral gap controls
the variance of the logarithm, while the bounds on
$\mathcal D_w(\log w)$ and the terms involving $V$
control the contributions of the jumps and the drift,
respectively.

\begin{lemma}[Estimates for the averaging measure]
	\label{lem:hk-average}
	For every real-valued $v\in L_w^2(\R^{dN})$,
	\begin{equation}\label{usedgap}
		\av{\bigl|v-\av{v}{w}\bigr|^2}{w}
		\le C\mathcal D_w(v).
	\end{equation}
	Moreover,
	\begin{equation}\label{weightest}
		\langle g_\xi\varphi_{\alpha,1,\eps}^2 V\rangle
		+\mathcal D_w(\log w)\le C
	\end{equation}
	and
	\begin{equation}\label{eq:weighted-deviation}
		\av{V|v-\av{v}{w}|}{w}
		\le C\sqrt{\mathcal D_w(v)}.
	\end{equation}
	The constant $C$ is independent of $\xi$ and $\eps$.
\end{lemma}

\begin{proof}
	\text{1. Proof of \eqref{usedgap}.}
	Let $m$ be as in Theorem~\ref{thm:gap} with $s=1$
	and $\nu$ replaced by $\nu_0$.
	By \eqref{eq:weighted-mass} and \eqref{eq:hk-free},
	\[
	c\le\langle g_\xi\varphi_{\alpha,1,\eps}\rangle\le C,
	\qquad cm\le w\le Cm.
	\]
	Taking the infimum over constants and applying
	\eqref{gap}, we obtain
	\[
	\begin{aligned}
		\av{\bigl|v-\av{v}{w}\bigr|^2}{w}
		&=\inf_{b\in\R}\av{|v-b|^2}{w}\\
		&\le C\inf_{b\in\R}\av{|v-b|^2}{m}\\
		&\le C\mathcal D_m(v)
		\le C\mathcal D_w(v).
	\end{aligned}
	\]
	
	\medskip
	\noindent
	\text{ 2. Proof of \eqref{weightest}.}
	By \eqref{weight} and \eqref{smallness}, the sum of
	the singular powers involving any fixed variable $y^i$
	in each term of $\varphi_{\alpha,1,\eps}^2 V$ is at most
	\[
	\frac{3\nu_0(d-\alpha)^2(N-1)}{2N\kappa}+\alpha
	\le\frac{(d-\alpha)(N-1)}{16N}+\alpha
	<\frac{d+\alpha}{2}<d.
	\]
	Thus, replacing each factor $1\vee|y^i-y^j|^{-1}$
	by the largest one, we bound the product of the
	factors involving $y^i$ by
	\[
	C\left(1+\sum_{j\ne i}
	|y^i-y^j|^{-(d+\alpha)/2}\right).
	\]
	Since $g$ is bounded and integrable,
	\[
	\sup_{\zeta\in\R^d}
	\int_{\R^d}
	\frac{g(z-\xi^i)}{|z-\zeta|^{(d+\alpha)/2}}
	\dd z\le C.
	\]
	Integrating successively in $y^1,\ldots,y^N$, we obtain
	\[
	\langle g_\xi\varphi_{\alpha,1,\eps}^2 V\rangle\le C.
	\]
	In particular, since $g_\xi\le1$ and
	$\varphi_{\alpha,1,\eps}\ge1$,
	\[
	w\ge c g_\xi,\qquad
	\av{V}{w}\le C,\qquad
	\langle w^2\rangle\le C.
	\]
	
	We now estimate $\mathcal D_w(\log w)$.
	Observe that
	\[
	|\log g(z+h)-\log g(z)|
	\le C\log(1+|h|).
	\]
	Moreover, the derivative of
	\[
	t\mapsto\log\left(1+(e^{2t}+\eps)^{-(d-\alpha)/4}\right)
	\]
	is bounded in absolute value by $(d-\alpha)/2$.
	Hence, by the mean value theorem,
	\begin{equation}\label{eq:log-increment}
		\begin{aligned}
			|\log w(y+h_i)-\log w(y)|
			&\le C\log(1+|h|)
			+C\sum_{j\ne i}
			\left|\log\frac{|y^i-y^j+h|}{|y^i-y^j|}\right|.
		\end{aligned}
	\end{equation}
	By scaling and rotational invariance, for $z\ne0$,
	\[
	\int_{\R^d}
	\left|\log\frac{|z+h|}{|z|}\right|^2
	\frac{\dd h}{|h|^{d+\alpha}}
	=C|z|^{-\alpha}.
	\]
	Indeed, for $|z|=1$, the integral is finite near
	$h=0$ since $\alpha<2$, near $h=-z$ by local
	integrability of the squared logarithm, and at
	infinity since $\alpha>0$.
	
	Squaring \eqref{eq:log-increment}, integrating in $h$
	and summing over $i$, we obtain
	\[
	c_{d,\alpha}\sum_{i=1}^N
	\int_{\R^d}
	\frac{|\log w(y+h_i)-\log w(y)|^2}
	{|h|^{d+\alpha}}\dd h
	\le CV(y).
	\]
	Integrating against $w(y)\dd y$ gives
	\[
	\mathcal D_w(\log w)\le C\av{V}{w}\le C.
	\]
	This proves \eqref{weightest}.
	
	\medskip
	
	\noindent
	\text{3. Proof of \eqref{eq:weighted-deviation}.}
	Subtracting $\av{v}{w}$ from $v$, we may assume that
	$\av{v}{w}=0$ and $\mathcal D_w(v)<\infty$.
	
	By Cauchy--Schwarz and \eqref{weightest},
	\[
	\begin{aligned}
		\av{V|v|}{w}
		&=\frac{\langle g_\xi\varphi_{\alpha,1,\eps}
			V|v|\rangle}
		{\langle g_\xi\varphi_{\alpha,1,\eps}\rangle}\\
		&\le C\langle g_\xi\varphi_{\alpha,1,\eps}^2
		V\rangle^{1/2}
		\av{V|v|^2}{g_\xi}^{1/2}\\
		&\le C\av{V|v|^2}{g_\xi}^{1/2}.
	\end{aligned}
	\]
	It therefore suffices to prove that
	\[
	\av{V|v|^2}{g_\xi}\le C\mathcal D_w(v).
	\]
	
	To this end, we shall apply the fractional Hardy
	inequality to $\sqrt{g_\xi}\,v$. We first show that
	\[
	\mathcal E(\sqrt{g_\xi}\,v)\le C\mathcal D_w(v).
	\]
	Observe that
	\begin{equation}\label{eq:sqrt-g-increment}
		\int_{\R^d}
		\frac{\bigl|\sqrt{g_\xi(y+h_i)}
			-\sqrt{g_\xi(y)}\bigr|^2}
		{|h|^{d+\alpha}}\dd h
		\le Cg_\xi(y).
	\end{equation}
	For $|h|\le1$, this follows from the boundedness
	of $\nabla\log g$. For $|h|>1$, we use
	$|h|^{-d-\alpha}\le Cg(h)$ and
	\[
	\int_{\R^d}g(z-h)g(h)\dd h\le Cg(z),
	\]
	which follows by splitting the integral into
	$|h|\ge|z|/2$ and $|h|<|z|/2$. Now write
	\[
	\begin{aligned}
		&\sqrt{g_\xi(y+h_i)}v(y+h_i)
		-\sqrt{g_\xi(y)}v(y)
		=\sqrt{g_\xi(y+h_i)}
		\bigl(v(y+h_i)-v(y)\bigr)
		+v(y)\bigl(\sqrt{g_\xi(y+h_i)}
		-\sqrt{g_\xi(y)}\bigr).
	\end{aligned}
	\]
	Using the change of variables
	$(y,h)\mapsto(y+h_i,-h)$ in the first term
	and \eqref{eq:sqrt-g-increment} in the second,
	we obtain
	\[
	\begin{aligned}
		\mathcal E(\sqrt{g_\xi}\,v)
		&\le C\left(\mathcal D_{g_\xi}(v)
		+\av{|v|^2}{g_\xi}\right)\\
		&\le C\mathcal D_w(v),
	\end{aligned}
	\]
	where the last inequality follows from $g_\xi\le Cw$
	and \eqref{usedgap}.
	In particular, $\sqrt{g_\xi}\,v\in H^{\alpha/2}(\R^{dN})$.
	Applying the fractional Hardy inequality
	\cite[(2.1)--(2.2)]{FLS} in $y^i$ with pole at $y^j$
	and summing over all pairs gives
	\[
	\begin{aligned}
		\av{V|v|^2}{g_\xi}
		&\le C\left(\mathcal E(\sqrt{g_\xi}\,v)
		+\av{|v|^2}{g_\xi}\right)\\
		&\le C\mathcal D_w(v).
	\end{aligned}
	\]
	This proves \eqref{eq:weighted-deviation}.
\end{proof}

Lemma~\ref{lem:hk-average} remains valid for $\nu_0=0$.
In this case,
\[
w=\frac{g_\xi}{\langle g_\xi\rangle},
\]
and \eqref{usedgap} follows from the free spectral gap
and \eqref{eq:hk-free}.
The collision weight in the lower bound is obtained
by comparison for the adjoint equation in
Section~\ref{comparison}.

We now estimate the logarithmic averages for both
signs of the drift.

\begin{lemma}[Lower bound for logarithmic averages]
	\label{lem:hk-log}
	Let $R>0$ and let $f\in C_c^\infty(B(\xi,R+1))$
	be a probability density. Set
	\[
	u_s=(P_s^\eps)^*f
	\qquad\text{or}\qquad
	u_s=(Q_s^\eps)^*f.
	\]
	In both cases,
	\begin{equation}\label{eq:hk-logmean}
		\av{\log u_{1/2}}{w}\ge -C_R,
	\end{equation}
	where $C_R>0$ depends only on $d,\alpha,N,\nu$ and $R$.
\end{lemma}

\begin{proof}
	For $0<\eta<1$, set
	\[
	v_s:=\log(u_s+\eta),\qquad G(s):=\av{v_s}{w}.
	\]
	Our aim is to obtain a lower bound on $G(1/2)$
	independent of $\eta$, $\eps$, $\xi$ and $f$.
	
	For fixed $\eps,\eta>0$, the function $G$ is absolutely
	continuous on bounded time intervals. Indeed, $w$ is bounded,
	$\partial_su_s$ is locally integrable in time with values
	in $L^1$, and the derivative of $r\mapsto\log(r+\eta)$
	is bounded on $[0,\infty)$.
	
	By \eqref{eq:hk-forward}, we obtain, for almost every $s>0$,
	\begin{equation}\label{eq:hk-G}
		G'(s)
		=\av{\frac{-A_\alpha u_s}{u_s+\eta}}{w}
		\pm\av{\frac{\operatorname{div}(b_\eps u_s)}
			{u_s+\eta}}{w}.
	\end{equation}
	We estimate the two terms separately.
		
	\medskip
	\noindent
	\text{-The jump term.}
	Since the usual chain rule fails for $A_\alpha$,
	we use the following elementary inequality.
	For $A,B>0$ and $r\in\R$,
	\begin{equation}\label{jump-log}
		A(e^r-1)+B(e^{-r}-1)
		\ge c(A+B)r^2-C(A+B)|\log(A/B)|^2.
	\end{equation}
	Indeed, setting $\ell=\log(A/B)$, we have
	\[
	\frac{A(e^r-1)+B(e^{-r}-1)}{A+B}
	=\frac{\cosh(r+\ell/2)}{\cosh(\ell/2)}-1.
	\]
	If $|r|\ge2|\ell|$, then
	$|r+\ell/2|\ge(|r|+|\ell|)/2$.
	Hence the right-hand side is bounded below by
	\[
	\cosh(r/2)-1\ge\frac{r^2}{8}.
	\]
	Otherwise, using $\cosh t\le e^{t^2/2}$, we obtain
	\[
	\frac{\cosh(r+\ell/2)}{\cosh(\ell/2)}-1
	\ge e^{-\ell^2/8}-1
	\ge-\frac{\ell^2}{8}.
	\]
	This proves \eqref{jump-log}. For each $i$, set
\[
r:=v_s(y+h_i)-v_s(y)
=\log\frac{u_s(y+h_i)+\eta}{u_s(y)+\eta}.
\]
We symmetrize the jump term in \eqref{eq:hk-G} by
applying the change of variables
$(y,h)\mapsto(y+h_i,-h)$ to one half of the integral.
Since this changes $r$ into $-r$, we obtain
	\[
	\begin{aligned}
		&\av{\frac{-A_\alpha u_s}{u_s+\eta}}{w}\\
		&=\frac{c_{d,\alpha}}{2}\sum_{i=1}^N
		\int_{\R^d}\int_{\R^{dN}}
		\frac{w(y)(e^r-1)+w(y+h_i)(e^{-r}-1)}
		{|h|^{d+\alpha}}\dd y\dd h\\
		&\ge c\mathcal D_w(v_s)-C\mathcal D_w(\log w)\\
		&\ge c\mathcal D_w(v_s)-C,
	\end{aligned}
	\]
	where we used \eqref{jump-log} with
	$A=w(y)$, $B=w(y+h_i)$ and then \eqref{weightest}.
	
	To justify the calculation, first restrict the jump
	integral to $|h|>\delta$. By symmetry and Taylor's
	formula, the contribution of the omitted jumps on
	the left is bounded by
	\[
	C\eta^{-1}\delta^{2-\alpha}\|\nabla^2u_s\|_\infty.
	\]
	Letting $\delta\downarrow0$, both energies converge
	by monotone convergence.
	
	\medskip
	\noindent
	\text{- The drift term.}
	Since $\nabla v_s=\nabla u_s/(u_s+\eta)$,
	integration by parts gives
	\[
	\begin{aligned}
		\av{\frac{\operatorname{div}(b_\eps u_s)}
			{u_s+\eta}}{w}
		&=-\langle(v_s-G(s))
		\operatorname{div}(wb_\eps)\rangle
		+\av{(\operatorname{div}b_\eps)
			\frac{u_s}{u_s+\eta}}{w}.
	\end{aligned}
	\]
	Here we used
	$\langle\operatorname{div}(wb_\eps)\rangle=0$,
	which follows by spatial cutoffs since
	$wb_\eps\in L^1$ for fixed $\eps>0$.
	
	By the definition of $w$,
	\[
	|\nabla_i\log w(y)|
	\le C\left(1+\sum_{j\ne i}|y^i-y^j|^{-1}\right).
	\]
	Together with \eqref{eq:hk-div} and the elementary
	inequality
	$ t^{1-\alpha}\rho^{-1}	\le t^{-\alpha}+\rho^{-\alpha}$,  $t,\rho>0$,
	this yields
	\[
	|\operatorname{div}(wb_\eps)|
	+w|\operatorname{div}b_\eps|
	\le CwV.
	\]
	Hence, by \eqref{weightest} and
	\eqref{eq:weighted-deviation},
	\[
	\begin{aligned}
		\left|\av{\frac{\operatorname{div}(b_\eps u_s)}
			{u_s+\eta}}{w}\right|
		&\le C\av{V|v_s-G(s)|}{w}+C\av{V}{w}\\
		&\le C\sqrt{\mathcal D_w(v_s)}+C.
	\end{aligned}
	\]
	
	Combining the two estimates in \eqref{eq:hk-G}
	and applying Young's inequality and the spectral
	gap \eqref{usedgap}, we obtain, for either sign,
	\begin{equation}\label{dlog}
		G'(s)\ge c\mathcal D_w(v_s)-C
		\ge c'\av{|v_s-G(s)|^2}{w}-C.
	\end{equation}
	
	\medskip
	\noindent
	\text{- A lower bound on $G(1/2)$.}
	We work on the interval $[1/4,1/2]$ to stay away
	from the singularity at $s=0$ in \eqref{smooth}.
	By duality, since $\|f\|_1=1$, we have
	\[
	\|u_s\|_q\le Cs^{-dN/(\alpha p)}\le C,
	\qquad 1/4\le s\le1/2.
	\]
	Since $\operatorname{supp}f\subset B(\xi,R+1)$,
	the displacement estimate \eqref{disp} and Markov's
	inequality give
	\[
	\int_{\R^{dN}\setminus B(\xi,R_1)}u_s(y)\dd y
	\le\frac{Cs^{1/\alpha}}{R_1-R-1},
	\qquad R_1>R+1.
	\]
	Choosing $R_1$ sufficiently large, we obtain
	\[
	\int_{B(\xi,R_1)}u_s(y)\dd y\ge\frac34,
	\qquad \frac14\le s\le\frac12.
	\]
	Set
	\[
	a_R:=\frac{1}{4|B(0,R_1)|},
	\qquad
	E_s:=B(\xi,R_1)\cap\{u_s\ge a_R\}.
	\]
	Then
	\[
	\int_{B(\xi,R_1)\setminus E_s}u_s(y)\dd y
	\le a_R|B(\xi,R_1)|=\frac14.
	\]
	Consequently, by H\"older's inequality,
	\[
	\frac12\le\int_{E_s}u_s(y)\dd y
	\le\|u_s\|_q|E_s|^{1/p}
	\le C|E_s|^{1/p}.
	\]
	Thus $|E_s|\ge c_R>0$. Since $w\ge cg_\xi$, we have
	\[
	\int_{E_s}w(y)\dd y
	\ge c|E_s|\inf_{y\in B(\xi,R_1)}g_\xi(y)
	\ge c_R>0.
	\]
	Moreover, $v_s\ge\log a_R$ on $E_s$. Hence
	\[
	\av{|v_s-G(s)|^2}{w}
	\ge(\log a_R-G(s))_+^2\int_{E_s}w(y)\dd y.
	\]
	Together with \eqref{dlog}, this yields
	\begin{equation}\label{eq:hk-log-ode}
		G'(s)\ge c_R(\log a_R-G(s))_+^2-C.
	\end{equation}
	
	To obtain a bound independent of $G(1/4)$, we multiply
	\eqref{eq:hk-log-ode} by $(s-1/4)^2$.
	By the product rule and Young's inequality,
	\[
	\begin{aligned}
		\frac{ d}{ ds}
		\left[\left(s-\frac14\right)^2
		(G(s)-\log a_R)\right]
		&\ge c_R\left(s-\frac14\right)^2
		(\log a_R-G(s))_+^2
		-2\left(s-\frac14\right)
		(\log a_R-G(s))_+-C\\
		&\quad\ge-C_R.
	\end{aligned}
	\]
	Integrating over $[1/4,1/2]$, we obtain
	$
	G(1/2)\ge-C_R
	$
	uniformly in $\eta$.
	Finally, applying monotone convergence to
	\[
	\log\frac{u_{1/2}+1}{u_{1/2}+\eta}
	\]
	as $\eta\downarrow0$ gives \eqref{eq:hk-logmean}.
\end{proof}

Since $\operatorname{div}b_\eps\ge0$, we have
\[
P_s^\eps f\ge (Q_s^\eps)^*f,\qquad f\ge0.
\]
This comparison allows us to combine the logarithmic
estimates of Lemma~\ref{lem:hk-log} for both signs
of the drift using the semigroup property at time $1/2$.

\begin{lemma}[Near-diagonal lower bound]\label{lem:hk-diag}
	For every $R>0$, there exists $c_R>0$ such that
	\begin{equation}\label{diag}
		p_{\alpha,\eps}(t,x,y)\ge c_R t^{-dN/\alpha}
	\end{equation}
	for every $t>0$ and a.e. $x,y\in\R^{dN}$ satisfying
	$|x-y|\le Rt^{1/\alpha}$, uniformly in $\eps>0$.
\end{lemma}

\begin{proof}
	For fixed $\eps>0$, the generator of $(Q_s^\eps)^*$
	on $L^2$ is
	\[
	(-A_\alpha+b_\eps\cdot\nabla)^*
	=-\Lambda_{\alpha,\eps}-\operatorname{div}b_\eps.
	\]
	Since $\operatorname{div}b_\eps$ is bounded and
	nonnegative by \eqref{eq:hk-div}, the bounded perturbation
	formula~\cite[Corollary~III.1.7]{EN} gives, for $f\ge0$,
	\[
	P_s^\eps f-(Q_s^\eps)^*f
	=\int_0^s P_{s-\tau}^\eps
	\bigl((\operatorname{div}b_\eps)(Q_\tau^\eps)^*f\bigr)
	\dd\tau\ge0.
	\]
	Let $|x-y|\le R$ and take $\xi=x$.
	Choose smooth probability densities $f_1$ and $f_2$
	supported in $B(x,1)$ and $B(y,1)$, respectively.
	Set
	\[
	u:=(P_{1/2}^\eps)^*f_1,
	\qquad
	v:=(Q_{1/2}^\eps)^*f_2.
	\]
	Since both supports are contained in $B(x,R+1)$,
	Lemma~\ref{lem:hk-log} gives
	\[
	\av{\log u}{w}\ge-C_R,
	\qquad
	\av{\log v}{w}\ge-C_R.
	\]
	By the semigroup property and the comparison above,
	\[
	\langle f_1 P_1^\eps f_2\rangle
	=\langle u P_{1/2}^\eps f_2\rangle
	\ge\langle uv\rangle.
	\]
	Applying Cauchy--Schwarz and then Jensen's inequality
	with respect to the probability measure $w(z)\dd z$,
	we obtain
	\[
	\begin{aligned}
		\langle uv\rangle
		&\ge\frac{\av{\sqrt{uv}}{w}^2}{\langle w^2\rangle}
		\ge\frac{1}{\langle w^2\rangle}
		\exp\left(\av{\log u}{w}+\av{\log v}{w}\right)
		\ge c_R,
	\end{aligned}
	\]
	where we used $\langle w^2\rangle\le C$ from the proof of Lemma~\ref{lem:hk-average}.
	
	Since the lower bound is independent of $f_1$ and $f_2$,
	we may choose them to approximate the Dirac masses
	at $x$ and $y$, respectively.
	
	Let $\rho\in C_c^\infty(B(0,1))$ be a nonnegative
	function with integral one. For $0<\delta<1$, set
	\[
	\rho_\delta(z):=\delta^{-dN}\rho(z/\delta),
	\qquad
	f_1(z):=\rho_\delta(z-x),\qquad
	f_2(z):=\rho_\delta(z-y).
	\]
	The preceding estimate gives
	\[
	\int_{\R^{dN}}\int_{\R^{dN}}
	\rho_\delta(z-x)\,p_{\alpha,\eps}(1,z,z')\,
	\rho_\delta(z'-y)\dd z'\dd z
	\ge c_R.
	\]
	Letting $\delta\downarrow0$ and applying the Lebesgue
	differentiation theorem in $\R^{2dN}$, we obtain
	\[
	p_{\alpha,\eps}(1,x,y)\ge c_R
	\]
	for a.e. $x,y\in\R^{dN}$ satisfying $|x-y|\le R$. Finally, stable scaling gives
	\[
	p_{\alpha,\eps}(t,x,y)
	=t^{-dN/\alpha}
	p_{\alpha,\eps t^{-2/\alpha}}
	(1,t^{-1/\alpha}x,t^{-1/\alpha}y),
	\]
	which proves \eqref{diag}.
\end{proof}

Starting from \eqref{diag}, we recover the product decay
of the free heat kernel \eqref{free_kernel} by allowing
one particle at a time to make a large jump.

\begin{lemma}[Global lower bound]\label{lem:hk-baseline}
	For every $t>0$ and a.e. $x,y\in\R^{dN}$,
	\begin{equation}\label{baseline}
		p_\alpha(t,x,y)\ge c\,p_\alpha^0(t,x,y).
	\end{equation}
\end{lemma}
\begin{proof}
	By scaling, it suffices to consider $t=1$.
	We first establish the bound for $p_{\alpha,\eps}$,
	uniformly in $\eps>0$.
	
	\medskip
	\noindent
	\text{Step 1. (A large displacement of one particle).}
	Fix $i$ and suppose that $|y^j-x^j|\le R$ for all
	$j\ne i$. We claim that
	\begin{equation}\label{eq:hk-onejump}
		p_{\alpha,\eps}(1,x,y)\ge c_R g(y^i-x^i).
	\end{equation}
	
	For $1\le i\le N$, set
	\[
	J_i f(x):=c_{d,\alpha}\int_{|h|>1}
	f(x+h_i)\frac{\dd h}{|h|^{d+\alpha}},
	\qquad
	J:=\sum_{i=1}^N J_i.
	\]
	By \cite[Theorems~2.3.10(2) and~2.4.16]{Applebaum},
	the sum of the jumps of $Z$ of length greater than one
	is a compound Poisson process with rate
	\[
	J1=Nc_{d,\alpha}\int_{|h|>1}
	\frac{\dd h}{|h|^{d+\alpha}}
	=\frac{Nc_{d,\alpha}|\mathbb S^{d-1}|}{\alpha}.
	\]
	Let $S_s^\eps$ denote the semigroup of $X^\eps$
	killed at the first such jump.
	Conditioning on this jump gives
	\begin{equation}\label{eq:hk-first-jump}
		P_1^\eps=S_1^\eps+
		\int_0^1 S_s^\eps J P_{1-s}^\eps\dd s.
	\end{equation}
	
	We first show that, before the jump, the particles
	remain close to their initial positions with uniformly
	positive probability.
	Indeed, since $0\le S_s^\eps\le P_s^\eps$ and
	$S_s^\eps 1=e^{-sJ1}$, the displacement estimate
	\eqref{disp} gives
	\[
	\begin{aligned}
		S_s^\eps\mathbf1_{B(x,R_2)}(x)
		&\ge e^{-sJ1}
		-P_s^\eps\mathbf1_{B(x,R_2)^c}(x)\\
		&\ge e^{-sJ1}-\frac{Cs^{1/\alpha}}{R_2}
		\ge c>0
	\end{aligned}
	\]
	for $R_2$ sufficiently large and $1/4\le s\le1/2$.
	
	If $|y^i-x^i|\le R_2+2$, the claim follows from
	\eqref{diag}. Suppose now that $|y^i-x^i|>R_2+2$.
	In \eqref{eq:hk-first-jump}, retain only the term
	corresponding to $J_i$ and restrict the integration to
	\[
	\frac14\le s\le\frac12,\qquad
	z\in B(x,R_2),\qquad h\in B(y^i-z^i,1).
	\]
	Thus particle $i$ jumps from $z^i$ into $B(y^i,1)$.
	By the triangle inequality,
	\[
	1<|h|\le2|y^i-x^i|,
	\qquad
	\frac{1}{|h|^{d+\alpha}}\ge c\,g(y^i-x^i).
	\]
	Moreover,
	$
	|z+h_i-y|^2\le1+(N-1)(R+R_2)^2.
	$
	Since $1/2\le1-s\le3/4$, the near-diagonal bound
	\eqref{diag} gives
	\[
	p_{\alpha,\eps}(1-s,z+h_i,y)\ge c_R.
	\]
	Consequently,
	\[
	\begin{aligned}
		p_{\alpha,\eps}(1,x,y)
		&\ge c_{d,\alpha}\int_{1/4}^{1/2}
		\int_{B(x,R_2)}S_s^\eps(x,\dd z)
		\int_{B(y^i-z^i,1)}
		\frac{p_{\alpha,\eps}(1-s,z+h_i,y)}
		{|h|^{d+\alpha}}\dd h\dd s\\
		&\ge c_R g(y^i-x^i)
		\int_{1/4}^{1/2}
		S_s^\eps\mathbf1_{B(x,R_2)}(x)\dd s\\
		&\ge c_R' g(y^i-x^i).
	\end{aligned}
	\]
	Here \eqref{diag} applies almost everywhere by
	Fubini's theorem, since $S_s^\eps(x,\dd z)$ is
	dominated by $P_s^\eps(x,\dd z)$ and translations
	preserve Lebesgue null sets.
	This proves \eqref{eq:hk-onejump}.
	
	\medskip
	\noindent
	\text{2. (Arbitrary displacements).}
	Divide $[0,1]$ into $N$ equal intervals and apply
	the semigroup property. After the $j$th interval,
	$1\le j<N$, restrict the intermediate position
	to the unit ball centred at
	\[
	(y^1,\ldots,y^j,x^{j+1},\ldots,x^N).
	\]
	Thus, between the endpoints of the $j$th interval,
	each particle other than $j$ moves by at most two,
	while the displacement of particle $j$ differs
	from $y^j-x^j$ by a vector of length at most two.
	
	By stable scaling, we may apply \eqref{eq:hk-onejump}
	on each interval with $R=2N^{1/\alpha}$.
	Since
	\[
	g\bigl(N^{1/\alpha}(z+h)\bigr)\ge c\,g(z),
	\qquad z\in\R^d,\quad |h|\le2,
	\]
	the $j$th kernel is bounded below by
	$c\,g(y^j-x^j)$.
	
	Multiplying these bounds and integrating over the
	intermediate balls, we obtain by \eqref{eq:hk-free}
	\[
	p_{\alpha,\eps}(1,x,y)
	\ge c\prod_{j=1}^N g(y^j-x^j)
	\ge c'\,p_\alpha^0(1,x,y).
	\]
	It remains to let $\eps\downarrow0$.
	For nonnegative $f_1,f_2\in C_c^\infty(\R^{dN})$,
	the preceding estimate gives
	\[
	\langle f_1 P_1^\eps f_2\rangle
	\ge c\int_{\R^{dN}}\int_{\R^{dN}}
	f_1(x)p_\alpha^0(1,x,y)f_2(y)\dd y\dd x.
	\]
	By Lemma~\ref{lem:hk-limit},
	$P_1^\eps f_2\to P_1 f_2$ in $L^p(\R^{dN})$.
	Passing to the limit and using \eqref{heat_kernel},
	we obtain
	\[
	\int_{\R^{dN}}\int_{\R^{dN}}
	f_1(x)\bigl(p_\alpha(1,x,y)-c\,p_\alpha^0(1,x,y)\bigr)
	f_2(y)\dd y\dd x\ge0.
	\]
	Since $f_1$ and $f_2$ are arbitrary nonnegative test
	functions, it follows that
	\[
	p_\alpha(1,x,y)\ge c\,p_\alpha^0(1,x,y)
	\qquad\text{for a.e. }x,y\in\R^{dN}.
	\]
	Finally, since both kernels satisfy the scaling
	relation \eqref{scaling}, we obtain \eqref{baseline}
	for every $t>0$.
\end{proof}

\subsection{The adjoint equation and the collision weights}\label{adj}

The lower bound \eqref{baseline} captures the spatial decay
of the free heat kernel. To obtain the collision weights
in \eqref{twoest} and \eqref{match}, we construct subsolutions
and supersolutions of the forward equation \eqref{forward}.

We first work away from collisions. In the proof of
Lemma~\ref{lem:hk-comparison}, we justify the differential
inequalities in the sense of distributions and pass to
the semigroups by regularization.

For a positive differentiable weight $W$, we have
\[
\frac{\operatorname{div}(b_{\alpha,0}W)}{W}
=\frac{2\nu(d-\alpha)}{N}
\sum_{i<j}\frac{1}{|y^i-y^j|^\alpha}
+b_{\alpha,0}\cdot\nabla\log W.
\]
When $W$ is a product of pair weights, we separate
the interaction within each pair from the interactions
with the remaining particles. The latter give rise to
the mixed drift terms estimated in the next lemma.

\begin{lemma}[Mixed drift terms]\label{lem:hk-drift}
	Let
	\[
	W(y):=\prod_{i<j}\phi_{ij}(|y^i-y^j|),
	\]
	where $\phi_{ij}:(0,\infty)\to(0,\infty)$ are
	differentiable and satisfy, for some $\gamma\ge0$,
	\[
	0\le e_{ij}(r):=-r\frac{\phi_{ij}'(r)}{\phi_{ij}(r)}
	\le\gamma,\qquad r>0.
	\]
	Then, away from collisions,
	\begin{equation}\label{crossdrift}
		\left|b_{\alpha,0}\cdot\nabla\log W
		+\frac{2\nu}{N}\sum_{i<j}
		\frac{e_{ij}(|y^i-y^j|)}{|y^i-y^j|^\alpha}\right|
		\le\frac{\nu(N-2)\gamma}{N}
		\sum_{i<j}\frac{1}{|y^i-y^j|^\alpha}.
	\end{equation}
	If the nonconstant factors correspond to a collection
	$M$ of disjoint pairs, then
	\begin{equation}\label{crossdriftM}
		\left|b_{\alpha,0}\cdot\nabla\log W
		+\frac{2\nu}{N}\sum_{\{i,j\}\in M}
		\frac{e_{ij}(|y^i-y^j|)}{|y^i-y^j|^\alpha}\right|
		\le\frac{\nu\gamma}{N}
		\sum_{\substack{i<j\\\{i,j\}\notin M}}
		\frac{1}{|y^i-y^j|^\alpha}.
	\end{equation}
\end{lemma}

\begin{proof}
	For $v,w\in\R^d\setminus\{0\}$, a direct calculation gives
	\[
	\begin{aligned}
		\left|\frac{v}{|v|^\alpha}
		-\frac{w}{|w|^\alpha}\right|^2
		&=\frac{|v-w|^2}{|v|^\alpha|w|^\alpha}
		+\bigl(|v|^{-\alpha}-|w|^{-\alpha}\bigr)
		\bigl(|v|^{2-\alpha}-|w|^{2-\alpha}\bigr)\\
		&\le\frac{|v-w|^2}{|v|^\alpha|w|^\alpha},
	\end{aligned}
	\]
	since $r\mapsto r^{-\alpha}$ is decreasing and
	$r\mapsto r^{2-\alpha}$ is increasing.
	Taking square roots and applying the arithmetic--geometric
	mean inequality, we obtain
	\begin{equation}\label{eq:drift-difference}
		\left|\frac{v}{|v|^\alpha}
		-\frac{w}{|w|^\alpha}\right|
		\le\frac{|v-w|}{2}
		\left(\frac{1}{|v|^\alpha}
		+\frac{1}{|w|^\alpha}\right).
	\end{equation}
	
	Fix $i<j$. By the definition of $e_{ij}$,
	\[
	\begin{aligned}
		&b_{\alpha,0}(y)\cdot\nabla
		\log\phi_{ij}(|y^i-y^j|)\\
		&\quad=-e_{ij}(|y^i-y^j|)
		\frac{(y^i-y^j)\cdot
			(b_{\alpha,0,i}(y)-b_{\alpha,0,j}(y))}
		{|y^i-y^j|^2}.
	\end{aligned}
	\]
	Separating the interaction between particles $i$ and $j$
	from the remaining interactions, we have
	\[
	\begin{aligned}
		b_{\alpha,0,i}(y)-b_{\alpha,0,j}(y)
		&=\frac{2\nu}{N}
		\frac{y^i-y^j}{|y^i-y^j|^\alpha}
		+\frac{\nu}{N}\sum_{k\ne i,j}
		\left(\frac{y^i-y^k}{|y^i-y^k|^\alpha}
		-\frac{y^j-y^k}{|y^j-y^k|^\alpha}\right).
	\end{aligned}
	\]
	Applying \eqref{eq:drift-difference} with
$v=y^i-y^k$ and $w=y^j-y^k$, and using
$0\le e_{ij}\le\gamma$, we obtain
\begin{equation}\label{eq:pair-drift}
	\begin{aligned}
		&\left|b_{\alpha,0}\cdot\nabla
		\log\phi_{ij}(|y^i-y^j|)
		+\frac{2\nu}{N}
		\frac{e_{ij}(|y^i-y^j|)}{|y^i-y^j|^\alpha}\right|
		\le\frac{\nu\gamma}{2N}
		\sum_{k\ne i,j}
		\left(\frac{1}{|y^i-y^k|^\alpha}
		+\frac{1}{|y^j-y^k|^\alpha}\right).
	\end{aligned}
\end{equation}

Summing \eqref{eq:pair-drift} over $i<j$ gives
\eqref{crossdrift}, since each term
$|y^i-y^j|^{-\alpha}$ occurs exactly $2(N-2)$ times
on the right-hand side.

For disjoint pairs, we sum \eqref{eq:pair-drift}
only over $\{i,j\}\in M$.
Since each particle belongs to at most one pair in $M$,
only pairs outside $M$ contribute to the right-hand side,
each at most twice. This proves \eqref{crossdriftM}.

\end{proof}

We apply \eqref{crossdrift} with $\gamma=\sigma_-$
for the lower bound and $\gamma=\sigma_+$ for the
upper bound in \eqref{twoest}.
For the disjoint pairs in \eqref{match}, we use
\eqref{crossdriftM} with $\gamma=\sigma_N$.

\subsubsection*{Weights for the lower bounds}

We use the same pair factor to construct the weights
for the lower bounds in \eqref{twoest} and \eqref{match}.

For a given exponent $\gamma>0$, let $k$ be the smallest
positive integer such that $k\alpha>\gamma$ and set
$\tau=\gamma/k$. For $0\le s\le1$, define
\[
\phi_s(r):=(1+\rho s r^{-\tau})^k,\qquad r>0,
\]
where $\rho>0$ will be chosen below.

Since $k\tau=\gamma$, we have
\[
\phi_0(r)=1,\qquad
\phi_{1/2}(r)\ge c\left(1\vee\frac1r\right)^\gamma.
\]
Moreover,
\[
0\le\partial_s\log\phi_s(r)
=\frac{k\rho}{r^\tau+\rho s}
\le k\rho r^{-\tau}.
\]
Thus, by the choice of $k$, the logarithmic time
derivative is less singular than $r^{-\alpha}$ near
the origin, even when $\gamma\ge\alpha$.

For the lower bound in \eqref{twoest}, take
$\gamma=\sigma_-$ and set
\[
U_s(y):=\prod_{i<j}\phi_s(|y^i-y^j|).
\]
Then
\[
U_0=1,\qquad U_{1/2}\ge c\,W_{\sigma_-,1}.
\]

For $N\ge3$ and a collection $M$ of disjoint pairs,
take $\gamma=\sigma_N$ and set
\[
U_s^M(y):=\prod_{\{i,j\}\in M}\phi_s(|y^i-y^j|).
\]
In this case,
\[
U_0^M=1,\qquad
U_{1/2}^M(y)\ge c
\prod_{\{i,j\}\in M}
\left(1\vee\frac{1}{|y^i-y^j|}\right)^{\sigma_N}.
\]
Since the pairs in $M$ are disjoint, each jump affects
at most one factor in $U_s^M$. The absence of mixed
jump terms allows us to retain the exponent $\sigma_N$.

\begin{lemma}[Lower collision weights]\label{lem:hk-sub}
	For $\rho>0$ sufficiently small, the following
	inequalities hold away from collisions for $0\le s\le1$.
	
	If $N=2$, then
	\[
	(\partial_s+\Lambda_\alpha^*)U_s\le CU_s.
	\]
	If $N\ge3$, then
	\begin{equation}\label{subU}
		(\partial_s+\Lambda_\alpha^*)U_s
		\le\left(C-(N-2)\mathcal R(\sigma_-)
		\sum_{i<j}\frac{1}{|y^i-y^j|^\alpha}\right)U_s,
	\end{equation}
	and, for every collection $M$ of disjoint pairs,
	\begin{equation}\label{eq:hk-matchsub}
		(\partial_s+\Lambda_\alpha^*)U_s^M
		\le\left(C-\frac{\nu}{N}
		\bigl(2(d-\alpha)-\sigma_N\bigr)
		\sum_{\substack{i<j\\\{i,j\}\notin M}}
		\frac{1}{|y^i-y^j|^\alpha}\right)U_s^M.
	\end{equation}
	The constants $C$ and $\rho$ can be chosen
	independently of $M$.
\end{lemma}

\begin{proof}
	\text{1. A single pair.}
	Let $\gamma=\sigma_-$ or $\sigma_N$, with $k$, $\tau$
	and $\phi_s$ chosen accordingly. By the binomial formula,
	\[
	\phi_s(r)=\sum_{\ell=0}^k
	\binom{k}{\ell}(\rho s)^\ell r^{-\ell\tau}.
	\]
	Moreover,
	\[
	0\le-r\frac{\phi_s'(r)}{\phi_s(r)}
	=\frac{\gamma\rho s}{r^\tau+\rho s}
	\le\gamma.
	\]
	Thus the assumptions of Lemma~\ref{lem:hk-drift}
	are satisfied.
	
	By \eqref{riesz}, for $z\ne0$ and $0\le\ell\le k$,
	\begin{equation}\label{eq:pair-power}
		\begin{aligned}
			&2(-\Delta_z)^{\alpha/2}|z|^{-\ell\tau}
			-\frac{2\nu}{N}\operatorname{div}_z
			\left(\frac{z}{|z|^{\alpha+\ell\tau}}\right)
			=2\left[\mathcal C(\ell\tau)
			-\frac{\nu}{N}(d-\alpha-\ell\tau)\right]
			|z|^{-\ell\tau-\alpha}.
		\end{aligned}
	\end{equation}
	For $0\le\ell<k$, we have
	\[
	\mathcal C(\ell\tau)+\frac{\nu}{N}\ell\tau
	<\mathcal C(\gamma)+\frac{\nu}{N}\gamma.
	\]
	For $N\ge3$, this follows from \eqref{order} and
	the monotonicity of $\mathcal C$ on
	$(0,(d-\alpha)/2)$.
	For $N=2$, it follows from \eqref{pairroot} and
	the strict monotonicity of
	$\mathcal C(v)/(d-\alpha-v)$ established in
	Lemma~\ref{lem:hk-powers}.
	
	We may therefore choose $\rho>0$ sufficiently small
	so that
	\begin{equation}\label{eq:rho-choice}
		\mathcal C(\ell\tau)+\frac{\nu}{N}\ell\tau
		+\frac{\rho}{2}(k-\ell)
		\le\mathcal C(\gamma)+\frac{\nu}{N}\gamma,
		\qquad 0\le\ell\le k.
	\end{equation}
	
	Since $\tau<\alpha$, we have
	$r^{-\tau}\le1+r^{-\alpha}$. Hence
	\[
	\begin{aligned}
		\partial_s\phi_s(r)
		&=\rho r^{-\tau}\sum_{\ell=0}^{k-1}
		(k-\ell)\binom{k}{\ell}(\rho s)^\ell r^{-\ell\tau}\\
		&\le k\rho\phi_s(r)
		+\rho r^{-\alpha}\sum_{\ell=0}^{k-1}
		(k-\ell)\binom{k}{\ell}(\rho s)^\ell r^{-\ell\tau}.
	\end{aligned}
	\]
	
	We multiply \eqref{eq:pair-power} by
	$\binom{k}{\ell}(\rho s)^\ell$ and sum over
	$0\le\ell\le k$.
	Adding the preceding bound with $r=|z|$ and applying
	\eqref{eq:rho-choice} term by term, we obtain
	\begin{equation}\label{submain}
		\begin{aligned}
			\partial_s\phi_s(|z|)
			+2(-\Delta_z)^{\alpha/2}\phi_s(|z|)
			&-\frac{2\nu}{N}\operatorname{div}_z
			\left(\frac{z}{|z|^\alpha}\phi_s(|z|)\right)\\
			&\le\left(C+\frac{2}{|z|^\alpha}
			\left[\mathcal C(\gamma)
			-\frac{\nu}{N}(d-\alpha-\gamma)\right]\right)
			\phi_s(|z|).
		\end{aligned}
	\end{equation}
	
	For $N=2$, taking $\gamma=\sigma_2$ in \eqref{submain}
	and using \eqref{pairroot}, we obtain
	\[
	(\partial_s+\Lambda_\alpha^*)U_s\le CU_s.
	\]

	\medskip
	
	\noindent
	\text{ 2. Mixed jump terms.}
	Let $N\ge3$ and $\gamma=\sigma_-$.
	By \eqref{order}, $2\gamma<d-\alpha$.
	
	Since $\phi_s(r)$ is nonincreasing and
	$r^\gamma\phi_s(r)=(r^\tau+\rho s)^k$ is increasing,
	\[
	\left|\frac{\phi_s(|z+h|)}{\phi_s(|z|)}-1\right|
	\le\left|\frac{|z|^\gamma}{|z+h|^\gamma}-1\right|.
	\]
	Hence \eqref{squarejump} gives
	\begin{equation}\label{eq:pair-jump}
		c_{d,\alpha}\int_{\R^d}
		\left|\frac{\phi_s(|z+h|)}{\phi_s(|z|)}-1\right|^2
		\frac{\dd h}{|h|^{d+\alpha}}
		\le\frac{\mathcal R(\gamma)}{|z|^\alpha}.
	\end{equation}
	For any finite family of positive numbers $A_j$, we have
	\begin{equation}\label{eq:product-ineq}
		1-\prod_j A_j
		\le\sum_j(1-A_j)
		+\sum_{j<\ell}|A_j-1|\,|A_\ell-1|.
	\end{equation}
	Indeed, this follows by multiplying the lower bounds
	\[
	\prod_{A_j\ge1}A_j
	\ge1+\sum_{A_j\ge1}(A_j-1),
	\qquad
	\prod_{A_j<1}A_j
	\ge\left(1-\sum_{A_j<1}(1-A_j)\right)_+.
	\]
	For a jump of particle $i$, set
	\[
	A_j:=\frac{\phi_s(|y^i-y^j+h|)}
	{\phi_s(|y^i-y^j|)},\qquad j\ne i.
	\]
	Since
	\[
	\frac{U_s(y+h_i)}{U_s(y)}=\prod_{j\ne i}A_j,
	\]
	applying \eqref{eq:product-ineq} and using
	$2|vw|\le v^2+w^2$ for each mixed term, we obtain
	\begin{equation}\label{eq:product-increment}
		1-\frac{U_s(y+h_i)}{U_s(y)}
		\le\sum_{j\ne i}(1-A_j)
		+\frac{N-2}{2}\sum_{j\ne i}|A_j-1|^2.
	\end{equation}
	Indeed, each factor $|A_j-1|$ occurs in exactly
	$N-2$ mixed terms.
	
	For each $i$, we integrate \eqref{eq:product-increment}
	over $|h|>\delta$ with respect to the L\'evy measure
	$c_{d,\alpha}|h|^{-d-\alpha}\dd h$.
	Using \eqref{eq:pair-jump} to bound the quadratic terms
	and letting $\delta\downarrow0$, we sum over $i$.
	Since each pair occurs twice, we obtain
	\begin{equation}\label{eq:mixed-jumps}
		\begin{aligned}
			\frac{A_\alpha U_s(y)}{U_s(y)}
			&\le 2\sum_{i<j}
			\frac{(-\Delta_{y^i})^{\alpha/2}
				\phi_s(|y^i-y^j|)}
			{\phi_s(|y^i-y^j|)}
			+(N-2)\mathcal R(\gamma)
			\sum_{i<j}\frac{1}{|y^i-y^j|^\alpha}.
		\end{aligned}
	\end{equation}
	Combining \eqref{submain}, \eqref{eq:mixed-jumps}
	and \eqref{crossdrift}, we obtain
	\[
	\begin{aligned}
		\frac{(\partial_s+\Lambda_\alpha^*)U_s}{U_s}
		&\le C+\left[2\mathcal C(\gamma)
		-\frac{2\nu}{N}(d-\alpha-\gamma)\right.
		\left.+(N-2)
		\left(\mathcal R(\gamma)+\frac{\nu}{N}\gamma\right)
		\right]\sum_{i<j}\frac{1}{|y^i-y^j|^\alpha}.
	\end{aligned}
	\]
	Since $\gamma=\sigma_-$, the expression in brackets
	equals $-(N-2)\mathcal R(\sigma_-)$ by
	\eqref{minusroot}. This proves \eqref{subU}.
	
	\medskip
	
	\noindent
	\text{ 3. Disjoint pairs.}
	Let $\gamma=\sigma_N$.
	Since the pairs in $M$ are disjoint, each jump affects
	at most one factor in $U_s^M$. Hence there are no
	mixed jump terms.
	
	For each $\{i,j\}\in M$, we divide \eqref{submain}
	by $\phi_s(|z|)$ and take $z=y^i-y^j$.
	By \eqref{pairroot}, the coefficient of $|z|^{-\alpha}$
	vanishes.
	
	Summing over $M$ and using \eqref{crossdriftM}
	to estimate the mixed drift terms, we obtain
	\[
	\frac{(\partial_s+\Lambda_\alpha^*)U_s^M}{U_s^M}
	\le C+\left(\frac{\nu\sigma_N}{N}
	-\frac{2\nu(d-\alpha)}{N}\right)
	\sum_{\substack{i<j\\\{i,j\}\notin M}}
	\frac{1}{|y^i-y^j|^\alpha}.
	\]
	This proves \eqref{eq:hk-matchsub}.
\end{proof}

\subsubsection*{The upper weight}

For the upper bound, we use a time-independent weight
comparable to $W_{\sigma_+,1}$ and smooth away from collisions.
Since the pair factor $(1\vee r^{-1})^{\sigma_+}$ is not
differentiable at $r=1$, we replace it by a smooth
function $\phi$ on $(0,\infty)$.

Choose $\chi_0\in C^\infty([0,\infty))$ such that
$0\le\chi_0\le1$, $\chi_0=1$ on $[0,3]$ and
$\chi_0=0$ on $[4,\infty)$.
For $r>0$, set
\[
\phi(r):=3^{-\sigma_+}
\exp\left(-\sigma_+\int_3^r
\frac{\chi_0(v)}{v}\dd v\right)
\]
and define
\[
W(y):=\prod_{i<j}\phi(|y^i-y^j|).
\]

By construction, $\phi(r)=r^{-\sigma_+}$ for
$0<r\le3$ and $\phi$ is constant for $r\ge4$.
Hence
\begin{equation}\label{eq:hk-upperweight}
	c\,W_{\sigma_+,1}(y)\le W(y)
	\le C\,W_{\sigma_+,1}(y).
\end{equation}
Moreover,
\[
0\le-r\frac{\phi'(r)}{\phi(r)}
=\sigma_+\chi_0(r)\le\sigma_+,\qquad r>0.
\]
Thus \eqref{crossdrift} applies with $\gamma=\sigma_+$.

For the jump term $A_\alpha W$, we adapt the argument
in \cite[proof of Lemma~8, Step~1]{BK}.

\begin{lemma}[Upper collision weight]\label{lem:hk-super}
	Away from collisions, we have
	\begin{equation}\label{superU}
		-\Lambda_\alpha^*W(y)
		\le\left(C-\frac{\nu(N-2)\sigma_+}{N}
		\sum_{i<j}\frac{1}{|y^i-y^j|^\alpha}\right)W(y).
	\end{equation}
\end{lemma}
\begin{proof}
	We first estimate the jump term.
	By Lemma~\ref{lem:hk-powers},
	$(N-1)\sigma_+<d-\alpha$.
	Since
	\[
	\phi(|z|)^{N-1}-|z|^{-(N-1)\sigma_+}
	\]
	vanishes for $0<|z|\le3$ and extends to a function
	in $C_b^2(\R^d)$, its fractional Laplacian is bounded.
	Hence, by \eqref{riesz},
	\[
	(-\Delta_z)^{\alpha/2}\bigl(\phi(|z|)^{N-1}\bigr)
	\ge\frac{\mathcal C((N-1)\sigma_+)}
	{|z|^{(N-1)\sigma_++\alpha}}-C.
	\]
	Using $\phi(r)=r^{-\sigma_+}$ for $0<r\le3$
	and $\inf_{r>0}\phi(r)>0$, we obtain
	\begin{equation}\label{eq:upper-pair}
		\frac{(-\Delta_z)^{\alpha/2}
			\bigl(\phi(|z|)^{N-1}\bigr)}
		{\phi(|z|)^{N-1}}
		\ge\frac{\mathcal C((N-1)\sigma_+)}
		{|z|^\alpha}-C,\qquad z\ne0.
	\end{equation}
	
	A jump of particle $i$ affects only the $N-1$
	factors involving $y^i$. By the arithmetic--geometric
	mean inequality,
	\begin{equation}\label{eq:upper-product}
		1-\frac{W(y+h_i)}{W(y)}
		\ge\frac{1}{N-1}\sum_{j\ne i}
		\left[1-
		\left(\frac{\phi(|y^i-y^j+h|)}
		{\phi(|y^i-y^j|)}\right)^{N-1}\right].
	\end{equation}
	
	We integrate \eqref{eq:upper-product} over $|h|>\delta$
	with respect to the L\'evy measure
	$c_{d,\alpha}|h|^{-d-\alpha}\dd h$
	and let $\delta\downarrow0$.
	The singularities at $h=y^j-y^i$ are integrable
	since $(N-1)\sigma_+<d$.
	
	Summing over $i$ and applying \eqref{eq:upper-pair},
	we obtain
	\begin{equation}\label{eq:upper-jump}
		\begin{aligned}
			\frac{A_\alpha W(y)}{W(y)}
			&\ge\frac{2}{N-1}\sum_{i<j}
			\frac{(-\Delta_{y^i})^{\alpha/2}
				\bigl(\phi(|y^i-y^j|)^{N-1}\bigr)}
			{\phi(|y^i-y^j|)^{N-1}}\\
			&\ge\frac{2\mathcal C((N-1)\sigma_+)}{N-1}
			\sum_{i<j}\frac{1}{|y^i-y^j|^\alpha}-C.
		\end{aligned}
	\end{equation}
	The factor two arises because each pair occurs twice.
	
	For the drift, we apply \eqref{crossdrift} with
	$e_{ij}(r)=\sigma_+\chi_0(r)$.
	Since $\chi_0=1$ on $[0,3]$, we have
	\[
	0\le\frac{1-\chi_0(r)}{r^\alpha}
	\le 3^{-\alpha},\qquad r>0.
	\]
	Consequently,
	\begin{equation}\label{eq:upper-drift}
		\frac{\operatorname{div}(b_{\alpha,0}W)(y)}{W(y)}
		\le C+\frac{\nu}{N}
		\bigl(2(d-\alpha)+(N-4)\sigma_+\bigr)
		\sum_{i<j}\frac{1}{|y^i-y^j|^\alpha}.
	\end{equation}
	
	Finally, by \eqref{plusroot} for $N\ge3$ and
	\eqref{pairroot} for $N=2$,
	\[
	\frac{\mathcal C((N-1)\sigma_+)}{N-1}
	=\frac{\nu}{N}
	\bigl(d-\alpha+(N-3)\sigma_+\bigr).
	\]
	Combining \eqref{eq:upper-jump} and
	\eqref{eq:upper-drift} with
	\[
	-\Lambda_\alpha^*W
	=-A_\alpha W+\operatorname{div}(b_{\alpha,0}W)
	\]
	yields \eqref{superU}.
\end{proof}

\subsection{Comparison for the adjoint semigroups}\label{comparison}

To preserve the spatial decay in \eqref{baseline}, we multiply
the lower weights $U_s$ and $U_s^M$ by a smooth positive
function $L$ of the final positions.
For the upper bound, we use $LW$ to estimate exponential
moments of the process killed at its first large jump.

Recall the operators $J$ and $S_s^\eps$ introduced
in the proof of Lemma~\ref{lem:hk-baseline}.
By translation invariance of Lebesgue measure,
\[
\|J\|_{p\to p}\le J1.
\]
The contribution of the large jumps to the generator
of $P_s^\eps$ is $Jf-(J1)f$.
Killing the process at the first large jump leaves
only the term $-(J1)f$.
Thus the generator of $S_s^\eps$ is
$-\Lambda_{\alpha,\eps}-J$.

By the bounded perturbation formula
\cite[Corollary~III.1.7]{EN},
\begin{equation}\label{eq:killed-semigroup}
	S_s^\eps=P_s^\eps
	-\int_0^s P_{s-v}^\eps J S_v^\eps\dd v.
\end{equation}
Iterating \eqref{eq:killed-semigroup} gives the
Dyson--Phillips series~\cite[Theorem~III.1.10]{EN}.
Since $P_s^\eps$ is an $L^p$-contraction, the term
containing $\ell$ factors of $J$ has operator norm
bounded by
\[
\frac{(sJ1)^\ell}{\ell!}.
\]
By Lemma~\ref{lem:hk-limit} and dominated convergence,
we may pass to the limit in each term and then in
the series. Hence, for every $s\ge0$,
\[
S_s:=e^{-s(\Lambda_\alpha+J)}
=\mathrm{s}\text{-}L^p\text{-}\lim_{\eps\downarrow0}
S_s^\eps.
\]
Passing to the limit in $0\le S_s^\eps\le P_s^\eps$
gives $0\le S_s\le P_s$.
In particular, for $s>0$, $S_s$ admits a kernel
$k_s(x,y)$ satisfying
\[
0\le k_s(x,y)\le p_\alpha(s,x,y).
\]

Throughout this subsection, we assume that
$L\in L^1(\R^{dN})$ and that $\nabla\log L$ and
$\nabla^2\log L$ are bounded.
Since the oscillation of $\log L$ on each unit cube
is uniformly bounded, we have
\begin{equation}\label{cube}
	\sum_{m\in\mathbb Z^{dN}}
	\sup_{y\in m+[0,1]^{dN}}L(y)
	\le C\langle L\rangle<\infty.
\end{equation}
For $N=2$, we also assume that $L$ depends only on
the centre of mass $(y^1+y^2)/2$ whenever
$|y^1-y^2|\le2$.

The next lemma transfers the differential inequalities
in Lemmas~\ref{lem:hk-sub} and~\ref{lem:hk-super}
to the adjoint semigroups.
The estimate for $P_T^*L$ yields the lower collision
weights, while that for $S_T^*(LW)$ gives the weighted
$L^1$ estimate used in Section~\ref{upper}.

\begin{lemma}\label{lem:hk-comparison}
	For every $0\le T\le1$, we have, almost everywhere
	on $\R^{dN}$,
	\begin{equation}\label{compsem}
		P_T^*L\ge e^{-CT}LU_T,\qquad
		S_T^*(LW)\le e^{CT}LW.
	\end{equation}
	
	Let $N\ge3$ and let $M$ be a collection of disjoint
	pairs. Assume that, for each $\{i,j\}\in M$,
	$L$ depends on $y^i$ and $y^j$ only through their
	centre of mass $(y^i+y^j)/2$ whenever $|y^i-y^j|\le2$.
	Then
	\begin{equation}\label{compsemM}
		P_T^*L\ge e^{-CT}LU_T^M.
	\end{equation}
	
	The constant $C$ is independent of $T$ and $M$
	and depends on $L$ only through
	$\|\nabla\log L\|_\infty$ and
	$\|\nabla^2\log L\|_\infty$.
\end{lemma}

The proof is given in Appendix~\ref{app:comparison}.

\subsubsection*{Conclusion of the lower bound}

We now combine \eqref{baseline} with
Lemma~\ref{lem:hk-comparison} to obtain the lower
bounds in Theorem~\ref{hk}.

For fixed $x\in\R^{dN}$, set
\[
L_x(y):=g_x(\pi(y))
=\prod_{i=1}^N g(\pi^i(y)-x^i),
\]
where $\pi$ is the map constructed in the proof of
Lemma~\ref{lem:hk-disp}.

By \eqref{eq:hk-pi}, \eqref{eq:hk-free} and stable scaling,
\begin{equation}\label{eq:hk-Lx}
	c\,p_\alpha^0(t,x,y)\le L_x(y)
	\le C\,p_\alpha^0(t,x,y),
	\qquad \frac12\le t\le1.
\end{equation}

Since the first two derivatives of $\log g$ are bounded,
\eqref{eq:hk-pi} gives
\[
\|\nabla\log L_x\|_\infty
+\|\nabla^2\log L_x\|_\infty\le C.
\]
Thus the oscillation of $\log L_x$ on each unit cube
is uniformly bounded. Consequently,
\[
\sum_{m\in\mathbb Z^{dN}}
\sup_{y\in m+[0,1]^{dN}}L_x(y)
\le C\int_{\R^{dN}}L_x(y)\dd y\le C.
\]
For $N=2$ and $|y^1-y^2|\le2$, we also have
\[
\pi^1(y)=\pi^2(y)=\frac{y^1+y^2}{2}.
\]
Hence $L_x$ satisfies the assumptions of
Lemma~\ref{lem:hk-comparison} uniformly in $x$.

By \eqref{baseline} and \eqref{eq:hk-Lx},
\[
p_\alpha(1/2,x,z)\ge cL_x(z).
\]
Applying the semigroup property and \eqref{compsem},
we obtain, for almost every $x,y\in\R^{dN}$,
\begin{equation}\label{eq:hk-lowerone}
	\begin{aligned}
		p_\alpha(1,x,y)
		&=\int_{\R^{dN}}p_\alpha(1/2,x,z)
		p_\alpha(1/2,z,y)\dd z\\
		&\ge c(P_{1/2}^*L_x)(y)\\
		&\ge c'L_x(y)U_{1/2}(y)\\
		&\ge c''p_\alpha^0(1,x,y)W_{\sigma_-,1}(y),
	\end{aligned}
\end{equation}
where the last inequality follows from \eqref{eq:hk-Lx}
and $U_{1/2}\ge cW_{\sigma_-,1}$.

For $N\ge3$, let $M$ be a collection of disjoint pairs.
We apply the two-particle construction of $\pi$ separately
to each pair in $M$, leaving the remaining positions
unchanged. The resulting function $L_x$ satisfies the same
bounds as above and depends on each pair
$\{i,j\}\in M$ only through its midpoint whenever
$|y^i-y^j|\le2$.

The last assertion of Lemma~\ref{lem:hk-comparison}
therefore gives
\[
(P_{1/2}^*L_x)(y)\ge cL_x(y)U_{1/2}^M(y).
\]
Arguing as in \eqref{eq:hk-lowerone}, we obtain
\[
p_\alpha(1,x,y)\ge c\,p_\alpha^0(1,x,y)
\prod_{\{i,j\}\in M}
\left(1\vee\frac{1}{|y^i-y^j|}\right)^{\sigma_N}.
\]
Taking the maximum over the finitely many choices of $M$
proves the lower bound with the weight \eqref{match}
at time one.

\subsection{The upper bound}\label{upper}

We first obtain a weighted upper bound for the kernel
$k_s$ of the killed semigroup $S_s$ by adapting the
extrapolation argument in
\cite[Appendix~A, proof of Theorem~5]{BK}.
Exponential moment estimates then yield the additional
factor $e^{-c|x-y|}$.
Finally, summing over the number of large jumps gives
the product decay of the free heat kernel
\eqref{free_kernel}.

\begin{lemma}[Weighted exponential upper bound]\label{lem:hk-small}
	For every $0<s\le1$ and almost every $x,y\in\R^{dN}$,
	we have
	\begin{equation}\label{smallupper}
		k_s(x,y)\le C s^{-dN/\alpha}e^{-c|x-y|}W(y).
	\end{equation}
\end{lemma}

\begin{proof}
	\textit{Step 1. (A weighted Nash estimate).}
	For $j\ge1$, set
	\[
	L_j(y):=\exp\left(-3\left(\sqrt{j^2+|\pi(y)|^2}-j\right)\right),
	\]
	where $\pi$ is the map constructed in the proof of
	Lemma~\ref{lem:hk-disp} using all pairs.
	
	By \eqref{eq:hk-pi},
	\[
	L_j(y)\le C_j e^{-3|y|},\qquad
	\|\nabla\log L_j\|_\infty
	+\|\nabla^2\log L_j\|_\infty\le C.
	\]
	Thus $L_j$ satisfies the assumptions of
	Lemma~\ref{lem:hk-comparison}, with derivative bounds
	independent of $j$.
	
	Let $f\ge0$ be bounded with compact support.
	By \eqref{compsem},
	\[
	\av{S_s f}{L_jW}\le e^{Cs}\av{f}{L_jW}.
	\]
	Since $L_j\uparrow1$, monotone convergence gives
	\[
	\av{S_s f}{W}\le C\av{f}{W},
	\qquad 0<s\le1.
	\]
	As $\inf W>0$, we obtain
	\begin{equation}\label{eq:hk-weighted-L1}
		\|S_s f\|_1\le C\|Wf\|_1.
	\end{equation}
	
	By Lemma~\ref{lem:hk-limit}, the estimates in
	\eqref{smooth} pass to $P_s$. Since $0\le S_s\le P_s$,
	the semigroup property, interpolation and
	\eqref{eq:hk-weighted-L1} give
	\[
	\begin{aligned}
		\|S_s f\|_\infty
		&\le C s^{-dN/(\alpha p)}\|S_{s/2}f\|_p\\
		&\le C s^{-dN/(\alpha p)}
		\|S_{s/2}f\|_1^{1/p}
		\|S_{s/2}f\|_\infty^{1/q}\\
		&\le C s^{-dN/(\alpha p)}
		\|Wf\|_1^{1/p}
		\|S_{s/2}f\|_\infty^{1/q}.
	\end{aligned}
	\]
	Multiplying by $s^{dN/\alpha}$, we obtain
	\[
	s^{dN/\alpha}\|S_s f\|_\infty
	\le C\|Wf\|_1^{1/p}
	\left((s/2)^{dN/\alpha}
	\|S_{s/2}f\|_\infty\right)^{1/q}.
	\]
	Since $S_s$ is contractive on $L^\infty$, the supremum
	of the left-hand side over $0<s\le1$ is finite.
	Taking the supremum on both sides and using
	$1-1/q=1/p$, we obtain
	\[
	\sup_{0<s\le1}s^{dN/\alpha}\|S_s f\|_\infty
	\le C\|Wf\|_1.
	\]
	By Lebesgue differentiation, it follows that
	\begin{equation}\label{Nashnew}
		k_s(x,y)\le Cs^{-dN/\alpha}W(y),
		\qquad 0<s\le1.
	\end{equation}
	
	\medskip
	\noindent
	\textit{Step 2. (Exponential moments).}
	Let $\ell$ be any scalar component of $\pi$ with
	either sign. Since $|\ell(y)|\le|\pi(y)|$, we have
	\[
	L_j(y)e^{\pm\ell(y)}\le C_j e^{-2|y|}.
	\]
	By \eqref{eq:hk-pi}, the first two derivatives of
	$\log L_j\pm\ell$ are bounded uniformly in $j$.
	Thus Lemma~\ref{lem:hk-comparison} applies to
	$L_j e^{\pm\ell}$ with a constant independent of $j$.
	
	Moreover, by \eqref{eq:hk-pi},
	\[
	|(\nabla_i-\nabla_k)\log(L_j e^\ell)(y)|
	\le C(1\wedge|y^i-y^k|).
	\]
	Grouping the drift terms by pairs as in the proof of
	Lemma~\ref{lem:hk-disp}, we obtain
	\[
	|b_\eps\cdot\nabla\log(L_j e^\ell)|\le C.
	\]
	For the small jumps, Taylor's formula and the bounds
	on the logarithmic derivatives give a remainder
	bounded by $CL_j(y)e^{\ell(y)}|h|^2$ for $|h|\le1$.
	Since the killing term is nonpositive,
	\[
	(-\Lambda_{\alpha,\eps}-J)(L_j e^\ell)
	\le CL_j e^\ell.
	\]
	It\^o's formula up to the first large jump yields
	\[
	S_s^\eps(L_j e^\ell)\le e^{Cs}L_j e^\ell.
	\]
	
	Passing to the strong limit as $\eps\downarrow0$
	and applying \eqref{compsem} to $L_j e^{-\ell}$,
	we obtain
	\[
	S_s(L_j e^\ell)\le e^{Cs}L_j e^\ell,
	\qquad
	S_s^*(WL_j e^{-\ell})\le e^{Cs}WL_j e^{-\ell}.
	\]
	Letting $j\to\infty$ and using monotone convergence gives
	\[
	S_s e^\ell\le Ce^\ell,\qquad
	S_s^*(We^{-\ell})\le CWe^{-\ell},
	\qquad 0<s\le1.
	\]
	Both inequalities are understood as kernel integrals.
	
	Since $|\pi(y)-y|\le C$,
	\[
	e^{c_0|x-y|}
	\le C\sum_\ell e^{\ell(y)-\ell(x)},
	\qquad c_0=\frac{1}{\sqrt{dN}},
	\]
	where the sum runs over all scalar components of $\pi$
	with both signs. 
\begin{subequations}\label{moments}
	Integrating against $k_s(x,y)\dd y$ and using the
	estimate for $S_s e^\ell$, we obtain
	\begin{equation}\label{moments-S}
		\int_{\R^{dN}}k_s(x,y)e^{c_0|x-y|}\dd y
		\le C.
	\end{equation}
	Similarly, the estimate for $S_s^*(We^{-\ell})$ gives
	\begin{equation}\label{moments-adjoint}
		\int_{\R^{dN}}W(x)k_s(x,y)e^{c_0|x-y|}\dd x
		\le CW(y).
	\end{equation}
\end{subequations}
Finally, by the triangle inequality,
	\[
	e^{c_0|x-y|/2}
	\le e^{c_0|x-z|}+e^{c_0|z-y|}.
	\]
	Combining the semigroup property with
	\eqref{Nashnew} and \eqref{moments}, we obtain
	\[
	\begin{aligned}
		e^{c_0|x-y|/2}k_s(x,y)
		&\le Cs^{-dN/\alpha}W(y)
		\int_{\R^{dN}}k_{s/2}(x,z)
		e^{c_0|x-z|}\dd z\\
		&\quad+Cs^{-dN/\alpha}
		\int_{\R^{dN}}W(z)k_{s/2}(z,y)
		e^{c_0|z-y|}\dd z\\
		&\le Cs^{-dN/\alpha}W(y).
	\end{aligned}
	\]
	This proves \eqref{smallupper} with $c=c_0/2$.
\end{proof}

\subsubsection*{Restoring the large jumps}

Set
\[
\Psi(x,y):=W(y)g_x(y).
\]
We use the same notation for the corresponding integral
operator.
By \eqref{eq:hk-free} and \eqref{eq:hk-upperweight},
the upper bound in \eqref{twoest} at $t=1$ reduces to
\[
p_\alpha(1,x,y)\le C\Psi(x,y).
\]
To sum over the number of large jumps, we first show
that composing $\Psi$ on either side with $S_s$ or $J_i$
yields a kernel bounded by $C\Psi$.

\begin{lemma}\label{lem:hk-compose}
	For $0<s\le1$ and $1\le i\le N$, the following
	kernel estimates hold:
	\begin{equation}\label{compositions}
		S_s\Psi+\Psi S_s\le C\Psi,\qquad
		J_i\Psi+\Psi J_i\le C\Psi.
	\end{equation}
\end{lemma}

\begin{proof}
	By \eqref{eq:hk-g} and the triangle inequality in $\R^{d+1}$,
	\[
	g(v+h)\le(1+|h|)^{d+\alpha}g(v),
	\qquad v,h\in\R^d.
	\]
	Applying this inequality to each factor of $g_x(z)$
	with $v=y^i-x^i$ and $h=z^i-y^i$, we obtain
	\[
	\begin{aligned}
		g_x(z)
		&\le g_x(y)\prod_{i=1}^N
		(1+|z^i-y^i|)^{d+\alpha}\\
		&\le (1+|z-y|)^{N(d+\alpha)}g_x(y)\\
		&\le Ce^{c_0|z-y|}g_x(y).
	\end{aligned}
	\]
	Since $g$ is even, interchanging $x$ and $y$ gives
	\[
	g_z(y)\le Ce^{c_0|x-z|}g_x(y).
	\]
 By \eqref{moments-S}, we obtain
	\[
	\begin{aligned}
		(S_s\Psi)(x,y)
		&\le C\Psi(x,y)\int_{\R^{dN}}
		k_s(x,z)e^{c_0|x-z|}\dd z\\
		&\le C\Psi(x,y).
	\end{aligned}
	\]
Similarly, by \eqref{moments-adjoint},
	\[
	\begin{aligned}
		(\Psi S_s)(x,y)
		&\le Cg_x(y)\int_{\R^{dN}}
		W(z)k_s(z,y)e^{c_0|z-y|}\dd z\\
		&\le C\Psi(x,y).
	\end{aligned}
	\]
	For the large jumps, we use
	\[
	\frac{\mathbf1_{\{|h|>1\}}}{|h|^{d+\alpha}}
	\le Cg(h)
	\]
	and
	\begin{equation}\label{eq:hk-g-product}
		g(h)g(v-h)
		\le Cg(v)\bigl(g(h)+g(v-h)\bigr).
	\end{equation}
	The latter follows from $\max\{|h|,|v-h|\}\ge |v|/2$.
	
	By the definition of $J_i$, Tonelli's theorem and
	a change of variables,
	\[
	\begin{aligned}
		(J_i\Psi)(x,y)
		&=c_{d,\alpha}\int_{|h|>1}
		\Psi(x+h_i,y)\frac{\dd h}{|h|^{d+\alpha}},\\
		(\Psi J_i)(x,y)
		&=c_{d,\alpha}\int_{|h|>1}
		\Psi(x,y-h_i)\frac{\dd h}{|h|^{d+\alpha}}.
	\end{aligned}
	\]
	In both integrals, the factor $g(y^i-x^i)$ is replaced
	by $g(y^i-x^i-h)$. Only the second integral involves
	a change in the weight $W$.
	
	Thus, by \eqref{eq:hk-g-product},
	\[
	\begin{aligned}
		\frac{(J_i\Psi)(x,y)}{\Psi(x,y)}
		&\le C\int_{\R^d}
		\bigl(g(h)+g(y^i-x^i-h)\bigr)\dd h\\
		&=2C\|g\|_1\le C.
	\end{aligned}
	\]
	Similarly,
	\[
	\frac{(\Psi J_i)(x,y)}{\Psi(x,y)}
	\le C\int_{\R^d}
	\bigl(g(h)+g(y^i-x^i-h)\bigr)
	\frac{W(y-h_i)}{W(y)}\dd h.
	\]
	By \eqref{eq:hk-upperweight} and the
	arithmetic--geometric mean inequality,
	\[
	\begin{aligned}
		\frac{W(y-h_i)}{W(y)}
		&\le C\prod_{j\ne i}
		\left(1\vee\frac{1}{|y^i-y^j-h|}\right)^{\sigma_+}\\
		&\le C\left(1+\sum_{j\ne i}
		\frac{1}{|y^i-y^j-h|^{(N-1)\sigma_+}}\right).
	\end{aligned}
	\]
	Since $(N-1)\sigma_+<d$ by
	Lemma~\ref{lem:hk-powers}, the singularities at
	$h=y^i-y^j$ are locally integrable.
	Indeed, using $0<g\le1$ and splitting the integral
	at $|y^i-y^j-h|=1$, we obtain
	\[
	\begin{aligned}
		\int_{\R^d}
		\frac{g(h)+g(y^i-x^i-h)}
		{|y^i-y^j-h|^{(N-1)\sigma_+}}\dd h
		& \le 2\int_{B(0,1)}
		\frac{\dd h}{|h|^{(N-1)\sigma_+}}
		+2\|g\|_1\\
		&=\frac{2|\mathbb S^{d-1}|}
		{d-(N-1)\sigma_+}+2\|g\|_1
		\le C.
	\end{aligned}
	\]
	Thus $\Psi J_i\le C\Psi$, proving \eqref{compositions}.
\end{proof}

\bigskip

\begin{proof}[Completion of the proof of Theorem~\ref{hk}]
	Since $J$ is bounded on $L^p(\R^{dN})$ and
	\[
	-\Lambda_\alpha=(-\Lambda_\alpha-J)+J,
	\]
	the Dyson--Phillips expansion
	\cite[Theorem~III.1.10]{EN} gives
	\[
	P_1=S_1+\sum_{\ell=1}^\infty
	\int_{\substack{s_1,\ldots,s_\ell>0\\
			s_1+\cdots+s_\ell<1}}
	S_{s_0}J S_{s_1}\cdots J S_{s_\ell}
	\dd s_1\cdots\dd s_\ell,
	\]
	where $s_0=1-s_1-\cdots-s_\ell$.
	The series converges in operator norm.
	
	The term with $\ell$ factors of $J$ corresponds to
	$\ell$ large jumps. Since $s_0+\cdots+s_\ell=1$,
	there exists $j\in\{0,\ldots,\ell\}$ such that
	\[
	s_j\ge\frac{1}{\ell+1}.
	\]
	By \eqref{eq:hk-g},
	\[
	e^{-c|x-y|}
	\le C(1+|x-y|)^{-N(d+\alpha)}
	\le Cg_x(y).
	\]
	Hence \eqref{smallupper} gives
	\[
	k_{s_j}(x,y)
	\le C(\ell+1)^{dN/\alpha}\Psi(x,y).
	\]
	We now apply \eqref{compositions} successively
	on both sides of $S_{s_j}$.
	Since $J=\sum_{i=1}^N J_i$, each of the remaining
	$\ell$ semigroup factors and $\ell$ factors of $J$
	contributes at most a constant. Thus
	\[
	\bigl(S_{s_0}J S_{s_1}\cdots J S_{s_\ell}\bigr)(x,y)
	\le C^{2\ell+1}(\ell+1)^{dN/\alpha}\Psi(x,y).
	\]
	The same estimate holds for $S_1$ with $\ell=0$.
	
	Since all terms in the Dyson--Phillips expansion are
	nonnegative, Tonelli's theorem shows that the sum of
	their kernels represents $P_1$ and hence coincides
	almost everywhere with $p_\alpha(1,x,y)$.
	
	The preceding bound is independent of $s_0,\ldots,s_\ell$.
	Integrating over the simplex of volume $1/\ell!$ and
	summing over $\ell$, we obtain
	\[
	\begin{aligned}
		p_\alpha(1,x,y)
		&\le\Psi(x,y)\sum_{\ell=0}^\infty
		\frac{C^{2\ell+1}(\ell+1)^{dN/\alpha}}{\ell!}\\
		&\le C'\Psi(x,y).
	\end{aligned}
	\]
	for almost every $x,y\in\R^{dN}$.
	
	By \eqref{eq:hk-upperweight} and \eqref{eq:hk-free},
	\[
	p_\alpha(1,x,y)
	\le C W_{\sigma_+,1}(y)p_\alpha^0(1,x,y).
	\]
	Together with \eqref{eq:hk-lowerone} and its analogue
	for disjoint pairs, this proves the theorem at $t=1$.
	
	Finally, by \eqref{scaling} and the scaling of
	the free heat kernel,
	\[
	\frac{p_\alpha(t,x,y)}{p_\alpha^0(t,x,y)}
	=\frac{p_\alpha(1,t^{-1/\alpha}x,t^{-1/\alpha}y)}
	{p_\alpha^0(1,t^{-1/\alpha}x,t^{-1/\alpha}y)}.
	\]
	Since
	\[
	W_{\gamma,1}(t^{-1/\alpha}y)=W_{\gamma,t}(y)
	\]
	and each product in \eqref{match} scales in the same way,
	the bounds at time one extend to every $t>0$.
\end{proof}

\bigskip

 \section{The two-particle case and isolated collisions}\label{pairs}
 
 In Section~\ref{twopart}, we derive sharp heat kernel
 bounds for the relative motion of two particles by
 integrating over the final centre of mass.
 In Section~\ref{sharp}, we use the two-particle case of
 Theorem~\ref{hk} to prove that, for $N\ge3$, the exponent
 $\sigma_N$ is optimal in uniform lower bounds near
 an isolated pair collision.

 \subsection{The relative motion for two particles}\label{twopart}
 
 Assume \eqref{twocond} and set
 \[
 r=x^1-x^2,\qquad w=y^1-y^2,\qquad
 z=\frac{y^1+y^2}{2},\qquad s=2t.
 \]
 On functions of $r$ alone, the formal operator
 $\Lambda_\alpha$ reduces to
 \[
 2\left((-\Delta_r)^{\alpha/2}
 +\frac{\nu}{2}\frac{r}{|r|^\alpha}\cdot\nabla_r\right).
 \]
 Indeed, each particle contributes one copy of the
 fractional Laplacian, and the two drift terms add.
 This explains the time change $s=2t$.
 
 Recall from the proof of Lemma~\ref{lem:hk-limit} that
 \[
 R_t^\eps=X_t^{1,\eps}-X_t^{2,\eps}.
 \]
 For $f\in C_c^\infty(\R^d)$, the coupling argument
 following \eqref{eq:hk-avoid} shows that
 $\mathbb E_r f(R_{s/2}^\eps)$ converges as
 $\eps\downarrow0$ for every $r\ne0$.
 
 We claim that, for almost every $x\in\R^{2d}$,
 \[
 \lim_{\eps\downarrow0}\mathbb E_r f(R_{s/2}^\eps)
 =\int_{\R^{2d}}p_\alpha(s/2,x,y)f(y^1-y^2)\dd y.
 \]
 Indeed, for fixed $M>0$, Lemma~\ref{lem:hk-limit}
 applies to
 \[
 f(y^1-y^2)\mathbf1_{\{|y|\le M\}}.
 \]
 As $M\to\infty$, the truncation error tends to zero
 uniformly in $\eps$ on bounded sets of initial positions
 by \eqref{disp}. For the limiting kernel, the same
 conclusion in $L^1_{\rm loc}$ follows from conservation
 of mass and dominated convergence. This proves the claim.
 
 Since the limit depends only on $r$, so does the law
 of the relative position, up to null sets.
 The change of variables $(y^1,y^2)\mapsto(z,w)$ has
 absolute Jacobian one. Hence the density of the relative
 motion at the rescaled time $s$ is given by
 \begin{equation}\label{eq:hk-relative}
 	p_\alpha^{\rm rel}(s,r,w)
 	=\int_{\R^d}p_\alpha\left(
 	\frac{s}{2},x,
 	\left(z+\frac w2,z-\frac w2\right)
 	\right)\dd z
 \end{equation}
 for almost every $(x,w)$.
 
 For the free kernel, symmetry and the semigroup
 property give
 \[
 \int_{\R^d}p_\alpha^0\left(
 \frac{s}{2},x,
 \left(z+\frac w2,z-\frac w2\right)
 \right)\dd z
 =e^{-s(-\Delta)^{\alpha/2}}(r-w).
 \]
 
 Since $\sigma_-=\sigma_+=\sigma_2$, the two weights
 in \eqref{twoest} coincide and depend only on $w$.
 Multiplying \eqref{twoest} by $p_\alpha^0$ and
 integrating in $z$, we obtain
 \begin{equation}\label{eq:hk-KSS}
 	c\left(1\vee\frac{s^{1/\alpha}}{|w|}\right)^{\sigma_2}
 	\le
 	\frac{p_\alpha^{\rm rel}(s,r,w)}
 	{e^{-s(-\Delta)^{\alpha/2}}(r-w)}
 	\le
 	C\left(1\vee\frac{s^{1/\alpha}}{|w|}\right)^{\sigma_2}
 \end{equation}
 for every $s>0$ and almost every $r,w\in\R^d$.
 Here replacing $(s/2)^{1/\alpha}$ by $s^{1/\alpha}$
 only changes the constants.
 
 \medskip
 
 For $d\ge3$, \eqref{eq:hk-KSS} recovers the estimate
 of Kinzebulatov, Semenov and Szczypkowski
 \cite[Theorem~3]{KSS}.
 In their notation,
 \[
 \beta=d-\sigma_2,\qquad
 \sqrt{\delta}=\frac{\nu(d-\alpha)}{4\kappa}.
 \]
 Indeed, by \eqref{pairroot},
 \[
 \frac{\mathcal C(d-\beta)}{\beta-\alpha}
 =\frac{\nu}{2}
 =\frac{2\kappa\sqrt{\delta}}{d-\alpha},
 \]
 in agreement with \cite[(1) and (3)]{KSS}.
 Thus \eqref{twocond} is equivalent to $0<\delta<4$.
 
 It remains to verify that the two regularizations
 lead to the same semigroup.
 The approximating operators in \cite[Section~3]{KSS}
 contain the additional killing potential
 \[
 \frac{\alpha\nu\eps}{2|r|_\eps^{\alpha+2}}.
 \]
 By the Feynman--Kac formula, the corresponding
 regularized semigroup applied to $f$ is given by
 \[
 \mathbb E_r\left[
 f(R_{s/2}^\eps)
 \exp\left(
 -\frac{\alpha\nu\eps}{2}
 \int_0^s\frac{\dd u}{|R_{u/2}^\eps|_\eps^{\alpha+2}}
 \right)\right].
 \]
 
 For $0<\rho<|r|$, the absolute difference between
 this expression and $\mathbb E_r f(R_{s/2}^\eps)$
 is bounded by
 \[
 \|f\|_\infty
 \left[
 \left(\frac{\rho}{|r|}\right)^{d-\alpha-\sigma_2}
 +\frac{s\alpha\nu\eps}{2\rho^{\alpha+2}}
 \right].
 \]
 Indeed, \eqref{eq:hk-avoid} bounds the probability
 that $R^\eps$ enters $B(0,\rho)$ before time $s/2$.
 On the complementary event, we use
 $|R_{u/2}^\eps|\ge\rho$ for $0\le u\le s$
 and $1-e^{-v}\le v$ for $v\ge0$.
 
 Letting first $\eps\downarrow0$ and then
 $\rho\downarrow0$, we conclude that the two
 regularized semigroups have the same pointwise limit
 for every $r\ne0$.
 The strong convergence along the sequence in
 \cite[Proposition~10$(i)$]{KSS} therefore identifies
 $p_\alpha^{\rm rel}$ with the heat kernel of \cite{KSS}
 up to a set of measure zero.
 
 We finally note that \eqref{eq:hk-KSS} also holds
 in dimension two, whereas \cite[Theorem~3]{KSS}
 is stated for $d\ge3$.
 
 \subsection{Optimality at an isolated pair collision}\label{sharp}
 
 Let $N\ge3$ and assume \eqref{bkcond}.
 By scaling, it suffices to consider $t=1$.
 Taking the single pair $\{1,2\}$ in \eqref{match} gives
 \[
 \frac{p_\alpha(1,x,y)}{p_\alpha^0(1,x,y)}
 \ge c|y^1-y^2|^{-\sigma_N},
 \qquad 0<|y^1-y^2|<1.
 \]
 We show that no larger exponent is possible, even when
 all other final pair distances are at least one.
 
 Suppose that, for some $\gamma\ge0$ and $c>0$,
 \begin{equation}\label{eq:isolated-lower}
 	\frac{p_\alpha(1,x,y)}{p_\alpha^0(1,x,y)}
 	\ge c|y^1-y^2|^{-\gamma}
 \end{equation}
 for almost every $x,y\in\R^{dN}$ such that
 $0<|y^1-y^2|<1$ and all other final pair distances
 are at least one.
 
 The idea is to send the remaining particles to infinity,
 so that only the interaction between particles $1$ and $2$
 survives.
 
 \medskip
 \noindent
 \text{Step 1. Separation of the particles.}
 Choose distinct nonzero vectors $v_3,\ldots,v_N\in\R^d$
 and set
 \[
 a_R:=R(0,0,v_3,\ldots,v_N).
 \]
 Let $\widehat X^\eps$ start at $x$ and retain only
 the interaction between particles $1$ and $2$.
 The first two particles form a system with coupling
 $2\nu/N$, while the remaining particles evolve independently
 according to the free dynamics.
 
 Condition \eqref{bkcond} remains valid with $N$ replaced
 by $2$ and $\nu$ by $2\nu/N$. Since
 $(2\nu/N)/2=\nu/N$, the corresponding collision exponent
 in \eqref{pairroot} is precisely $\sigma_N$.
 
 We drive $\widehat X^\eps$ and $X^\eps(x+a_R)$
 by the same stable processes.
 Fix $x^1\ne x^2$, $0<2\rho<|x^1-x^2|$ and $M>0$.
 Consider the event
 \[
 \sup_{0\le s\le1}|Z_s|\le M,\qquad
 \inf_{0\le s\le1}
 |\widehat X_s^{1,\eps}-\widehat X_s^{2,\eps}|
 \ge2\rho.
 \]
 By \eqref{eq:hk-avoid}, the probability of its complement
 is bounded by
 \[
 \mathbb P\left(\sup_{0\le s\le1}|Z_s|>M\right)
 +\left(\frac{2\rho}{|x^1-x^2|}\right)^{d-\alpha-\sigma_N}.
 \]
 
 On this event,
 \[
 \sup_{0\le s\le1}|\widehat X_s^\eps|
 \le |x|+M+C\rho^{1-\alpha}.
 \]
 As long as
 \[
 |X_s^\eps(x+a_R)-a_R-\widehat X_s^\eps|
 \le\frac{\rho}{2},
 \]
 the distance between the first two particles in the full
 system is at least $\rho$. For sufficiently large $R$,
 all other pair distances are at least $cR$.
 
 As in the proof of Lemma~\ref{lem:hk-limit}, the drift
 of the first pair is Lipschitz on $\{|z|\ge\rho\}$,
 uniformly in $\eps$. Each remaining interaction is bounded
 by $CR^{1-\alpha}$. Gronwall's inequality therefore gives
 \[
 |X_s^\eps(x+a_R)-a_R-\widehat X_s^\eps|
 \le C_\rho R^{1-\alpha}
 \]
 up to the first time the left-hand side reaches $\rho/2$.
 Since the difference is continuous and $\alpha>1$,
 this time exceeds one for sufficiently large $R$.
 
 Thus, for every $f\in C_c^\infty(\R^{dN})$, letting first
 $R\to\infty$, then $M\to\infty$ and $\rho\downarrow0$,
 we obtain
 \begin{equation}\label{eq:hk-decoupling}
 	\lim_{R\to\infty}\sup_{\eps>0}
 	\left|
 	\mathbb E f\bigl(X_1^\eps(x+a_R)-a_R\bigr)
 	-\mathbb E f(\widehat X_1^\eps)
 	\right|=0.
 \end{equation}
 The convergence is uniform on compact subsets of
 $\{x^1\ne x^2\}$.
 
 \medskip
 \noindent
 \text{Step 2. Passage to the limit.}
 Let $\widehat p_\alpha$ denote the product of the limiting
 two-particle kernel with coupling $2\nu/N$ and the remaining
 $N-2$ free densities.
 
 For fixed $R$, both expectations in \eqref{eq:hk-decoupling}
 converge strongly in $L^2(\R^{dN})$ as $\eps\downarrow0$.
 For the first, apply Lemma~\ref{lem:hk-limit} to
 $f(\cdot-a_R)$ and use translation invariance of the
 $L^2$ norm. For the second, apply the same lemma to the
 first two particles, first on tensor products and then
 by density and contractivity.
 
 The uniformity in $\eps$ in \eqref{eq:hk-decoupling}
 therefore yields
 \[
 \begin{aligned}
 	&\int_{\R^{dN}}p_\alpha(1,x+a_R,y+a_R)f(y)\dd y
 	\longrightarrow
 	\int_{\R^{dN}}\widehat p_\alpha(1,x,y)f(y)\dd y
 \end{aligned}
 \]
 as $R\to\infty$, in $L^2$ on every compact subset of
 $\{x^1\ne x^2\}$.
 
 Now take $f\ge0$ supported in $\{0<|y^1-y^2|<1\}$.
 For sufficiently large $R$, all other pair distances
 in $y+a_R$ exceed one on the support of $f$.
 Moreover, by \eqref{free_kernel},
 \[
 p_\alpha^0(1,x+a_R,y+a_R)=p_\alpha^0(1,x,y).
 \]
 Thus, integrating \eqref{eq:isolated-lower} against
 $f(y)\dd y$ and passing to the limit, we obtain
 \[
 \int_{\R^{dN}}\widehat p_\alpha(1,x,y)f(y)\dd y
 \ge c\int_{\R^{dN}}
 \frac{p_\alpha^0(1,x,y)}{|y^1-y^2|^\gamma}
 f(y)\dd y.
 \]
 
 Since this holds for every such $f$, the upper bound
 in Theorem~\ref{hk} for the two-particle system gives
 \[
 c|y^1-y^2|^{-\gamma}
 \le\frac{\widehat p_\alpha(1,x,y)}
 {p_\alpha^0(1,x,y)}
 \le C|y^1-y^2|^{-\sigma_N}
 \]
 for almost every $x,y$ with $0<|y^1-y^2|<1$.
 Consequently,
 \[
 c\le C|y^1-y^2|^{\gamma-\sigma_N}.
 \]
 This is impossible for arbitrarily small positive
 $|y^1-y^2|$ if $\gamma>\sigma_N$.
 Hence $\gamma\le\sigma_N$.

 \bigskip 
 
 \appendix
 
 \section{Smoothing estimates and semigroup convergence}\label{app:semigroups}
 
 We retain the assumptions of Theorem~\ref{hk} and the choice
 of $p$ and $q$ in Section~\ref{smoothest}.
 
 \begin{proof}[Proof of Lemma~\ref{lem:hk-smooth}]
 	\text{Step 1. (A uniform bound on the divergence).}
 	We first prove that, for every $f\in H^{\alpha/2}(\R^{dN})$,
 	\begin{equation}\label{divform}
 		\int_{\R^{dN}}(\operatorname{div}b_\eps)(y)
 		|f(y)|^2\dd y
 		\le\frac{\nu(N-1)(d-\alpha)}{N\kappa}
 		\mathcal E(f).
 	\end{equation}
 	
 	To retain the Hardy constant after regularization,
 	we express $\operatorname{div}b_\eps$ as an average
 	of translated Hardy potentials.
 	
 	For $\eps>0$, define the probability density
 	\[
 	\eta_\eps(z):=
 	\frac{|z|_\eps^{-2d-2+\alpha}}
 	{\displaystyle\int_{\R^d}|w|_\eps^{-2d-2+\alpha}\dd w}.
 	\]
 	We claim that
 	\[
 	\int_{\R^d}|z-w|^{2-\alpha}\eta_\eps(w)\dd w
 	=|z|_\eps^{2-\alpha}.
 	\]
 	Indeed, the change of variables
 	\[
 	w=z+|z|_\eps^2\frac{v-z}{|v-z|^2}
 	\]
 	gives
 	\[
 	|z-w|=\frac{|z|_\eps^2}{|v-z|},
 	\qquad
 	|w|_\eps=\frac{|z|_\eps|v|_\eps}{|v-z|},
 	\qquad
 	\dd w=\frac{|z|_\eps^{2d}}{|v-z|^{2d}}\dd v.
 	\]
 	Consequently,
 	\[
 	|z-w|^{2-\alpha}\eta_\eps(w)\dd w
 	=|z|_\eps^{2-\alpha}\eta_\eps(v)\dd v,
 	\]
 	which proves the claim.
 	
 	Applying $\Delta_z/(2-\alpha)$ in distributions
 	and using \eqref{eq:hk-div}, we obtain
 	\[
 	\operatorname{div}b_\eps(y)
 	=\frac{2\nu(d-\alpha)}{N}\sum_{i<j}
 	\int_{\R^d}
 	\frac{\eta_\eps(z)}{|y^i-y^j-z|^\alpha}\dd z.
 	\]
 	
 	For every $z\in\R^d$, the fractional Hardy inequality
 	\cite[(2.1)--(2.2)]{FLS}, applied separately in
 	$y^i$ and $y^j$, gives
 	\[
 	2\kappa\int_{\R^{dN}}
 	\frac{|f(y)|^2}{|y^i-y^j-z|^\alpha}\dd y
 	\le
 	\|(-\Delta_{y^i})^{\alpha/4}f\|_2^2
 	+\|(-\Delta_{y^j})^{\alpha/4}f\|_2^2.
 	\]
 	Integrating against $\eta_\eps(z)\dd z$ and summing
 	over all pairs yields \eqref{divform}, since each
 	particle belongs to $N-1$ pairs.
 	
 	\medskip
 	\noindent
 	\text{Step 2. (The energy estimate).}
 	Let $0\le f\in C_c^\infty(\R^{dN})$ and set
 	$u_s=(T_s^\eps)^*f$. Then
 	\[
 	\partial_su_s=-A_\alpha u_s
 	\pm\operatorname{div}(b_\eps u_s),
 	\qquad
 	\|u_s\|_1=\|f\|_1,
 	\]
 	where the plus sign corresponds to $P_s^\eps$.
 	
 	We test the equation with $q u_s^{q-1}$.
 	By the Stroock--Varopoulos inequality
 	\cite[Lemma~5.1]{dPQRV}, applied in each variable,
 	\[
 	q\int_{\R^{dN}}u_s^{q-1}A_\alpha u_s\dd y
 	\ge\frac{4(q-1)}q\,\mathcal E(u_s^{q/2}).
 	\]
 	The required regularity follows from
 	\eqref{eq:hk-regularity} and \eqref{eq:hk-generator-bound}.
 	
 	For the drift, integration by parts gives
 	\[
 	q\int_{\R^{dN}}u_s^{q-1}
 	\operatorname{div}(b_\eps u_s)\dd y
 	=(q-1)\int_{\R^{dN}}
 	(\operatorname{div}b_\eps)u_s^q\dd y.
 	\]
 	Since $\operatorname{div}b_\eps\ge0$, it follows
 	from \eqref{divform} that, for either sign,
 	\begin{equation}\label{eq:hk-energy}
 		-\frac{ d}{ ds}\|u_s\|_q^q
 		\ge(q-1)\left(
 		\frac4q-\frac{\nu(N-1)(d-\alpha)}{N\kappa}
 		\right)\mathcal E(u_s^{q/2}).
 	\end{equation}
 	
 	The coefficient on the right is strictly positive.
 	Indeed, under \eqref{bkcond}, since
 	$D_{d,\alpha}\ge d-\alpha$, we have
 	\[
 	\frac{\nu(N-1)(d-\alpha)}{N\kappa}
 	<\frac23<\frac4q.
 	\]
 	In the remaining case, $N=2$ and our choice of $p$
 	gives
 	\[
 	p>\frac{8\kappa}{8\kappa-\nu(d-\alpha)}
 	\quad\Longleftrightarrow\quad
 	\frac{\nu(d-\alpha)}{2\kappa}<\frac4q.
 	\]
 	Thus
 	\[
 	-\frac{ d}{ ds}\|u_s\|_q^q
 	\ge c\,\mathcal E(u_s^{q/2}).
 	\]
 	In particular, $\|u_s\|_q\le\|f\|_q$.
 	By positivity and duality, this proves the first
 	estimate in \eqref{smooth}.
 	
 	\medskip
 	\noindent
 	\text{Step 3. (The smoothing estimate).}
 	By homogeneity, we may assume that $\|f\|_1=1$,
 	so that $\|u_s\|_1=1$.
 	
 	Since $|\zeta|^\alpha\le\sum_{i=1}^N|\zeta^i|^\alpha$,
 	the fractional Sobolev inequality
 	\cite[Proposition~3.6 and Theorem~6.5]{DPV},
 	applied to $u_s^{q/2}$, gives
 	\[
 	\|u_s\|_{\frac{qdN}{dN-\alpha}}^q
 	\le C\mathcal E(u_s^{q/2}).
 	\]
 	Interpolating with $L^1$, we obtain
 	\[
 	\bigl(\|u_s\|_q^q\bigr)^{
 		1+\frac{\alpha}{dN(q-1)}}
 	\le\|u_s\|_{\frac{qdN}{dN-\alpha}}^q
 	\le C\mathcal E(u_s^{q/2}).
 	\]
 	Together with \eqref{eq:hk-energy}, this yields
 	\[
 	-\frac{ d}{ ds}\|u_s\|_q^q
 	\ge c\bigl(\|u_s\|_q^q\bigr)^{
 		1+\frac{\alpha}{dN(q-1)}}.
 	\]
 	Integrating in time and using $(q-1)/q=1/p$, we find
 	\[
 	\|u_s\|_q\le C s^{-dN/(\alpha p)}.
 	\]
 	By homogeneity and duality, this proves the second
 	estimate in \eqref{smooth}.
 \end{proof}
 
 \begin{proof}[Proof of Lemma~\ref{lem:hk-limit}]
 	\text{Step 1. (Convergence under \eqref{bkcond}).}
 	It suffices to identify $P_s^\eps$ with the semigroup
 	constructed in \cite[Theorem~2$(i)$]{BK}.
 	
 	For fixed $\eps>0$, \eqref{eq:hk-backward}
 	and \eqref{smooth} imply strong continuity
 	of $P_s^\eps$ on $L^2(\R^{dN})$,
 	first on $C_c^\infty(\R^{dN})$ and then by density.
 	
 	Since $b_\eps$ is bounded and $\alpha>1$, the operator
 	$b_\eps\cdot\nabla$ has relative $A_\alpha$-bound zero.
 	Thus the graph norm of $\Lambda_{\alpha,\eps}$ is
 	equivalent to the $H^\alpha$ norm, and $C_c^\infty(\R^{dN})$
 	is a core for the operator in \cite[Theorem~2$(i)$]{BK}.
 	By maximal dissipativity, the two generators coincide.
 	The desired convergence now follows from
 	\cite[Theorem~2$(ii)$]{BK}.
 	
 	\medskip
 	\noindent
 	\text{Step 2. (An estimate near collisions).}
 	Assume \eqref{twocond} and set
 	\[
 	r=x^1-x^2\ne0,\qquad
 	R_s^\eps=X_s^{1,\eps}-X_s^{2,\eps}.
 	\]
 	We first estimate the probability that the distance
 	between the two particles falls below $\rho$.
 	We shall also use this estimate in Section~\ref{pairs}.
 	
 	On functions of $r$ alone, the generator
 	$-\Lambda_{\alpha,\eps}$ reduces to
 	\[
 	-2(-\Delta_r)^{\alpha/2}
 	-\nu\frac{r}{|r|_\eps^\alpha}\cdot\nabla_r.
 	\]
 	Set
 	$
 	v:=d-\alpha-\sigma_2>0.
 	$
 	By symmetry of $\mathcal C$ and \eqref{pairroot},
 	$
 	2\mathcal C(v)=2\mathcal C(\sigma_2)=\nu v.
 	$
 	Hence \eqref{riesz} gives
 	\[
 	\begin{aligned}
 		-\Lambda_{\alpha,\eps}|r|^{-v}
 		&=-2\mathcal C(v)|r|^{-v-\alpha}
 		+\nu v|r|^{-v}|r|_\eps^{-\alpha}\\
 		&=\nu v|r|^{-v}
 		\bigl(|r|_\eps^{-\alpha}-|r|^{-\alpha}\bigr)
 		\le0.
 	\end{aligned}
 	\]
 	
 	To apply It\^o's formula, we truncate the singularity
 	at the origin. Choose a smooth, nondecreasing concave
 	function $\psi$ on $[0,\infty)$ equal to the identity
 	on $[0,1]$ and constant on $[2,\infty)$.
 	For $0<\rho<|r|$, set
 	\[
 	F_\rho(z):=
 	\psi\left(\left(\frac{\rho}{|z|}\right)^v\right),
 	\qquad z\ne0.
 	\]
 	Then $F_\rho$ extends to a function in $C_b^2(\R^d)$
 	and satisfies
 	\[
 	F_\rho(z)\ge1\quad\text{if }|z|\le\rho,
 	\qquad
 	F_\rho(z)=\left(\frac{\rho}{|z|}\right)^v
 	\quad\text{if }|z|\ge\rho.
 	\]
 	
 	By concavity of $\psi$,
 	\[
 	-\Lambda_{\alpha,\eps}F_\rho(r)
 	\le
 	\rho^v\psi'\left(\left(\frac{\rho}{|r|}\right)^v\right)
 	\bigl(-\Lambda_{\alpha,\eps}|r|^{-v}\bigr)
 	\le0
 	\]
 	for $r\ne0$. The same inequality holds at the origin,
 	where $F_\rho$ attains its maximum.
 	
 	It\^o's formula therefore shows that
 	$F_\rho(R_s^\eps)$ is a nonnegative supermartingale.
 	By the maximal inequality, for every $T>0$,
 	\begin{equation}\label{eq:hk-avoid}
 		\mathbb P_r\left(
 		\inf_{0\le s\le T}|R_s^\eps|<\rho\right)
 		\le F_\rho(r)
 		=\left(\frac{\rho}{|r|}\right)^{d-\alpha-\sigma_2}.
 	\end{equation}
 	
 	\medskip
 	\noindent
 	\text{Step 3. (Strong convergence for two particles).}
 	The following coupling argument applies throughout
 	the range \eqref{twocond}.

 	Let $X^\eps$ and $X^{\eps'}$ start at the same point
 	$x$ and be driven by the same stable processes.
 	Their centres of mass coincide.
 	
 	Away from the origin, the regularized drift is
 	uniformly Lipschitz. More precisely, for
 	$|z|,|z'|\ge\rho$,
 	\[
 	\left|\frac{z}{|z|_\eps^\alpha}
 	-\frac{z'}{|z'|_{\eps'}^\alpha}\right|
 	\le C_\rho\bigl(|z-z'|+|\eps-\eps'|\bigr).
 	\]
 	For $|z-z'|<\rho/2$, this follows by differentiation.
 	Otherwise, use
 	$|z|\,|z|_\eps^{-\alpha}\le\rho^{1-\alpha}$.
 	
 	On the event that both relative motions remain
 	outside $B(0,\rho)$ up to time $T$, Gronwall's
 	inequality gives
 	\[
 	\sup_{0\le s\le T}|X_s^\eps-X_s^{\eps'}|
 	\le C_{\rho,T}|\eps-\eps'|.
 	\]
 	The probability of the complementary event is bounded
 	by twice the right-hand side of \eqref{eq:hk-avoid}.
 	Thus, for every bounded Lipschitz function $f$,
 	\[
 	\begin{aligned}
 		&\sup_{0\le s\le T}
 		|P_s^\eps f(x)-P_s^{\eps'}f(x)|\\
 		&\qquad\le C_{\rho,T}\operatorname{Lip}(f)
 		|\eps-\eps'|
 		+4\|f\|_\infty
 		\left(\frac{\rho}{|x^1-x^2|}\right)^{d-\alpha-\sigma_2}.
 	\end{aligned}
 	\]
 	Letting first $\eps,\eps'\downarrow0$ and then
 	$\rho\downarrow0$, we obtain pointwise convergence
 	for every $x^1\ne x^2$, uniformly on $[0,T]$.
 	
 	It remains to prove strong convergence in $L^p$ when
 	\eqref{bkcond} fails. Let $f\in C_c^\infty(\R^{2d})$ with
 	$\operatorname{supp}f\subset B(0,R)$.
 	
 	By \eqref{disp}, for $|x|>2R$,
 	\[
 	\begin{aligned}
 		\sup_{0\le s\le T}|P_s^\eps f(x)|
 		&\le\|f\|_\infty
 		\sup_{0\le s\le T}
 		\mathbb P_x\left(|X_s^\eps-x|\ge|x|/2\right)\\
 		&\le\frac{C_{f,T}}{|x|}.
 	\end{aligned}
 	\]
 	Since $p>2d$, dominated convergence yields
 	\[
 	\lim_{\eps,\eps'\downarrow0}
 	\sup_{0\le s\le T}
 	\|P_s^\eps f-P_s^{\eps'}f\|_p=0.
 	\]
 	By density and \eqref{smooth}, the convergence extends
 	to every $f\in L^p(\R^{2d})$.
 	Positivity, contractivity and the semigroup property
 	pass to the limit. Local uniform convergence in time
 	gives strong continuity.
 	
 	\medskip
 	\noindent
 	\text{Step 4. (The heat kernel).}
 	In both cases, passing to the limit in \eqref{smooth}
 	gives
 	\[
 	\|P_s\|_{p\to\infty}\le Cs^{-dN/(\alpha p)},
 	\qquad s>0.
 	\]
 	For fixed $s>0$, apply this bound to the countable
 	rational span of indicators of bounded dyadic cubes.
 	Outside a common null set in $x$, the map
 	$f\mapsto P_s f(x)$ extends to a bounded positive
 	linear functional on $L^p(\R^{dN})$.
 	By duality, there exists a nonnegative density
 	$p_\alpha(s,x,\cdot)\in L^q(\R^{dN})$ satisfying
 	\eqref{heat_kernel}.
 	
 	We choose a jointly measurable version of the kernel.
 	Indeed, for each bounded dyadic cube $E$, the averages
 	\[
 	\frac{1}{|B(x,1/m)|}
 	\int_{B(x,1/m)}P_s\mathbf1_E(z)\dd z
 	\]
 	are continuous in $(s,x)$ by strong continuity of
 	$P_s$. For each $s>0$, they converge to
 	$P_s\mathbf1_E(x)$ for almost every $x$.
 	Lebesgue differentiation then gives
 	\[
 	p_\alpha(s,x,y)
 	=\lim_{E\downarrow y}
 	\frac{P_s\mathbf1_E(x)}{|E|},
 	\]
 	where the limit is taken over dyadic cubes containing
 	$y$. We set the limit equal to zero whenever it
 	does not exist.
 	
 	The same argument applies to $P_s^\eps$, $Q_s^\eps$
 	and the killed semigroups $S_s^\eps$ and $S_s$
 	of Section~\ref{comparison}.
 	
 	To prove conservation of mass, observe that
 	\eqref{disp} gives, for $|x|\le R$,
 	\[
 	1-\frac{Cs^{1/\alpha}}{R}
 	\le P_s^\eps\mathbf1_{B(0,2R)}(x)\le1.
 	\]
 	Passing to the strong limit and then letting
 	$R\to\infty$, we obtain
 	\[
 	\int_{\R^{dN}}p_\alpha(s,x,y)\dd y=1
 	\]
 	for almost every $x\in\R^{dN}$.
 	
 	Finally, stable scaling gives
 	\[
 	P_t^\eps f(x)
 	=P_1^{\eps t^{-2/\alpha}}
 	\bigl[f(t^{1/\alpha}\cdot)\bigr](t^{-1/\alpha}x).
 	\]
 	Passing to the strong limit and changing variables
 	in \eqref{heat_kernel} yields \eqref{scaling}.
 \end{proof}

 \section{Comparison for the adjoint semigroups}\label{app:comparison}
 
 \begin{proof}[Proof of Lemma~\ref{lem:hk-comparison}]
 	We first work away from collisions.
 	Throughout the proof, $U$ denotes any of the weights
 	$U_s$, $U_s^M$ or $W$, with $0\le s\le1$.
 	
 	\medskip
 	\noindent
 	\text{Step 1. Estimates for the increments.}
 	
 	For a jump of particle $i$, set
 	\[
 	A_i(h):=\frac{U(y+h_i)}{U(y)},\qquad
 	R_i:=1\wedge\min_{j\ne i}|y^i-y^j|.
 	\]
 	By construction, each pair factor $\phi_{ij}$ in $U$
 	satisfies
 	\[
 	0\le-r\frac{\phi_{ij}'(r)}{\phi_{ij}(r)}
 	\le\sigma_+,\qquad r>0.
 	\]
 	Thus $\phi_{ij}(r)$ is nonincreasing and
 	$r^{\sigma_+}\phi_{ij}(r)$ is nondecreasing.
 	By the arithmetic--geometric mean inequality,
 	as in \eqref{eq:upper-product},
 	\[
 	A_i(h)\le C\left(1+\sum_{j\ne i}
 	\left(\frac{|y^i-y^j|}{|y^i-y^j+h|}\right)^{
 		(N-1)\sigma_+}\right).
 	\]
 	
 	We claim that
 	\begin{equation}\label{eq:hk-annulus}
 		\int_{\ell<|h|\le2\ell}A_i(h)\dd h
 		\le C\ell^d,\qquad \ell>0.
 	\end{equation}
 	Indeed, if $|y^i-y^j|\ge4\ell$, the ratio in the
 	preceding sum is at most two. Otherwise,
 	\[
 	\begin{aligned}
 		&\int_{\ell<|h|\le2\ell}
 		\left(\frac{|y^i-y^j|}{|y^i-y^j+h|}\right)^{
 			(N-1)\sigma_+}\dd h
 		\le(4\ell)^{(N-1)\sigma_+}
 		\int_{B(0,6\ell)}
 		\frac{\dd z}{|z|^{(N-1)\sigma_+}}
 		\le C\ell^d,
 	\end{aligned}
 	\]
 	since $(N-1)\sigma_+<d$ by
 	Lemma~\ref{lem:hk-powers}.
 	
 	Summing \eqref{eq:hk-annulus} over dyadic annuli
 	inside and outside $B(0,r)$ and using $1<\alpha<2$,
 	we obtain, for every $r>0$,
 	\begin{equation}\label{eq:hk-annulus-bounds}
 		\begin{aligned}
 			\int_{|h|\le r}
 			(1+A_i(h))\frac{|h|^2}{|h|^{d+\alpha}}\dd h
 			&\le Cr^{2-\alpha},\\
 			\int_{|h|>r}
 			(1+A_i(h))\frac{|h|}{|h|^{d+\alpha}}\dd h
 			&\le Cr^{1-\alpha}.
 		\end{aligned}
 	\end{equation}
 	In particular, taking $r=1$ in the second estimate gives
 	\begin{equation}\label{eq:hk-JU}
 		JU\le CU.
 	\end{equation}
 	We now estimate the error introduced by multiplication
 	by $L$,
 	\[
 	(-\Lambda_\alpha^*-J)(LU)
 	-L(-\Lambda_\alpha^*-J)U.
 	\]
 	The killing terms cancel. After division by $LU$,
 	the integrand corresponding to a jump of particle $i$
 	with $|h|\le1$ is
 	\[
 	A_i(h)\frac{L(y+h_i)-L(y)}{L(y)}
 	-h\cdot\nabla_i\log L(y).
 	\]
 	
 	By Taylor's formula and the assumptions on $L$,
 	\[
 	\left|\frac{L(y+h_i)-L(y)}{L(y)}
 	-h\cdot\nabla_i\log L(y)\right|
 	\le C|h|^2.
 	\]
 	Moreover, for $|h|\le R_i/2$, the logarithmic
 	derivative bounds on the pair factors give
 	\[
 	|A_i(h)-1|\le C\frac{|h|}{R_i}.
 	\]
 	Consequently,
 	\[
 	\begin{aligned}
 		&\left|A_i(h)\frac{L(y+h_i)-L(y)}{L(y)}
 		-h\cdot\nabla_i\log L(y)\right|
 		\le C
 		\begin{cases}
 			|h|^2/R_i,& |h|\le R_i/2,\\
 			(1+A_i(h))|h|,& R_i/2<|h|\le1.
 		\end{cases}
 	\end{aligned}
 	\]
 	Integrating against the L\'evy measure and applying
 	\eqref{eq:hk-annulus-bounds} with $r=R_i/2$,
 	we bound the jump contribution by $CR_i^{1-\alpha}$.
 	
 	For the drift, we have
 	\[
 	|b_{\alpha,0}\cdot\nabla\log L|
 	\le C\sum_{i<j}\frac{1}{|y^i-y^j|^{\alpha-1}}.
 	\]
 	Summing over $i$ and using the definition of $R_i$,
 	we obtain
 	\begin{equation}\label{comm}
 		\begin{aligned}
 			&|(-\Lambda_\alpha^*-J)(LU)
 			-L(-\Lambda_\alpha^*-J)U|
 			\le CLU\left(1+\sum_{i<j}
 			\frac{1}{|y^i-y^j|^{\alpha-1}}\right).
 		\end{aligned}
 	\end{equation}
 	We now use the assumption on the centre of mass to improve
 	\eqref{comm}.
 	
 	For $N=2$, take $\{i,j\}=\{1,2\}$.
 	For $N\ge3$ and $U=U_s^M$, take $\{i,j\}\in M$.
 	In either case, suppose first that $|y^i-y^j|\le1$.
 	
 	Replacing $h$ by $-h$ in the jump integral for
 	particle $j$, we have
 	\[
 	A_i(h)=A_j(-h).
 	\]
 	Indeed, both jumps give the same relative position
 	$y^i-y^j+h$, while the centre of mass moves by
 	$h/2$ and $-h/2$, respectively.
 	
 	Since $|y^i-y^j+h|\le2$ for $|h|\le1$,
 	the assumption on $L$ gives
 	\[
 	(\nabla_i-\nabla_j)L(y)=0
 	\]
 	and, by Taylor's formula,
 	\[
 	|L(y+h_i)+L(y-h_j)-2L(y)|
 	\le CL(y)|h|^2.
 	\]
 	Thus the linear terms cancel, and the sum of the two
 	jump contributions is bounded, after division by $LU$,
 	by
 	\[
 	C\int_{|h|\le1}A_i(h)
 	\frac{|h|^2}{|h|^{d+\alpha}}\dd h\le C,
 	\]
 	by \eqref{eq:hk-annulus-bounds}.
 	The drift corresponding to this pair also vanishes.
 	
 	For a pair at distance greater than one, the same
 	contributions are bounded directly, since only its
 	own factor changes when either particle jumps.
 	A jump of an unmatched particle leaves $U_s^M$ unchanged.
 	
 	Consequently, for $N=2$, the right-hand side of
 	\eqref{comm} can be replaced by $CLU$.
 	For $U=U_s^M$, it suffices to sum over
 	$\{i,j\}\notin M$.
 	
 	\medskip
 	\noindent
 	\text{Step 2. Differential inequalities.}
 	
 	For $N\ge3$, we use
 	\[
 	r^{1-\alpha}\le\delta r^{-\alpha}+C_\delta,
 	\qquad r,\delta>0.
 	\]
 	Choosing $\delta>0$ sufficiently small, we absorb
 	the singular terms in \eqref{comm} into the negative
 	terms in \eqref{subU} and \eqref{superU}.
 	For $U_s^M$, the sum over pairs outside $M$ is
 	absorbed by \eqref{eq:hk-matchsub}.
 	For $N=2$, Step 1 already gives a bounded error
 	after division by $LU$.
 	
 	For the lower weights, the contribution of the large
 	jumps satisfies, by positivity of $J$ and
 	\eqref{eq:hk-JU},
 	\[
 	LJU_s-J(LU_s)\le LJU_s\le CLU_s.
 	\]
 	The same estimate holds for $U_s^M$.
 	For the upper weight, we use
 	\[
 	(-\Lambda_\alpha^*-J)W\le-\Lambda_\alpha^*W.
 	\]
 	Combining these estimates with Lemma~\ref{lem:hk-sub},
 	we obtain
 	\begin{equation}\label{cmpineq-lower}
 		(\partial_s+\Lambda_\alpha^*)(LU_s)\le CLU_s.
 	\end{equation}
 	The same inequality holds with $U_s^M$ in place of $U_s$.
 	
 	For the upper weight, Lemma~\ref{lem:hk-super} yields
 	\begin{equation}\label{cmpineq-upper}
 		(-\Lambda_\alpha^*-J)(LW)\le CLW.
 	\end{equation}
 	
 	\medskip
 	\noindent
 	\text{Step 3. Justification in distributions.}
 	
 	We show that \eqref{cmpineq-lower} and \eqref{cmpineq-upper}
 	hold in the sense of distributions on $\R^{dN}$.
 	
 	By Lemma~\ref{lem:hk-powers} and the choice of $p$
 	in Section~\ref{smoothest},
 	\[
 	(N-1)\sigma_++\alpha<d,\qquad
 	q(N-1)\sigma_+<d.
 	\]
 	Indeed, under \eqref{bkcond}, $q=2$ and
 	$(N-1)\sigma_+<(d-\alpha)/2$.
 	In the additional two-particle range, $p>2d$ and
 	$\sigma_+<d-\alpha<d/q$.
 	
 	Since $U\le CW_{\sigma_+,1}$, the successive
 	integration argument in the proof of
 	Lemma~\ref{lem:hk-average} gives
 	\[
 	\sup_{m\in\mathbb Z^{dN}}
 	\int_{m+[0,1]^{dN}}
 	\bigl(U(y)V(y)+U(y)^q\bigr)\dd y\le C.
 	\]
 	Thus, by \eqref{cube},
 	\begin{equation}\label{eq:hk-integrability}
 		LU\in L^1\cap L^q,\qquad
 		LUV\in L^1,\qquad J(LU)\in L^1.
 	\end{equation}
 	These bounds are uniform in $0\le s\le1$.
 	The time derivatives of $LU_s$ and $LU_s^M$ are
 	also integrable by the binomial formula.
 	
 	We first consider the jump terms.
 	By construction, each pair factor satisfies
 	\[
 	|\phi_{ij}'(r)|\le C\frac{\phi_{ij}(r)}{r},
 	\qquad
 	|\phi_{ij}''(r)|\le C\frac{\phi_{ij}(r)}{r^2}.
 	\]
 	For $|h|\le R_i/2$, Taylor's formula gives
 	\[
 	\begin{aligned}
 		&|(LU)(y+h_i)+(LU)(y-h_i)-2(LU)(y)|
 		\le CL(y)U(y)\frac{|h|^2}{R_i^2}.
 	\end{aligned}
 	\]
 	Using symmetry of the L\'evy measure on this ball
 	and \eqref{eq:hk-annulus-bounds} on
 	$R_i/2<|h|\le1$, we obtain
 	\[
 	\begin{aligned}
 		&\left|\int_{\delta<|h|\le1}
 		\frac{(LU)(y+h_i)-(LU)(y)}
 		{|h|^{d+\alpha}}\dd h\right|
 		\le CL(y)U(y)R_i^{-\alpha}
 		\le CL(y)U(y)V(y).
 	\end{aligned}
 	\]
 	The bound is independent of $\delta$.
 	The large jump terms are bounded by
 	$J(LU)+(J1)LU$.
 	By \eqref{eq:hk-integrability} and dominated
 	convergence, the truncated operators converge in
 	$L^1$ and in distributions as $\delta\downarrow0$.
 	
 	For the drift, we use smooth cutoffs vanishing
 	whenever $|y^i-y^j|\le\delta$ for some $i<j$
 	and equal to one when all pair distances exceed
 	$2\delta$, with gradients bounded by $C/\delta$.
 	Since
 	\[
 	r^{1-\alpha}t^{-1}
 	\le C(r^{-\alpha}+t^{-\alpha}),\qquad r,t>0,
 	\]
 	the terms involving derivatives of the cutoffs are
 	bounded by $CLUV$ and supported on shrinking
 	neighbourhoods of the collision sets.
 	They therefore tend to zero in $L^1$ by
 	\eqref{eq:hk-integrability}.
 	
 	Thus both differential inequalities hold in the
 	sense of distributions on $\R^{dN}$.
 	Moreover, by \eqref{eq:hk-div} and the logarithmic
 	derivative bounds on the pair factors,
 	\[
 	|\operatorname{div}b_{\alpha,\eps}|
 	+|b_{\alpha,\eps}\cdot\nabla\log(LU)|
 	\le CV,\qquad \eps\ge0.
 	\]
 	Dominated convergence now gives
 	\begin{equation}\label{errorcomp}
 		\|\operatorname{div}((b_\eps-b_{\alpha,0})LU)\|_1
 		\longrightarrow0
 		\qquad\text{as }\eps\downarrow0.
 	\end{equation}
 	For $U_s$ and $U_s^M$, the convergence is uniform
 	in $s\in[0,1]$, since both weights are polynomials
 	in $s$.
 	
 	\medskip
 	\noindent
 	\text{Step 4. Comparison.}
 	
 	Let $0\le f\in C_c^\infty(\R^{dN})$ and $0\le T\le1$.
 	We use the identity
 	\[
 	(\Lambda_{\alpha,\eps}^*-\Lambda_\alpha^*)(LU)
 	=-\operatorname{div}((b_\eps-b_{\alpha,0})LU).
 	\]
 	By \eqref{eq:hk-regularity} with $r=\infty$,
 	the backward solutions have bounded first
 	and second spatial derivatives.
 	
 	The same holds for $S_s^\eps f$, since the event
 	of no large jump is independent of the initial position.
 	Spatial cutoffs and \eqref{eq:hk-integrability}
 	therefore justify the following calculations.
 	
 	By \eqref{cmpineq-lower}, we obtain, for $0\le s\le T$,
 	\[
 	\begin{aligned}
 		&\frac{ d}{ ds}
 		\left(e^{-Cs}\av{P_{T-s}^\eps f}{LU_s}\right)\\
 		&\quad=e^{-Cs}
 		\left\langle P_{T-s}^\eps f\,
 		(\partial_s+\Lambda_{\alpha,\eps}^*-C)(LU_s)
 		\right\rangle\\
 		&\quad\le\|f\|_\infty
 		\|\operatorname{div}((b_\eps-b_{\alpha,0})LU_s)\|_1.
 	\end{aligned}
 	\]
 	Similarly, \eqref{cmpineq-upper} and the symmetry of $J$ give
 	\[
 	\begin{aligned}
 		&\frac{ d}{ ds}
 		\left(e^{Cs}\av{S_{T-s}^\eps f}{LW}\right)\\
 		&\quad=e^{Cs}
 		\left\langle S_{T-s}^\eps f\,
 		(\Lambda_{\alpha,\eps}^*+J+C)(LW)
 		\right\rangle\\
 		&\quad\ge-e^{CT}\|f\|_\infty
 		\|\operatorname{div}((b_\eps-b_{\alpha,0})LW)\|_1.
 	\end{aligned}
 	\]
 	
 	Integrating over $[0,T]$ and using $U_0=1$,
 	we pass to the limit as $\eps\downarrow0$
 	by \eqref{errorcomp}, \eqref{eq:hk-integrability}
 	and the strong convergence of $P_T^\eps$ and
 	$S_T^\eps$ in $L^p$. We obtain
 	\[
 	e^{-CT}\av{f}{LU_T}\le\av{P_Tf}{L},
 	\qquad
 	\av{S_Tf}{LW}\le e^{CT}\av{f}{LW}.
 	\]
 	By duality, this proves \eqref{compsem}.
 	Repeating the first argument with $U_s^M$ in place
 	of $U_s$ proves \eqref{compsemM}.
 \end{proof}

 \medskip 

\makeatletter
\let\savedtocwrite\@tocwrite
\let\@tocwrite\@gobbletwo
\section*{AI usage}
\let\@tocwrite\savedtocwrite
\makeatother

The main idea of this paper is the author's own and
builds on his earlier joint work~\cite{BK,BKM}.
The author used OpenAI's ChatGPT (Astra) for mathematical
discussions, particularly on extending the arguments from
the Brownian to the $\alpha$-stable setting.
He also used it to refine the proofs, check calculations
and references, and improve the exposition.

	\end{document}